\documentclass[11pt,a4paper,leqno]{amsart}

\usepackage{iftex}
\ifPDFTeX
  \usepackage[T1]{fontenc}
\fi
\usepackage[english]{babel}
\usepackage[margin=24mm,headheight=14pt,headsep=15pt]{geometry}
\usepackage{amsmath,amssymb,amsthm,mathtools}
\usepackage{newtxtext,newtxmath}
\usepackage{mathrsfs,dsfont,enumitem}
\DeclareFontFamily{U}{rsfs}{\skewchar\font127 }
\DeclareFontShape{U}{rsfs}{m}{n}{<-6.5>rsfs5<6.5-7.5>rsfs7<7.5->rsfs10}{}
\usepackage[final]{microtype}
\usepackage[unicode,bookmarksnumbered,bookmarksopen,hidelinks]{hyperref}

\hypersetup{
  pdfauthor={Yanping Chen, Zhengyang Ji, Xuanxiang Wang},
  pdftitle={Noncommutative weak type (1,1) estimates for rough oscillatory singular integrals with inverse-power phases and their maximal truncations}}

\allowdisplaybreaks[1]
\numberwithin{equation}{section}
\newtheorem{thm}{Theorem}[section]
\newtheorem{theorem}[thm]{Theorem}
\newtheorem{proposition}[thm]{Proposition}
\newtheorem{lemma}[thm]{Lemma}
\newtheorem{citedlemma}[thm]{Lemma}
\theoremstyle{definition}

\newtheorem{remark}[thm]{Remark}

\newcommand{\bC}{{\mathbb{C}}}
\newcommand{\bR}{{\mathbb{R}}}
\newcommand{\bZ}{{\mathbb{Z}}}
\newcommand{\bT}{{\mathbb{T}}}
\newcommand{\bE}{{\mathbb{E}}}
\newcommand{\cM}{{\mathcal{M}}}
\newcommand{\cN}{{\mathcal{N}}}
\newcommand{\cP}{{\mathcal{P}}}
\newcommand{\cQ}{{\mathcal{Q}}}
\newcommand{\cB}{{\mathcal{B}}}
\newcommand{\cG}{{\mathcal{G}}}
\newcommand{\cD}{{\mathcal{D}}}
\newcommand{\cF}{{\mathcal{F}}}
\newcommand{\cI}{{\mathcal{I}}}
\newcommand{\cJ}{{\mathcal{J}}}
\newcommand{\cK}{{\mathcal{K}}}
\newcommand{\cS}{{\mathcal{S}}}
\newcommand{\cV}{{\mathcal{V}}}
\newcommand{\dsone}{\mathds{1}}
\DeclareMathOperator{\supp}{supp}
\DeclareMathOperator*{\esssup}{ess\,sup}
\DeclareMathOperator{\pv}{p.v.}
\newcommand{\dd}{\,\mathrm{d}}
\newcommand{\sph}{S^{d-1}}
\newcommand{\vsupp}{\supp_{\bR^d}}
\newcommand{\suppop}{\supp}
\newcommand{\gof}{g_{\mathrm{off}}}
\newcommand{\bof}{b_{\mathrm{off}}}

\newcommand{\numberthis}{\addtocounter{equation}{1}\tag{\theequation}}

\title[Rough oscillatory singular integrals ]
{Noncommutative weak $(1,1)$ bounds for rough\\
	oscillatory singular integrals and  their maximal truncations}

\author[Yanping Chen]{Yanping Chen$^{\ast}$}
\address{Yanping Chen, Department of Mathematics, Northeastern University,
Shenyang 110004, China}
\email{yanpingch@126.com}

\author{Zhengyang Ji}
\address{Zhengyang Ji, Department of Mathematics, Northeastern University,
Shenyang 110004, China}
\email{zhengyang.ji.zjut@gmail.com}

\author{Xuanxiang Wang}
\address{Xuanxiang Wang, Department of Mathematics, Northeastern University,
Shenyang 110004, China}
\email{2551874694@qq.com}

\thanks{$^{\ast}$Yanping Chen is the corresponding author.}


\date{}
\begin{document}

\begin{abstract}
Let $d\ge2$ and $\alpha>0$. Suppose that $\Omega\in L\log^+\! L(\Bbb S^{d-1})$ has mean zero on $\Bbb S^{d-1}$.
We study the rough oscillatory singular integral with kernel $e^{i/|x|^\alpha}\Omega(x')|x|^{-d}$ and its maximal truncation on spaces of functions taking values in a semifinite von Neumann algebra.
We prove a weak type $(1,1)$ estimate for the principal value operator and a maximal weak type $(1,1)$ estimate with a common projection for all truncation radii.
\end{abstract}
\hypersetup{
  pdfauthor={Yanping Chen, Zhengyang Ji, Xuanxiang Wang},
  pdftitle={Noncommutative weak type (1,1) estimates for rough oscillatory singular integrals and their maximal truncations}}
\maketitle
\vspace{-4pt}

\section{Introduction and main results}
The purpose of this paper is to establish weak type $(1, 1)$ estimates for rough oscillatory singular integral operators acting on functions with values in a semifinite von Neumann algebra.

Let \(\mathbb{R}^d\) be the $d$-dimensional Euclidean space with \(d\ge 2\), and let
\(\mathbb{S}^{d-1}=\{x\in\mathbb{R}^d: |x|=1\}\)
be the unit sphere in \(\mathbb{R}^d\). Let $\Omega\in L_1(\Bbb S^{d-1})$ be homogeneous of degree zero on $\mathbb{R}^d\setminus\{0\}$, i.e.
\begin{align}\label{eq:homogeneous}
	\Omega(tx)=\Omega(x) ~~\text{for~any}~t>0 ~\text{and}~ x \in \mathbb{R}^{d} \backslash\{0\},
\end{align}
and satisfies the cancellation condition
\begin{align}\label{eq:mean}
	\int_{\mathbb{S}^{d - 1}}\Omega(x')d \sigma(x') = 0.
\end{align}
Let $\alpha\in \Bbb R.$ Consider the oscillatory  singular integral
\begin{align}
 T_{\Omega, \alpha} f(x)=\pv\int_{\mathbb{R}^d}e^{\mathrm i|y|^{-\alpha}}
 \frac{\Omega(y')}{|y|^d}f(x-y)dy
\end{align}
and the scalar maximal operator
\begin{align}
 T_{\Omega, \alpha}^* f(x)=\sup_{\varepsilon>0}\left|\int_{|y|>\varepsilon}e^{ i|y|^{-\alpha}}
 \frac{\Omega(y')}{|y|^d}f(x-y)dy\right|.
\end{align}

A model for the operators under our investigation is the following hypersingular integral operator:
\begin{align}
 f\longmapsto
\pv\int_{\Bbb R}
 e^{ \frac{ i}{y}}\frac{f(x-y)}{y}dy.
\end{align}
Fefferman \cite{CF70} and Fefferman--Stein \cite{FS} showed that, among other things, this operator has weak-type $(1,1)$ and is bounded on $L_p$  for $1<p<\infty$ and $H^1$. See also Ciatti and Wright~\cite[Section~1]{CW21}.
Those operators were studied extensively and their boundedness properties were established in \cite{CC, CKS0, CKS, FP95, FS, RS87, Sj1, Sj2, St, Stein93}.

When $\alpha = 0$, $ T_{\Omega, \alpha}$ is $e^{\mathrm i}$ times the classical singular integral operator, which is defined by
 \begin{align} \label{eq1.2}
 T_\Omega f(x) = \text {p.v.} \int_{\mathbb{R}^d} \frac{\Omega(y)}{|y|^d}f(x-y) dy.
 \end{align}In what follows,  $L\log^+\!\!L(\Bbb S^{d-1})$ denotes the class determined by
\begin{align*}\int_{\Bbb S^{d-1}}|\Omega(\theta)|\log(2+|\Omega(\theta)|)\dd\sigma(\theta)<\infty.\end{align*}
In 1956, A. Calder\'{o}n and A. Zygmund \cite{CZ56} proved that $T_\Omega$ is bounded on $L^p$ for $1<p<\infty$ when $\Omega\in L\log^+\!\!L(\Bbb S^{d-1})$ satisfies \eqref{eq:homogeneous} and  \eqref{eq:mean}. 
 For the case $ p = 1$, the operator $T_\Omega$ is not bounded on $L^1$ in general.
 However, it is a very difficult problem to show that rough $T_\Omega$ is of weak type $(1,1).$ The first breakthrough is due to Christ and Rubio de Francia \cite{CR}, who obtained
the weak type $(1,1)$ estimate of $ T_\Omega $ under the $L \log^+\!\!L$ assumption in dimension two (see also \cite{Ho}) by the $TT^*$ methods. 
Later, in 1996, A. Seeger \cite{Seeger96} used the  microlocal decomposition established the weak type $(1,1)$ boundedness of $ T_\Omega $  when $\Omega\in L \log^+\!\!L(\Bbb S^{d-1})$ for all dimension
$d \ge  2$. See also Tao’s similar result on
homogeneous groups in \cite{Tao}. Recently, Lai~\cite{Lai25}
proved the weak type $(1,1)$ estimate for the maximal truncation
\begin{align}
 T_\Omega^*f(x)=\sup_{\varepsilon>0}
 \left|\int_{|y|>\varepsilon}\frac{\Omega(y')}{|y|^d}f(x-y)\dd y\right|
 \end{align} when $\Omega\in L \log^+\!\!L(\Bbb S^{d-1})$ satisfies \eqref{eq:homogeneous} and \eqref{eq:mean}.
See also \cite{CFY03, C3, CS, DL, FS, Ho, S1} etc for more progress. These nice works make a great contribution to the weak type $(1,1)$ of integrals operators with rough kernels.

When $\alpha > 0$, the singularity of $|y|^{-\alpha}$ at the origin precludes a direct application
of polynomial-phase estimates and  to our best knowledge, up to now, there is no proof has been known  for the weak type $(1,1)$ for rough  oscillatory integrals $T_{\Omega, \alpha}$ if $\alpha>0$.

In this paper, we  want to establish weak type $(1, 1)$ estimates for rough oscillatory singular integral operators $T_{\Omega, \alpha} $ and the maximal truncations acting on  the operator-valued setting.
Let $(\cM,\tau)$ be a von Neumann algebra with a normal semifinite faithful
trace, and set
\[
  \cN = L^{\infty}(\Bbb R^{d})\,\overline{\otimes}\,\cM,
  \qquad
  \varphi = \int_{\Bbb R^{d}} \mathrm{d}x \otimes \tau .
\]
For $1 \le p < \infty$, the noncommutative $L_p$-space associated to
$(\cN,\varphi)$ is denoted by $L_p(\cN)$ with the norm given by
\[
  \|f\|_{p}
  = \Big[ \int_{\Bbb R^{d}} \tau\big( |f(x)|^{p} \big)\dd x \Big]^{1/p} .
\]
As usual, set $L_{\infty}(\cN) = \cN$ with its operator norm. Given a measurable
operator $f$ affiliated to $\cN$, the weak $L_1$ quasi-norm is defined as
\[
  \|f\|_{1,\infty}
  = \sup_{\lambda>0} \lambda\, \varphi \chi_{(\lambda,\infty)}(|f|) .
\]
These are standard notions in noncommutative analysis; we refer to \cite{FK86, JX07} for further details.

Parcet \cite{Par09} obtained the first noncommutative Calderón--Zygmund
decomposition, and with it the weak type $(1,1)$ estimate for Lipschitz kernels. 
Since points no longer make sense in the noncommutative setting, the
stopping-time argument is replaced by an application of the Cuculescu
projections \cite{Cuc71} from noncommutative martingale theory.
 Parcet's
use of them yields a Calderón--Zygmund decomposition into four terms
$$
  f = g + b + g_{\mathrm{off}} + b_{\mathrm{off}} .
$$
The extra terms $g_{\mathrm{off}}$ and $b_{\mathrm{off}}$ are the
\emph{off-diagonal good} and \emph{bad} functions. They lack the good properties
of the diagonal parts $g$ and $b$. For instance, even under
Lipschitz regularity, treating $g_{\mathrm{off}}$ led Parcet to the $TT^{*}$ method
together with a new pseudo-localization technique; see also \cite{MP09}. That
approach does not extend to the H\"ormander regularity, so Parcet left the
case open in \cite[Remark~5.5]{Par09} and returned to it in his ICM survey
\cite{Par26}. His result has since found a striking application in operator
perturbation theory, where it settled the Nazarov--Peller conjecture
\cite{CPSZ19}. To deal with $g_{\mathrm{off}}$, Cadilhac, Conde-Alonso and Parcet \cite{CCAP22}
built a different Calderón--Zygmund decomposition, reshaping $b_{\mathrm{off}}$
so that $g_{\mathrm{off}}$ vanishes. Then, under the
$L_2$-Hörmander condition, Hong, Lai and Xu \cite{HLX23} obtained a criterion for the noncommutative
maximal weak type $(1,1)$ estimate for truncations of singular integral
operators.

More recently, Hong, Wang, Wang and Xu \cite{Hong26} and, independently, Cao, Li
and Wu \cite{CLW26} proved noncommutative weak type $(1,1)$ estimates for rough
homogeneous singular integrals $T_\Omega$ with $\Omega \in
L\log^{+}L(\mathbb{S}^{d-1})$. Cao and Li \cite{CaoLi26} then established the
corresponding maximal estimate for truncations under the same $L\log^{+}L$
assumption, in which a single projection suffices uniformly in the truncation
radius. Moreover, for a general kernel $K$, Cao, Li and Wu~\cite[Theorem~6.1]{CLW26},
Hong et al.~\cite[Theorem~1.1]{Hong26} and Cao and Li~\cite[Theorem~A.1]{CaoLi26}
assume an averaged radial Dini condition:
\[
 \eta_K(a)=\sup_{\substack{v>0\\ R\ge av}}
 \int_{\sph}\int_R^{2R}
 |K((r-v)\theta)-K(r\theta)|\,r^{d-1}\dd r\dd\sigma(\theta),
 \qquad a\ge2.
\]
 and  $\int_2^\infty\eta_K(a)\,\dd a/a<\infty$. However, for $\alpha>0$ and $\Omega\not\equiv0$, the oscillatory kernel $K_{\Omega,\alpha}(y)=e^{\mathrm i|y|^{-\alpha}}
 \frac{\Omega(y')}{|y|^d}$ does not satisfies the averaged radial Dini condition. In fact, fix $a\ge2$ and take $v=R^{1+\alpha}/\alpha$. Since
$\delta_R=v/R=R^\alpha/\alpha\to0$, we have $R\ge av$ for all sufficiently
small $R$. With $r=Rt$, we obtain, uniformly for $1\le t\le2$,
\[
 \Phi_R(t):=R^{-\alpha}\big[(t-\delta_R)^{-\alpha}-t^{-\alpha}\big]
 =\int_0^1(t-u\delta_R)^{-\alpha-1}\dd u
 \longrightarrow t^{-\alpha-1}.
\]
Write $a_\Omega=\|\Omega\|_{L_1(\sph)}$. Since $(1-\delta_R/t)^{-d}\to1$
uniformly on the same interval, it follows that
\[
 \begin{aligned}
 &\int_{\sph}\int_R^{2R}
 |K_{\Omega,\alpha}((r-v)\theta)-K_{\Omega,\alpha}(r\theta)|
 \,r^{d-1}\dd r\dd\sigma(\theta)\\
 &\qquad=a_\Omega\int_1^2
 \left|(1-\delta_R/t)^{-d}e^{\mathrm i\Phi_R(t)}-1\right|\frac{\dd t}{t}\\
 &\qquad\longrightarrow a_\Omega\int_1^2
 \left|e^{\mathrm i t^{-\alpha-1}}-1\right|\frac{\dd t}{t}
 =:c_\alpha a_\Omega .
 \end{aligned}
\]
Here $c_\alpha>0$ since $0<t^{-\alpha-1}\le1$ on $[1,2]$.
For each fixed $a$, all the integrals on the left with $R$ sufficiently
small are bounded above by $\eta_{K_{\Omega,\alpha}}(a)$. Thus, if $a_\Omega>0$,
\[
 \eta_{K_{\Omega,\alpha}}(a)\ge c_\alpha a_\Omega\quad(a\ge2),
 \qquad
 \int_2^\infty\eta_{K_{\Omega,\alpha}}(a)\,\frac{\dd a}{a}=\infty .
\]
Thus the general kernel theorems do not apply directly to $K_{\Omega,\alpha}$.

   Motivated by these works \cite{CaoLi26, CLW26, Hong26}, it is natural to ask that  the noncommutative weak type $(1,1)$ estimate for the rough oscillatory operators $T_{\Omega,\alpha}$ and their maximal truncations of $T_{\Omega,\alpha}$? In the present paper, we give the problem an affirmative answer. We stated our first result as follows.

\begin{theorem}\label{thm:nonmax}
Let $d\ge 2$ and $\alpha>0$. Suppose that $\Omega\in L\log^+\!\!L(\Bbb S^{d-1})$ satisfies  \eqref{eq:homogeneous} and \eqref{eq:mean}.
Then $T_{\Omega,\alpha}$ extends uniquely to a bounded linear operator from $L_1(\cN)$ to $L_{1,\infty}(\cN)$, and
\begin{align*}
  \lambda\,d_\lambda(T_{\Omega,\alpha}f)\le C_{d,\alpha}C_\Omega\|f\|_1\qquad(f\in L_1(\cN),\ \lambda>0). \numberthis\label{eq:nonmax}
\end{align*}
The constant $C_{d,\alpha}$ is independent of $\cM$ and its trace.
\end{theorem}

\begin{remark} Theorem \ref{thm:nonmax} is new even in the  classical setting when $\cM=\bC$ with its usual trace. \end{remark}

The second question concerns the choice of projection. Even if the weak
type bounds for the individual truncations are uniform in the radius,
the projections obtained separately may depend on that radius. The trace of the complement of their meet need not satisfy the same bound.
For $f\in\mathscr D_\cM$ and $\varepsilon>0$, define
\begin{align*}
  T_{\Omega,\alpha,\varepsilon}f(x)=\int_{|y|>\varepsilon}e^{i/|y|^\alpha}\frac{\Omega(y')}{|y|^d}f(x-y)\dd y,\qquad y'=y/|y|. \numberthis\label{eq:trunc}
\end{align*}

\begin{theorem}\label{thm:main}
Let $d\ge 2$ and $\alpha> 0$. Suppose  that $\Omega\in L\log^+\!\!L(\Bbb S^{d-1})$ satisfies  \eqref{eq:homogeneous} and \eqref{eq:mean}.
Then each $T_{\Omega,\alpha,\varepsilon}$ extends uniquely to a bounded linear operator from $L_1(\cN)$ to $L_{1,\infty}(\cN)$.
Moreover, for every $f\in L_1(\cN)$ and $\lambda>0$, there exists a projection $e\in\cP(\cN)$ such that
\begin{align*}
  \sup_{\varepsilon>0}\|e(T_{\Omega,\alpha,\varepsilon}f)e\|_\infty\le\lambda,\qquad \varphi(\dsone_{\cN}-e)\le C_{d,\alpha}C_\Omega\lambda^{-1}\|f\|_1. \numberthis\label{eq:main}
\end{align*}
The constant depends only on $d$ and $\alpha$, and $e$ is independent of $\varepsilon$.
\end{theorem}

\begin{remark}
When $\cM=\bC$ with its usual trace, each projection is the indicator
of a measurable set. Thus Theorem~\ref{thm:main} yields the scalar estimate
\[
 \lambda\left|\left\{x\in\bR^d:
 \sup_{\varepsilon>0}|T_{\Omega,\alpha,\varepsilon}f(x)|>\lambda\right\}\right|
 \le C_{d,\alpha}C_\Omega\|f\|_1 .
\]
Indeed, for $M,\delta>0$, polar coordinates give
\[
 \sup_{z\in\bR^d}\int_{\substack{|x|<M\\|x-z|>\delta}}
 |K_{\Omega,\alpha}(x-z)|\dd x\le a_\Omega\log(3\max\{1,M/\delta\}).
\]
To see this, split into $|z|\le2M$ and $|z|>2M$. In the first case $|x-z|<3M$,
and in the second $(|z|+M)/(|z|-M)\le3$. Thus each truncated convolution maps
$L_1$ into $L_{1,\mathrm{loc}}$ and agrees by density with the extension in
Theorem~\ref{thm:main}. Taking $\delta=1/k$ for $k\ge1$ shows that the integral
is continuous in $\varepsilon>0$ for almost every $x$, so positive rational radii suffice.\end{remark}

When $|y|>1$, the error caused by replacing the exponential factor by $1$
is integrable. Near the origin, following the approach of Chen and
Ji~\cite{ChenJi26}, we estimate the cross terms arising from expanding
the square of the $L_2$ norm. For bounded blocks of $\Omega$, when the
radii corresponding to two kernels satisfy $2^k\le2^j\le1$ and the
distance between their centers is at least $2^k$,
Theorem~\ref{thm:SC} provides an additional decay factor
$2^{k\delta_\alpha}$, where $\delta_\alpha>0$.
In Section~\ref{sec:nonmax-proof}, we combine this estimate with the
microlocal estimates of Hong et al.~\cite{Hong26} to prove
Theorem~\ref{thm:nonmax}. In Section~\ref{sec:main-proof}, we arrange
the terms in descending order of their radii and use the method of
Cao and Li~\cite{CaoLi26} to control all partial sums simultaneously
by a single projection, thereby proving Theorem~\ref{thm:main}.

\subsection{Notation}

The smooth cutoff functions used in this paper are fixed in advance.
We write $A\lesssim B$ to mean $A\le CB$, where the constant $C$
depends only on $d$, $\alpha$, and the above smooth cutoff functions.
We write $A\approx B$ or $A\simeq B$ to mean that $A\lesssim B$ and
$B\lesssim A$ hold simultaneously. If $\overline E$ is a compact
subset of $U$, we write $E\Subset U$.

Denote by $\vsupp f$ the essential support of $f$ with respect to the
spatial variable, that is, the smallest closed set outside of which
$f$ vanishes almost everywhere. If $f=\dsone_Qf$ holds almost
everywhere, we say that $f$ is supported in the cube $Q$.
For a positive operator $A$, denote its support projection by
\(
\suppop A=\dsone_{(0,\infty)}(A).
\)

To simplify notation, we often omit the fixed parameter $\alpha$ and
abbreviate the corresponding kernels and operators as $K_{j,\omega}$,
$G_{j,k}^\omega$, and $S_N$. Our convention for the Fourier transform is
\[
\widehat f(\xi)=\int_{\bR^d}
e^{-2\pi\mathrm i x\cdot\xi}f(x)\dd x.
\]

\section{Main estimates}\label{sec:main-estimates}
In this section, we establish a two-center estimate for the correlation
kernel defined below. The estimate is uniform in the ratio of the two radii.
When the distance between the centers is at least the smaller radius $2^k$,
oscillation yields an additional decay factor $2^{k\delta_\alpha}$
for some $\delta_\alpha>0$.

Fix a nonnegative function $\chi\in C_c^\infty((1/2,2))$ such that
$\sum_{j\in\bZ}\chi(2^{-j}t)=1$ for all $t>0$.
For $\omega\in L_\infty(\sph)$, let
\begin{align*}
  K_{j,\omega}^{(\alpha)}(x)=e^{\mathrm i/|x|^\alpha}\omega(x')|x|^{-d}\chi(2^{-j}|x|), \qquad j\le0, \numberthis\label{eq:Kj}
\end{align*}
and for $k\le j\le0$, set
\begin{align*}
  G_{j,k}^{(\alpha,\omega)}(y,z) =\int_{\bR^d}K_{k,\omega}^{(\alpha)}(x-y)\overline{K_{j,\omega}^{(\alpha)}(x-z)}\dd x. \numberthis\label{eq:G}
\end{align*}

\begin{theorem}\label{thm:SC}
Fix $\alpha>0$. Let $\omega\in L_\infty(\sph)$, $k\le j\le0$, $r_0=2^k$ and $R=2^j$.
Then $G_{j,k}^{(\alpha,\omega)}(y,z)=0$ whenever $|y-z|>4R$,
and there exists $\delta_\alpha>0$ such that for $y\ne z$,
\begin{align*}
  |G_{j,k}^{(\alpha,\omega)}(y,z)| \lesssim_{\alpha,d}\|\omega\|_\infty^2R^{-d} \min\left\{1, \left(1+\frac{r_0}{|y-z|}\right)^8r_0^{\delta_\alpha}\right\}. \numberthis\label{eq:SC}
\end{align*}
On the diagonal we have the size estimate
$|G_{j,k}^{(\alpha,\omega)}(y,y)|\lesssim_d\|\omega\|_\infty^2R^{-d}$.
All implicit constants are independent of $R/r_0$.
\end{theorem}

To prove Theorem~\ref{thm:SC}, we first change variables so that the two factors involving $\omega$
depend on separate variables. Where the mixed derivative of the phase is small, we
estimate the area of the region directly.
We cover the remaining region by small rectangles and apply the following oscillatory
integral estimate on each of them.

\begin{lemma}[{\cite[Lemma~4.5]{ChenJi26}}]\label{lem:rectangle}
Let $U,V$ be intervals of length at most $1$, let $\Phi\in C^3(U\times V)$ be real-valued,
and let $a\in C_c^1(U\times V)$. If $\Phi_{uv}$ has constant sign throughout $U\times V$ and
\begin{align*}
  |\Phi_{uv}|\ge\lambda_0\ge2,\qquad |\Phi_{uvv}|\le M_\Phi\lambda_0,
\end{align*}
then the operator $\cV F(u)=\int_V e^{\mathrm i\Phi(u,v)}a(u,v)F(v)\dd v$ satisfies
\begin{align*}
  \|\cV\|_{2\to2} \lesssim\bigl(\|a\|_\infty+\|\partial_va\|_\infty\bigr) (1+M_\Phi)^{1/2}\lambda_0^{-1/4}. \numberthis\label{eq:rectangle}
\end{align*}
\end{lemma}

To estimate the region where the mixed derivative is small, we first recall the
polynomial sublevel set estimate
of Chen and Ji~\cite[Lemma~4.1]{ChenJi26}.
\begin{lemma}\label{lem:poly-sublevel}
For a fixed rectangle $D_0\subset\bR^2$ and any nonzero real polynomial $P$ of degree
at most $7$, we have
\begin{align*}
  \bigl|\{(p,t)\in D_0:|P(p,t)|\le\tau\|P\|_{\mathrm{coef}}\}\bigr| \lesssim\tau^{1/7},\qquad 0<\tau\le1, \numberthis\label{eq:poly-sublevel}
\end{align*}
where $\|P\|_{\mathrm{coef}}$ denotes the sum of the absolute values of the coefficients of $P$.
\end{lemma}

After the change of variables, the function $F_{\alpha,h}$ defined below appears as a
factor in the mixed derivative of the phase,
as seen in \eqref{eq:sc-mixed}. We need a sublevel set estimate uniform in $h>0$.
\begin{lemma}\label{lem:sc-smallset}
Fix $\alpha>0$. Let
\begin{align*}
  a_0=(p^2+t^2)^{1/2},\qquad a_1=((p-h)^2+t^2)^{1/2},
\end{align*}
and define
\begin{align*}
  F_{\alpha,h}(p,t) =\frac{\alpha-1}{h}(a_0^{-\alpha}-a_1^{-\alpha}) -\alpha\left(\frac{p}{a_0^{\alpha+2}}+\frac{p-h}{a_1^{\alpha+2}}\right), \qquad h>0.
\end{align*}
Set
\begin{align*}
  D_h=\{(p,t): |p|\le2,\ 0\le t\le2,\ a_0\ge\tfrac12,\ a_1\ge\tfrac12\}.
\end{align*}
Then there exist an integer $m_\alpha\ge1$ and a constant $C_\alpha$ such that for all
$h>0$ and $0<\mu\le1$,
\begin{align*}
  \bigl|\{(p,t)\in D_h: |F_{\alpha,h}(p,t)|\le\mu\min(h,1)\}\bigr| \le C_\alpha\mu^{1/m_\alpha}. \numberthis\label{eq:sc-smallset}
\end{align*}
When $\alpha=1$, Lemma~\ref{lem:poly-sublevel} allows us to take $m_1=7$.
\end{lemma}

\begin{proof}
Let $g(p,t)=(p^2+t^2)^{-\alpha/2}$. It follows from
\begin{align*}
  F_{\alpha,h}(p,t) =(\alpha-1)\frac{g(p,t)-g(p-h,t)}{h} +\partial_p g(p,t)+\partial_p g(p-h,t)
\end{align*}
that as $h\downarrow0$ and $h\to\infty$, respectively, $F_{\alpha,h}$ converges to
\begin{align*}
  F_{\alpha,0}=(\alpha+1)\partial_p g,\qquad F_{\alpha,\infty}=\partial_p g.
\end{align*}
Both limits hold uniformly on compact subsets of $\bR^2\setminus\{(0,0)\}$,
and the same is true after differentiation of any order in $(p,t)$.

We compactify the range of $h$ by setting $s=h/(1+h)$. Consider the compact set
\begin{align*}
  K=\overline{\bigl\{(p,t,h/(1+h)):h>0,\ (p,t)\in D_h\bigr\}}.
\end{align*}
Set $G(p,t,s)=F_{\alpha,s/(1-s)}(p,t)$ for $0<s<1$,
$G(\cdot,0)=F_{\alpha,0}$ and $G(\cdot,1)=F_{\alpha,\infty}$.
By the preceding convergence and the definition of $D_h$, $G$ and all its derivatives in $(p,t)$
are continuous in a neighborhood of $K$ in $\bR^2\times[0,1]$.

For each $h>0$, $F_{\alpha,h}$ is real-analytic on the connected open set
$\bR^2\setminus\{(0,0),(h,0)\}$, and
\begin{align*}
  \lim_{p\downarrow0}p^{\alpha+1}F_{\alpha,h}(p,0)=-\alpha\ne0.
\end{align*}
Therefore $F_{\alpha,h}$ is not a constant function. The two limit functions are also
nonconstant real-analytic functions. Fix $(p,t,s)\in K$. The Taylor expansion of
$G(\cdot,s)$ at $(p,t)$ contains a nonzero homogeneous term $H_q$ of degree $q\ge1$.
Otherwise, real analyticity implies that $G(\cdot,s)$ is identically equal to a
constant on its domain. Take a unit vector $v$ such that $H_q(v)\ne0$; then
$\partial_v^qG=q!H_q(v)\ne0$.

By continuity and compactness, one can cover $K$ with finitely many sets. Denote these
sets by $B_j\times I_j$, where $B_j$ is an open disk and $I_j$ is an interval in
$[0,1]$. This cover can be chosen so that for each $j$, there exist a unit vector
$v_j$, an integer $q_j\ge1$, and a constant $c_j>0$ satisfying
\begin{align*}
  |\partial_{v_j}^{q_j}G(p,t,s)|\ge c_j,\qquad (p,t,s)\in B_j\times I_j.
\end{align*}
Let $m_\alpha=\max_j q_j$. Fix $h>0$. For each $j$, if $h/(1+h)\in I_j$, apply the
one-dimensional sublevel-set estimate to the intersections of $B_j$ with the lines
parallel to $v_j$. Fubini's theorem then gives
\begin{align*}
  \bigl|\{(p,t)\in B_j:|F_{\alpha,h}(p,t)|\le\tau\}\bigr| \lesssim_\alpha \tau^{1/q_j}\le\tau^{1/m_\alpha}, \qquad 0<\tau\le1.
\end{align*}
Summing over these $j$ and taking $\tau=\mu\min(h,1)\le\mu$ yields \eqref{eq:sc-smallset}.

When $\alpha=1$, Lemma~\ref{lem:poly-sublevel} gives an explicit exponent. Let
\begin{align*}
  P_h=p^2a_1^6-(p-h)^2a_0^6 =-F_{1,h}a_0^3a_1^3\bigl(pa_1^3-(p-h)a_0^3\bigr).
\end{align*}
The degree-eight terms cancel each other, while the coefficients of $pt^6$ and $p^2$
are $2h$ and $h^6$, respectively. Hence
\begin{align*}
  \deg P_h\le7,\qquad \|P_h\|_{\mathrm{coef}}\ge 2h+h^6\gtrsim(1+h)^6\min(h,1).
\end{align*}
On $D_h$, $a_0\lesssim1$ and $a_1\lesssim1+h$, so $|P_h|\lesssim(1+h)^6|F_{1,h}|$.
Taking $D_0=[-2,2]\times[0,2]$, we obtain
\begin{align*}
  &\bigl|\{(p,t)\in D_h:|F_{1,h}|\le\mu\min(h,1)\}\bigr|\le\bigl|\{(p,t)\in D_0:|P_h|\le C\mu\|P_h\|_{\mathrm{coef}}\}\bigr| \lesssim\mu^{1/7}.
\end{align*}
The last inequality follows from Lemma~\ref{lem:poly-sublevel} if $C\mu\le1$ and from
$|D_0|=8$ if $C\mu>1$.
Thus we may take $m_1=7$.
\end{proof}

\begin{proof}[Proof of Theorem~\ref{thm:SC}]
We first establish the size and support estimates. By \eqref{eq:G},
\begin{align*}
  \begin{aligned}
    |G_{j,k}^{(\alpha,\omega)}(y,z)| &\le\int_{\bR^d}|K_{k,\omega}^{(\alpha)}(x-y)| |K_{j,\omega}^{(\alpha)}(x-z)|\dd x \\
    &\le\|K_{j,\omega}^{(\alpha)}\|_\infty \int_{\bR^d}|K_{k,\omega}^{(\alpha)}(x-y)|\dd x =\|K_{j,\omega}^{(\alpha)}\|_\infty \|K_{k,\omega}^{(\alpha)}\|_1 \lesssim_d\|\omega\|_\infty^2R^{-d}.
  \end{aligned} \numberthis\label{eq:sc-direct}
\end{align*}
Moreover, whenever the integrand is nonzero, we must have $|x-y|\le2r_0$ and
$|x-z|\le2R$, and hence $|y-z|\le4R$. Therefore, the equality
$G_{j,k}^{(\alpha,\omega)}(y,z)=0$ holds when $|y-z|>4R$. This proves the assertion
about the support as well as the estimate for $y=z$. It remains only to prove the
decay estimate in \eqref{eq:SC} for $y\ne z$.

Write $\ell=|y-z|$, and set
\begin{align*}
  e=\frac{z-y}{\ell},\qquad h=\frac{\ell}{r_0},\qquad L=\max(1,h),\qquad q=\frac{r_0}{R}.
\end{align*}
Use cylindrical coordinates with axis through $y$ and $z$, taking $r_0$ as the unit of length. Thus
\begin{align*}
  x=y+r_0(pe+t\theta)=z+r_0((p-h)e+t\theta),\qquad p\in\bR,\quad t>0,\quad\theta\in\Sigma_e=e^\perp\cap\sph.
\end{align*}
Then $\dd x=r_0^dt^{d-2}\dd p\dd t\dd\sigma_e(\theta)$.
When $d=2$, $\Sigma_e$ consists of two points and $\sigma_e$ is counting measure. Set
\begin{align*}
  a_0=\sqrt{p^2+t^2},\qquad a_1=\sqrt{(p-h)^2+t^2}.
\end{align*}
Then $|x-y|=r_0a_0$ and $|x-z|=r_0a_1$. Since $r_0=qR$, we have
\begin{align*}
  \frac{\chi(|x-y|/r_0)}{|x-y|^d} \frac{\chi(|x-z|/R)}{|x-z|^d}\dd x =R^{-d}\frac{\chi(a_0)\chi(qa_1)}{a_0^d(qa_1)^d} t^{d-2}\dd p\dd t\dd\sigma_e(\theta).
\end{align*}
Consequently,
\begin{align*}
  \begin{aligned}
    G_{j,k}^{(\alpha,\omega)}(y,z) &=R^{-d}\int_{\Sigma_e}\int_{\bR}\int_0^\infty e^{\mathrm i r_0^{-\alpha}(a_0^{-\alpha}-a_1^{-\alpha})} \omega\left(\frac{pe+t\theta}{a_0}\right) \overline{\omega\left(\frac{(p-h)e+t\theta}{a_1}\right)} \\
    &\qquad\times \frac{\chi(a_0)\chi(qa_1)}{a_0^d(qa_1)^d} t^{d-2}\dd t\dd p\dd\sigma_e(\theta).
  \end{aligned} \numberthis\label{eq:sc-cylinder-integral}
\end{align*}
On the support of the cutoffs,
\begin{align*}
  |p|\le2,\qquad0<t\le2,\qquad \tfrac12\le a_0\le2,\qquad\tfrac12\le qa_1\le2. \numberthis\label{eq:sc-support-pt}
\end{align*}
In particular, $a_1\ge1/2$ and
\begin{align*}
  \left|\frac{\chi(a_0)\chi(qa_1)}{a_0^d(qa_1)^d}\right|\lesssim1.
\end{align*}
Since $\omega$ is only assumed to be bounded, we separate the two factors involving
$\omega$ in \eqref{eq:sc-cylinder-integral} to avoid differentiating it.
Fix $\theta$ and set
\begin{align*}
  u=\frac pt,\qquad v=\frac{p-h}{Lt}. \numberthis\label{eq:sc-uv}
\end{align*}
Then
\begin{align*}
  t=\frac h{u-Lv},\qquad p=\frac{hu}{u-Lv},\qquad \left|\frac{\partial(p,t)}{\partial(u,v)}\right| =\frac{Lt^3}{h},\qquad u-Lv>0,
\end{align*}
and
\begin{align*}
  a_0=t\sqrt{1+u^2},\qquad a_1=t\sqrt{1+L^2v^2}.
\end{align*}
These two factors now take the form
\begin{align*}
  F_\theta(u)=\omega\left(\frac{ue+\theta}{\sqrt{1+u^2}}\right), \qquad H_\theta(v)=\overline{\omega\left(\frac{Lve+\theta}{\sqrt{1+L^2v^2}}\right)},
\end{align*}
with $|F_\theta|,|H_\theta|\le\|\omega\|_\infty$. The phase becomes
\begin{align*}
  \Phi_\alpha(u,v) =r_0^{-\alpha}(a_0^{-\alpha}-a_1^{-\alpha}) =\frac{(u-Lv)^\alpha}{r_0^\alpha h^\alpha} \left[(1+u^2)^{-\alpha/2} -(1+L^2v^2)^{-\alpha/2}\right]. \numberthis\label{eq:sc-phase}
\end{align*}
Therefore $G_{j,k}^{(\alpha,\omega)}(y,z)=\int_{\Sigma_e}I_\theta\dd\sigma_e(\theta)$, where
\begin{align*}
  I_\theta=R^{-d}\iint_{u-Lv>0} e^{\mathrm i\Phi_\alpha(u,v)}F_\theta(u)H_\theta(v) \frac{Lt^{d+1}}h\frac{\chi(a_0)\chi(qa_1)}{a_0^d(qa_1)^d} \dd u\dd v. \numberthis\label{eq:sc-Itheta}
\end{align*}
To apply Lemma~\ref{lem:rectangle}, we need to give a lower bound for
$|\partial_u\partial_v\Phi_\alpha|$ and an upper bound for
$|\partial_u\partial_v^2\Phi_\alpha|$. Differentiating \eqref{eq:sc-phase} gives
\begin{align*}
  \partial_u\partial_v\Phi_\alpha(u,v) =-\frac{\alpha Lr_0^{-\alpha}t^2}{h}F_{\alpha,h}(p,t), \numberthis\label{eq:sc-mixed}
\end{align*}
where $F_{\alpha,h}$ is defined in Lemma~\ref{lem:sc-smallset}.
Differentiating once more with respect to $v$, we obtain
\begin{align*}
  \partial_u\partial_v^2\Phi_\alpha(u,v) =-\frac{\alpha L^2r_0^{-\alpha}t^3}{h^2} \left(2F_{\alpha,h}+p\partial_pF_{\alpha,h} +t\partial_tF_{\alpha,h}\right). \numberthis\label{eq:sc-third}
\end{align*}

By \eqref{eq:sc-mixed}, to bound $|\partial_u\partial_v\Phi_\alpha|$ from below,
it suffices to bound both $t$ and $|F_{\alpha,h}|$ from below.
Fix $0<\varepsilon,\mu\le1$. Working in the $(p,t)$ variables, we first estimate the
contribution from the region
where either $t$ or $|F_{\alpha,h}|$ is small.

By \eqref{eq:sc-support-pt}, the cutoffs are supported in $D_h$, where $t^{d-2}\lesssim_d1$.
Thus the contribution to $I_\theta$ from $|F_{\alpha,h}|\le2\mu\min(h,1)$ is at most
\begin{align*}
  CR^{-d}\|\omega\|_\infty^2\mu^{1/m_\alpha}.
\end{align*}
This follows from Lemma~\ref{lem:sc-smallset} when $2\mu\le1$ and from $|D_h|\le8$ when $2\mu>1$.
Let $I_{\theta,\varepsilon}$ denote the contribution to $I_\theta$ from $t\le2\varepsilon$.
Taking absolute values in the integrand gives
\begin{align*}
  |I_{\theta,\varepsilon}|\lesssim R^{-d}\|\omega\|_\infty^2 \int_{-2}^2\int_0^{2\varepsilon}t^{d-2}\dd t\dd p \lesssim_d R^{-d}\|\omega\|_\infty^2\varepsilon^{d-1}.
\end{align*}
Hence the total contribution from these two regions is at most
\begin{align*}
  CR^{-d}\|\omega\|_\infty^2 \bigl(\varepsilon^{d-1}+\mu^{1/m_\alpha}\bigr). \numberthis\label{eq:sc-discarded}
\end{align*}

We now turn to the remaining integral. To allow for smooth cutoffs, we require only
that on the support of the truncated amplitude,
\begin{align*}
  t\ge\varepsilon,\qquad |F_{\alpha,h}(p,t)|\ge\mu\min(h,1).
\end{align*}
Since $L\min(h,1)=h$, it follows from \eqref{eq:sc-mixed} that
\begin{align*}
  |\partial_u\partial_v\Phi_\alpha(u,v)| \ge c_\alpha r_0^{-\alpha}\varepsilon^2\mu.
\end{align*}
Lemma~\ref{lem:rectangle} requires the mixed derivative to have constant sign and to
be bounded away from zero on the entire rectangle.
To determine the size of the rectangles, we first estimate the variation of $p$, $t$
and $F_{\alpha,h}$ with respect to $u$ and $v$.

By \eqref{eq:sc-uv},
\begin{align*}
  t_u=-\frac{t^2}h,\qquad t_v=\frac{Lt^2}h,\qquad p_u=t-\frac{pt}h,\qquad p_v=\frac{Lpt}h. \numberthis\label{eq:sc-coordinate-derivatives}
\end{align*}
For $|p|<4$ and $0<t<4$, \eqref{eq:sc-coordinate-derivatives} gives
\begin{align*}
  |p_u|+|p_v|+|t_u|+|t_v|\lesssim1+h^{-1}.
\end{align*}

We next estimate the first derivatives of $F_{\alpha,h}$. Suppose in addition that $a_0,a_1>1/4$.
For $0<h\le1/8$, the identity
\begin{align*}
  \frac{a_0^{-\alpha}-a_1^{-\alpha}}h =-\alpha\int_0^1 \frac{p-sh}{((p-sh)^2+t^2)^{(\alpha+2)/2}}\dd s
\end{align*}
and the bound $\sqrt{(p-sh)^2+t^2}\ge a_0-h>1/8$ show that the difference quotient and
its first derivatives are uniformly bounded.
For $h\ge1/8$, we estimate directly using $a_0,a_1>1/4$ and, when $h>8$, also $a_1\ge h/2$.
Thus
\begin{align*}
  |F_{\alpha,h}(p,t)| +|\partial_pF_{\alpha,h}(p,t)| +|\partial_tF_{\alpha,h}(p,t)| \lesssim_\alpha1
\end{align*}
whenever $|p|<4$, $0<t<4$ and $a_0,a_1>1/4$. Let
\begin{align*}
  B_{\alpha,h}(u,v) =\frac{F_{\alpha,h}(p(u,v),t(u,v))}{\min(h,1)}.
\end{align*}
By the chain rule and the preceding derivative estimates, we obtain
\begin{align*}
  |\nabla_{u,v}B_{\alpha,h}(u,v)| \lesssim_\alpha(1+h^{-1})^2. \numberthis\label{eq:sc-B-gradient}
\end{align*}

Choose $\vartheta\in C^\infty(\bR)$ so that
\begin{align*}
  0\le\vartheta\le1,\qquad \vartheta(s)=0\quad(|s|\le1),\qquad \vartheta(s)=1\quad(|s|\ge2).
\end{align*}
Multiply the amplitude in \eqref{eq:sc-Itheta} by
$\vartheta(t/\varepsilon)\vartheta(B_{\alpha,h}(u,v)/\mu)$. The product of these two
cutoff functions equals $1$ unless $t\le2\varepsilon$ or
$|F_{\alpha,h}|\le2\mu\min(h,1)$, so the resulting error can be controlled by
\eqref{eq:sc-discarded}.

On the support of the truncated amplitude, $t\ge\varepsilon$ and
$|B_{\alpha,h}|\ge\mu$. Since $|p|\le2$ and $t\ge\varepsilon$, from $u=p/t$ and
$v=(p-h)/(Lt)$ we obtain $|u|\le2/\varepsilon$ and $|v|\le3/\varepsilon$. Hence this
support is contained in the following rectangle:
\begin{align*}
  [-2/\varepsilon,2/\varepsilon]\times[-3/\varepsilon,3/\varepsilon].
\end{align*}
To ensure that the oscillation of $B_{\alpha,h}$ on each square does not exceed
$\mu/2$, we take a grid of squares $Q_\nu$ whose sides are parallel to the coordinate
axes. By \eqref{eq:sc-B-gradient}, take the side length of the squares to be
\begin{align*}
  \Delta=c_\alpha\varepsilon\mu(1+h^{-1})^{-2}. \numberthis\label{eq:sc-grid-size}
\end{align*}
Choose a smooth partition of unity $\{\varrho_\nu\}$ subordinate to the family of
enlarged squares $2Q_\nu$ and satisfying
\begin{align*}
  \varrho_\nu\in C_c^\infty(2Q_\nu),\qquad 0\le\varrho_\nu\le1,\qquad \sum_\nu\varrho_\nu=1,\qquad |\nabla\varrho_\nu|\lesssim\Delta^{-1}.
\end{align*}
Here $c_\alpha>0$ is a sufficiently small constant independent of $\varepsilon,\mu,h$.
Retain only those squares $Q_\nu$ for which $2Q_\nu$ intersects the support of the
truncated amplitude. The sum of the corresponding functions $\varrho_\nu$ on this
support is still $1$. From the length and width of the rectangle we obtain
\begin{align*}
  \#\{\nu\} \lesssim (1+\varepsilon^{-1}\Delta^{-1})^2 \lesssim (1+h^{-1})^4\varepsilon^{-4}\mu^{-2}. \numberthis\label{eq:sc-grid-count}
\end{align*}

We next verify that the hypotheses of Lemma~\ref{lem:rectangle} hold on every
$4Q_\nu$. Fix a retained square $Q_\nu$. Pick a point $(u_0,v_0)$ in the
intersection of $2Q_\nu$ and the support of the truncated amplitude
function, and denote its corresponding coordinates by $(p_0,t_0)$.
For any $(u,v)\in4Q_\nu$, we have
\(
|u-u_0|+|v-v_0|\lesssim\Delta.
\)
From
\[
\frac1t=\frac{u-Lv}{h},\qquad
\frac1{t_0}=\frac{u_0-Lv_0}{h},
\]
it follows that
\[
\left|\frac1t-\frac1{t_0}\right|
\lesssim\frac{1+L}{h}\Delta
\lesssim(1+h^{-1})\Delta.
\]
Since $t_0\le2$, the choice of the mesh size $\Delta$ in
\eqref{eq:sc-grid-size} gives, for $c_\alpha$ sufficiently small,
\[
\left|\frac{t_0}{t}-1\right|
\lesssim(1+h^{-1})\Delta
\le Cc_\alpha\varepsilon\mu\le\frac12.
\]
Therefore, $t$ is well-defined and positive throughout $4Q_\nu$,
and satisfies
\(
\frac12t_0\le t\le2t_0,t\ge\varepsilon/2, t<4.
\)
Furthermore, from $p=ut$ and $|u_0|=|p_0|/t_0\le2/\varepsilon$,
we obtain
\begin{align*}
	|t-t_0|
	&\lesssim(1+h^{-1})\Delta\lesssim c_\alpha,\qquad |p-p_0|\le t|u-u_0|+|u_0||t-t_0|\lesssim\Delta+\varepsilon^{-1}(1+h^{-1})\Delta\lesssim c_\alpha.
\end{align*}
Shrinking $c_\alpha$ further, we can ensure that the image of
$4Q_\nu$ under the above coordinate transformation is contained
in the region
\(
|p|<4, a_0>\frac14, a_1>\frac14.
\)
Hence, the gradient estimate \eqref{eq:sc-B-gradient} for $B$
holds throughout $4Q_\nu$. By convexity, the segment
joining $(u_0,v_0)$ to $(u,v)$ lies in $4Q_\nu$.
Applying the mean value theorem along this segment and using \eqref{eq:sc-B-gradient}, we get
\begin{align*}
  |B_{\alpha,h}(u,v)-B_{\alpha,h}(u_0,v_0)| \le C_\alpha(1+h^{-1})^2\Delta\le\frac\mu2.
\end{align*}
Thus, throughout $4Q_\nu$,
\begin{align*}
	|F_{\alpha,h}(p,t)|\ge\frac\mu2\min(h,1),
\end{align*}
and $F_{\alpha,h}$ has the same sign as at $(p_0,t_0)$. Using
$t\ge\varepsilon/2$ and the bounds for $F_{\alpha,h}$ in
\eqref{eq:sc-mixed} and \eqref{eq:sc-third} gives
\begin{align*}
	|\partial_u\partial_v\Phi_\alpha| \ge c_\alpha r_0^{-\alpha}\varepsilon^2\mu, \qquad |\partial_u\partial_v^2\Phi_\alpha| \lesssim_\alpha r_0^{-\alpha}(1+h^{-1})^2. \numberthis\label{eq:sc-rectangle-derivatives}
\end{align*}

To estimate the amplitude and its $v$-derivative, write
\begin{align*}
  a(p,t)=\frac{Lt^{d+1}}h \frac{\chi(a_0)\chi(qa_1)}{a_0^d(qa_1)^d}. \numberthis\label{eq:sc-amplitude}
\end{align*}
From \eqref{eq:sc-support-pt} it follows that $|a(p,t)|\lesssim1+h^{-1}$. A direct
calculation gives
\begin{align*}
  \partial_va_0=\frac{Lta_0}{h},\qquad \partial_va_1=\frac{Lt[p(p-h)+t^2]}{ha_1}.
\end{align*}
By $|p(p-h)+t^2|\le a_0a_1$, on the support of the cutoffs we have
\begin{align*}
  |\partial_va_0|+|q\partial_va_1|\lesssim1+h^{-1}.
\end{align*}
Applying the product rule to $a(p,t)$ yields
\begin{align*}
  |\partial_va(p,t)|\lesssim(1+h^{-1})^2. \numberthis\label{eq:sc-amplitude-v}
\end{align*}

Let
\begin{align*}
  a_\nu(u,v)=a(p,t)\,\vartheta(t/\varepsilon)\, \vartheta(B_{\alpha,h}(u,v)/\mu)\,\varrho_\nu(u,v).
\end{align*}
Since
\begin{align*}
  |\partial_v(t/\varepsilon)| \lesssim\varepsilon^{-1}(1+h^{-1}),\qquad |\partial_v(B_{\alpha,h}/\mu)| \lesssim\mu^{-1}(1+h^{-1})^2,
\end{align*}
and $|\partial_v\varrho_\nu|\lesssim\Delta^{-1}$, the product rule together with
\eqref{eq:sc-grid-size} gives
\begin{align*}
  \|a_\nu\|_\infty+\|\partial_va_\nu\|_\infty \lesssim_\alpha (1+h^{-1})^3\varepsilon^{-1}\mu^{-1}. \numberthis\label{eq:sc-local-amplitude}
\end{align*}

Denote the interior of $4Q_\nu$ by $U_\nu\times V_\nu$.
By taking $c_\alpha$ sufficiently small, we can ensure that the lengths
of both intervals $U_\nu$ and $V_\nu$ do not exceed $1$.
Since the support of the amplitude function $a_\nu$ is a compact
subset of $2Q_\nu$, we have
\(
a_\nu\in C_c^1(U_\nu\times V_\nu).
\)
Moreover, the derivative estimates in
\eqref{eq:sc-rectangle-derivatives} hold throughout
$U_\nu\times V_\nu$.

Define the localized oscillatory integral operator
\[
(\cV_\nu F)(u)
=\int_{V_\nu}e^{\mathrm i\Phi_\alpha(u,v)}
a_\nu(u,v)F(v)\dd v,\qquad u\in U_\nu.
\]
Since $F_\theta$ depends only on $u$ and $H_\theta$ depends only
on $v$, the term corresponding to the square $Q_\nu$ can be written as
\[
R^{-d}\int_{U_\nu}
F_\theta(u)\bigl(\cV_\nu(H_\theta\dsone_{V_\nu})\bigr)(u)\dd u.
\]
By the Cauchy--Schwarz inequality, combined with
$|U_\nu|,|V_\nu|\le1$, we obtain
\begin{align*}
	&\left|\int_{U_\nu}
	F_\theta(u)\bigl(\cV_\nu(H_\theta\dsone_{V_\nu})\bigr)(u)\dd u\right|\le\|F_\theta\|_{L_2(U_\nu)}
	\|\cV_\nu\|_{2\to2}
	\|H_\theta\|_{L_2(V_\nu)}\le\|\omega\|_\infty^2\|\cV_\nu\|_{2\to2}.
\end{align*}
In view of \eqref{eq:sc-rectangle-derivatives}, we may take the parameters in
Lemma~\ref{lem:rectangle} to satisfy
\begin{align*}
  \lambda_0=c_\alpha r_0^{-\alpha}\varepsilon^2\mu, \qquad M_\Phi\lesssim_\alpha \frac{(1+h^{-1})^2}{\varepsilon^2\mu}.
\end{align*}
Assume for now that $\lambda_0\ge2$. We will verify this condition when we choose
$\varepsilon$ and $\mu$.
The rectangular oscillatory integral estimate in Lemma~\ref{lem:rectangle} and
\eqref{eq:sc-local-amplitude} yield
\begin{align*}
  \begin{aligned}
    \|\cV_\nu\|_{2\to2} &\lesssim_\alpha (1+h^{-1})^3\varepsilon^{-1}\mu^{-1} \left(1+\frac{(1+h^{-1})^2}{\varepsilon^2\mu}\right)^{1/2} (r_0^{-\alpha}\varepsilon^2\mu)^{-1/4} \\
    &\lesssim_\alpha (1+h^{-1})^4\varepsilon^{-5/2}\mu^{-7/4}r_0^{\alpha/4} \lesssim_\alpha (1+h^{-1})^4\varepsilon^{-3}\mu^{-2}r_0^{\alpha/4}.
  \end{aligned} \numberthis\label{eq:sc-local-operator}
\end{align*}
Since $|F_\theta|,|H_\theta|\le\|\omega\|_\infty$ and $|U_\nu|,|V_\nu|\le1$,
the contribution of each square is bounded by
\begin{align*}
  C_\alpha R^{-d}\|\omega\|_\infty^2 (1+h^{-1})^4\varepsilon^{-3}\mu^{-2}r_0^{\alpha/4}.
\end{align*}
Summing over $\nu$ and using \eqref{eq:sc-grid-count}, we bound the integral with the
truncated amplitude by
\begin{align*}
  CR^{-d}\|\omega\|_\infty^2 (1+h^{-1})^8\varepsilon^{-7}\mu^{-4}r_0^{\alpha/4}. \numberthis\label{eq:sc-retained-bound}
\end{align*}

Combining \eqref{eq:sc-discarded} and \eqref{eq:sc-retained-bound}, we obtain
\begin{align*}
  |I_\theta|\lesssim_{\alpha,d}R^{-d}\|\omega\|_\infty^2 \left[\varepsilon^{d-1}+\mu^{1/m_\alpha} +(1+h^{-1})^8\varepsilon^{-7}\mu^{-4}r_0^{\alpha/4}\right].
\end{align*}
To gain a positive power of $r_0$ in each of the three terms in brackets, choose
\begin{align*}
  \gamma_\alpha=\min\left\{\frac{\alpha}{88},\frac1{128}\right\}, \qquad \varepsilon=\mu=r_0^{\gamma_\alpha}.
\end{align*}
For $r_0$ sufficiently small, $c_\alpha r_0^{-\alpha+3\gamma_\alpha}\ge2$ and
\begin{align*}
  \varepsilon^{d-1}\le r_0^{\gamma_\alpha},\qquad \mu^{1/m_\alpha}=r_0^{\gamma_\alpha/m_\alpha},\qquad \varepsilon^{-7}\mu^{-4}r_0^{\alpha/4} =r_0^{\alpha/4-11\gamma_\alpha}.
\end{align*}
Define
\begin{align*}
  \delta_\alpha= \min\left\{(d-1)\gamma_\alpha,\, \frac{\gamma_\alpha}{m_\alpha},\, \frac{\alpha}{4}-11\gamma_\alpha\right\}>0. \numberthis\label{eq:delta-alpha}
\end{align*}
Then
\begin{align*}
  |I_\theta|\lesssim_{\alpha,d} R^{-d}\|\omega\|_\infty^2(1+h^{-1})^8r_0^{\delta_\alpha}.
\end{align*}
If $r_0$ is bounded away from zero, the same estimate follows by taking absolute
values in the inner integral
in \eqref{eq:sc-cylinder-integral} for fixed $\theta$ and using \eqref{eq:sc-support-pt}.
Integrating in $\theta$ and substituting $h^{-1}=r_0/|y-z|$, we obtain
\begin{align*}
  |G_{j,k}^{(\alpha,\omega)}(y,z)| \lesssim_{\alpha,d}R^{-d}\|\omega\|_\infty^2 \left(1+\frac{r_0}{|y-z|}\right)^8r_0^{\delta_\alpha}.
\end{align*}
Taking the minimum of this bound and \eqref{eq:sc-direct} proves \eqref{eq:SC}.
\end{proof}

\section{\texorpdfstring{Proof of Theorem~\ref*{thm:nonmax}}{Proof of Theorem 1.1}}\label{sec:nonmax-proof}
We first treat the large-radius part $j>0$. On these scales, replacing the oscillatory
factor by $1$ introduces an integrable error kernel.
The difficulty with the small-radius part $j\le0$ is that, as the radius decreases,
the oscillation of the phase becomes stronger and the radial derivatives of the kernel
grow more rapidly.
On the scales where the decay in the level difference compensates for this growth, we
use the microlocal estimates of Hong et al.~\cite{Hong26}.
On the remaining scales, we retain the oscillatory factor and apply
Theorem~\ref{thm:SC} to the correlation kernel.

By homogeneity, we may assume that $C_\Omega=1$, in which case $0<a_\Omega\le1$. Put
\begin{align*}
  \cN_{c,+}=\left\{f\in L_1(\cN)_+\cap\cN: \vsupp f\Subset\bR^d\right\}.
\end{align*}
By spatial and spectral truncation, $\cN_{c,+}$ is dense in $L_1(\cN)_+\cap L_2(\cN)$
with respect to the norm $\|\cdot\|_1+\|\cdot\|_2$.
Fix $f\in\cN_{c,+}$ and $\lambda>0$. To estimate the small-radius part, we apply the
noncommutative Calder\'on--Zygmund decomposition to $f$ at height $\lambda$. We begin
with a few facts about distribution functions and the decomposition used below.

\begin{lemma}[{\cite[\S1.5, Proposition~2.2, Lemmas~2.5--2.6, 3.4]{FK86}}]\label{nm:lem:distribution}
Let $X,Y\in L_0(\cN)$, $a,b,t>0$ and $e\in\cP(\cN)$. Then
\begin{align*}
  d_{a+b}(X+Y)&\le d_a(X)+d_b(Y), \numberthis\label{nm:eq:dist-sum} \\
  d_t(X)&\le t^{-p}\|X\|_p^p\quad(X\in L_p(\cN),\ 0<p<\infty), \numberthis\label{nm:eq:cheby} \\
  d_t(X)&\le2\varphi(\dsone_{\cN}-e)+d_{t/3}(eXe). \numberthis\label{nm:eq:compression}
\end{align*}
For $A,B\in\cN$ and $X\in L_p(\cN)$ we have
$\|AXB\|_p\le\|A\|_\infty\|X\|_p\|B\|_\infty$. If $X_m\to X$ in measure, then
\begin{align*}
  \|X\|_{1,\infty}\le\liminf_{m\to\infty}\|X_m\|_{1,\infty}. \numberthis\label{nm:eq:weak-fatou}
\end{align*}
To see \eqref{nm:eq:compression}, write $X=eXe+e^\perp X+eXe^\perp$ and use
\eqref{nm:eq:dist-sum} together with
$d_t(e^\perp X),d_t(eXe^\perp)\le\varphi(e^\perp)$.
\end{lemma}

Let $\cQ_k$ denote the family of standard dyadic cubes of side length $2^{-k}$,
$\cQ=\bigcup_{k\in\bZ}\cQ_k$, and $\sigma_k$ the $\sigma$-algebra generated by $\cQ_k$.
Set
\begin{align*}
  \cN_k=L_\infty(\bR^d,\sigma_k)\overline\otimes\cM, \qquad f_k=\bE_k f=\sum_{Q\in\cQ_k}f_Q\dsone_Q, \qquad f_Q=\frac1{|Q|}\int_Q f(x)\dd x,
\end{align*}
where $\bE_k$ is the trace-preserving conditional expectation onto $\cN_k$. Write
$df_k=f_k-f_{k-1}$.
For $f$ as above, there exists an integer $m_\lambda(f)$ such that
$f_k\le\lambda\dsone_{\cN}$ for all $k\le m_\lambda(f)$.
Define Cuculescu's projections recursively by
\begin{align*}
  q_k= \begin{cases}
    \dsone_{\cN}, & k\le m_\lambda(f),\\ \dsone_{[0,\lambda]}(q_{k-1}f_kq_{k-1}), & k>m_\lambda(f).
  \end{cases} \numberthis\label{nm:eq:cuculescu}
\end{align*}
The spectral projection in the second line is taken in the algebra $q_{k-1}\cN q_{k-1}$. Let
\begin{align*}
  p_k=q_{k-1}-q_k=\sum_{Q\in\cQ_k}p_Q\dsone_Q, \qquad q=\bigwedge_kq_k,\qquad \sum_kp_k=\dsone_{\cN}-q. \numberthis\label{nm:eq:p-projections}
\end{align*}
The projections $p_k$ are pairwise orthogonal and satisfy
\begin{align*}
  q_kf_kq_k\le\lambda q_k, \qquad \lambda p_k\le p_kf_kp_k\le2^d\lambda p_k. \numberthis\label{nm:eq:stopping-bounds}
\end{align*}

We now recall Parcet's noncommutative Calder\'on--Zygmund decomposition~\cite{Par09}.
\begin{lemma}\label{nm:lem:CZ}
With the notation above, set
\begin{align*}
  \zeta=\dsone_{\cN}-\bigvee_{Q\in\cQ}p_Q\dsone_{513Q}.
\end{align*}
Then $f=g+b+h$, where $h=\gof+\bof$ and
\begin{align*}
  g&=qfq+\sum_kp_kf_kp_k,\quad b=\sum_k b_k,\quad b_k=p_k(f-f_k)p_k, \numberthis\label{nm:eq:CZ-diag} \\
  \gof&=\sum_{r\ge1}\sum_kg_{k,r},\quad g_{k,r}=p_kdf_{k+r}q_{k+r-1}+q_{k+r-1}df_{k+r}p_k, \numberthis\label{nm:eq:CZ-goff} \\
  \bof&=\sum_{r\ge1}\sum_kb_{k,r},\quad b_{k,r}=p_k(f-f_{k+r})p_{k+r}+p_{k+r}(f-f_{k+r})p_k. \numberthis\label{nm:eq:CZ-boff}
\end{align*}
Here $513Q$ denotes the cube concentric with $Q$ and of side length $513\ell(Q)$.
This decomposition has the following properties.
\begin{enumerate}
\item $\varphi(\dsone_{\cN}-\zeta)\le513^d\lambda^{-1}\|f\|_1$.
\item $\|g\|_1\le\|f\|_1$ and $\|g\|_\infty\le2^d\lambda$.
\item $\int_Qb_k(x)\dd x=0$ for every $Q\in\cQ_k$, and $\sum_k\|b_k\|_1\le2\|f\|_1$.
\item $\sup_{r\ge1}\sum_k\|g_{k,r}\|_2^2\le C_{d,\alpha}\lambda\|f\|_1$.
\item $\sup_{r\ge1}\sum_k\|b_{k,r}\|_1\le C_{d,\alpha}\|f\|_1$.
\item If $x\in513Q$, then $\zeta(x)p_Q=0=p_Q\zeta(x)$.
\end{enumerate}
\end{lemma}

To treat the diagonal and off-diagonal bad terms together, we write
\begin{align*}
  b_{k,0}=b_k, \qquad h_{k,r}=g_{k,r}+b_{k,r}\quad(r\ge1). \numberthis\label{nm:eq:bzero}
\end{align*}
By the properties of conditional expectations and the definitions of
$g_{k,r}$ and $b_{k,r}$ in
\eqref{nm:eq:CZ-goff}--\eqref{nm:eq:CZ-boff}, we obtain the following
cancellation properties
\begin{align*}
	\begin{aligned}
		\bE_{k+r}b_{k,r}&=0\quad(r\ge0),\qquad \bE_{k+r-1}g_{k,r}&=0,\qquad \bE_{k+r}g_{k,r}=g_{k,r}\quad(r\ge1).
	\end{aligned}
	\numberthis\label{nm:eq:cancellation}
\end{align*}

In what follows, we first estimate finite partial sums. In the case of
grouped sums, truncation is performed only at the end of each group.
Since the resulting estimates are uniform with respect to the truncation
parameters, the corresponding estimates follow by taking limits.

\subsection{The large-scale part \texorpdfstring{$j>0$}{j > 0}}

Extending the definition of $K_{j,\omega}$ in \eqref{eq:Kj} to all
$j\in\bZ$, we set
\begin{align*}
	\psi(t)=\sum_{j\le0}\chi(2^{-j}t),\qquad
	S_{\Omega,\alpha}f=\sum_{j\le0}K_{j,\Omega}*f.
	\numberthis\label{nm:eq:psi-local}
\end{align*}

From the support property of $\chi$ and the partition of unity property,
we have $0\le\psi\le1$, and
\(
\psi=1\text{ on }(0,1],
\psi=0\text{ on }[2,\infty),
\)
and moreover
\(
\sum_{j>0}\chi(2^{-j}t)=1-\psi(t).
\)

On the support of $1-\psi$, we have
\(
\left|e^{\mathrm i/t^\alpha}-1\right|\le t^{-\alpha}.
\)
Writing the oscillatory factor as
\(
e^{\mathrm i/t^\alpha}
=1+\left(e^{\mathrm i/t^\alpha}-1\right),
\)
we obtain
\begin{align*}
	\begin{aligned}
		\sum_{j>0}K_{j,\Omega}*f(x)
		&=\int_{\bR^d}(1-\psi(|y|))e^{\mathrm i/|y|^\alpha}
		\frac{\Omega(y')}{|y|^d}f(x-y)\dd y\\
		&=\int_{\bR^d}(1-\psi(|y|))
		\frac{\Omega(y')}{|y|^d}f(x-y)\dd y
		+E_{\Omega,\alpha}f(x)\\
		&=U_\Omega f(x)-U_{\Omega,\psi}f(x)
		+E_{\Omega,\alpha}f(x).
	\end{aligned}
	\numberthis\label{nm:eq:far}
\end{align*}
Here $U_\Omega$ is the nonoscillatory rough homogeneous singular integral and
$U_{\Omega,\psi}$ is its fixed local truncation, given by
\begin{align*}
  U_\Omega f(x)=\pv\int_{\bR^d}\frac{\Omega(y')}{|y|^d}f(x-y)\dd y, \qquad U_{\Omega,\psi}f(x)=\pv\int_{\bR^d} \psi(|y|)\frac{\Omega(y')}{|y|^d}f(x-y)\dd y,
\end{align*}
and
\begin{align*}
  E_{\Omega,\alpha} f(x)=\int_{\bR^d} (1-\psi(|y|))(e^{\mathrm i/|y|^\alpha}-1) \frac{\Omega(y')}{|y|^d}f(x-y)\dd y.
\end{align*}
Thus
\begin{align*}
  T_{\Omega,\alpha}=S_{\Omega,\alpha}+U_\Omega-U_{\Omega,\psi}+E_{\Omega,\alpha}. \numberthis\label{nm:eq:main-decomposition}
\end{align*}
We defer the convergence of the series for $S_{\Omega,\alpha}$ on $L_2(\cN)$ to the
next subsection. For the large radii we shall apply Lemma~\ref{nm:lem:Hong11}. The
multiplier hypothesis follows from the classical $L_2$ estimate for rough homogeneous
kernels~\cite{CZ56,GS99}, which we recall here.

\begin{lemma}\label{nm:lem:homogeneous-L2}
Suppose that $\Omega$ satisfies the hypotheses of Theorem~\ref{thm:nonmax}.
For $0<\varepsilon<R<\infty$, define
	\begin{align*}
  U_{\Omega,\varepsilon,R}u(x) =\int_{\varepsilon<|y|<R} \frac{\Omega(y')}{|y|^d}u(x-y)\dd y.
\end{align*}
Then
	\begin{align*}
  \sup_{0<\varepsilon<R<\infty} \|U_{\Omega,\varepsilon,R}\|_{L_2\to L_2} \lesssim_{d,\alpha} C_\Omega. \numberthis\label{nm:eq:homogeneous-trunc-L2}
\end{align*}
Moreover, $U_{\Omega,\varepsilon,R}$ converges strongly to $U_\Omega$ on $L_2$ as
$\varepsilon\downarrow0$ and $R\to\infty$.
For each fixed $\varepsilon>0$, $U_{\Omega,\varepsilon,R}$ also converges strongly on
$L_2$ as $R\to\infty$.
\end{lemma}

\begin{proof}
By the classical maximal truncation theorem of Calder\'on and Zygmund for rough
kernels and \cite[Section~6]{GS99}, we have
	\begin{align*}
  \|U_\Omega^*u\|_2 \lesssim_{d,\alpha} C_\Omega\|u\|_2,
\end{align*}
where
	\begin{align*}
  U_{\Omega,\varepsilon}u(x) =\int_{|y|>\varepsilon}\frac{\Omega(y')}{|y|^d}u(x-y)\dd y,\qquad U_\Omega^*u(x)=\sup_{\varepsilon>0}|U_{\Omega,\varepsilon}u(x)|.
\end{align*}
Since
	\begin{align*}
  U_{\Omega,\varepsilon,R} =U_{\Omega,\varepsilon}-U_{\Omega,R},
\end{align*}
we have
	\begin{align*}
  |U_{\Omega,\varepsilon,R}u(x)| \leq 2U_\Omega^*u(x).
\end{align*}
It follows that
	\begin{align*}
  \sup_{0<\varepsilon<R<\infty} \|U_{\Omega,\varepsilon,R}\|_{L_2\to L_2} \lesssim_{d,\alpha} C_\Omega,
\end{align*}
which proves \eqref{nm:eq:homogeneous-trunc-L2}.
	
For $u\in C_c^\infty(\bR^d)$, the mean zero condition on the sphere and local
cancellation imply that
$U_{\Omega,\varepsilon,R}u$ converges almost everywhere to $U_\Omega u$ as
$\varepsilon\downarrow0$ and $R\to\infty$.
Since
	\begin{align*}
  |U_{\Omega,\varepsilon,R}u| \leq 2U_\Omega^*u\in L_2,
\end{align*}
the dominated convergence theorem yields convergence in $L_2$.
The same argument applies as $R\to\infty$ with $\varepsilon>0$ fixed.
Density and uniform boundedness extend these conclusions to all $u\in L_2$.
\end{proof}

We estimate the three terms on the right-hand side of \eqref{nm:eq:far} separately.
Lemma~\ref{nm:lem:homogeneous-L2} gives the $L_2$ bound for $U_\Omega$.
To estimate $U_{\Omega,\psi}$, we express it as a weighted integral of truncated
operators over the truncation radius.
Indeed, $\psi$ is smooth and compactly supported, with
$\psi(t)=\int_t^\infty-\psi'(R)\dd R$.
Hence, for $\varepsilon>0$,
\begin{align*}
  U_{\Omega,\psi,\varepsilon}f =\int_0^\infty-\psi'(R)U_{\Omega,\varepsilon,R}f\dd R,
\end{align*}
where we set $U_{\Omega,\varepsilon,R}=0$ for $R\le\varepsilon$.
By \eqref{nm:eq:homogeneous-trunc-L2},
\begin{align*}
  \|U_{\Omega,\psi,\varepsilon}f\|_2 \lesssim_{d,\alpha} C_\Omega\|\psi'\|_{L_1(0,\infty)}\|f\|_2.
\end{align*}
Letting $\varepsilon\downarrow0$ and using the strong convergence in
Lemma~\ref{nm:lem:homogeneous-L2}, we obtain
\begin{align*}
  \|U_\Omega\|_{2\to2}+\|U_{\Omega,\psi}\|_{2\to2} \lesssim_{d,\alpha} C_\Omega. \numberthis\label{nm:eq:local-rough-L2}
\end{align*}
Since $1-\psi(t)=0$ for $t\le1$ and $|e^{\mathrm i/t^\alpha}-1|\le t^{-\alpha}$ for $t\ge1$,
Young's inequality gives
\begin{align*}
  \|E_{\Omega,\alpha} f\|_1\lesssim_\alpha a_\Omega\|f\|_1, \qquad \|E_{\Omega,\alpha} f\|_2\lesssim_\alpha a_\Omega\|f\|_2. \numberthis\label{nm:eq:integrable-L2-errors}
\end{align*}
Denote the kernel of the large-radius part by
\begin{align*}
  K_{\Omega,\alpha}^{>0}(y) =(1-\psi(|y|))e^{\mathrm i/|y|^\alpha}\frac{\Omega(y')}{|y|^d} =\sum_{j>0}K_{j,\Omega}(y).
\end{align*}
Combining \eqref{nm:eq:far}, \eqref{nm:eq:local-rough-L2}, and
\eqref{nm:eq:integrable-L2-errors}, we obtain
\begin{align*}
  \|\widehat K_{\Omega,\alpha}^{>0}\|_\infty =\|K_{\Omega,\alpha}^{>0}*\|_{L_2\to L_2} =\|U_\Omega-U_{\Omega,\psi}+E_{\Omega,\alpha}\|_{L_2(\bR^d)\to L_2(\bR^d)} \lesssim_{d,\alpha} C_\Omega=1. \numberthis\label{nm:eq:far-multiplier}
\end{align*}

In view of \eqref{nm:eq:far-multiplier}, it remains to verify the kernel conditions in
the following lemma.
\begin{lemma}[{\cite[Theorem~1.1]{Hong26}, see also \cite[Theorem~6.1]{CLW26}}]\label{nm:lem:Hong11}
Let $d\ge2$. Suppose that $K\in\cS'(\bR^d)$ is represented by a locally integrable
function away from the origin
and that $m=\widehat K\in L_\infty(\bR^d)$. Set
\begin{align*}
  V(\theta)=\sup_{R>0}\int_R^{2R}|K(t\theta)|t^{d-1}\dd t, \qquad W=\int_{\sph}V(\theta)\dd\sigma(\theta), \numberthis\label{nm:eq:V}
\end{align*}
\begin{align*}
  \eta(a)=\sup_{\substack{v>0\\R\ge av}} \int_{\sph}\int_R^{2R} |K((t-v)\theta)-K(t\theta)|t^{d-1}\dd t\dd\sigma(\theta) \quad(a\ge2), \numberthis\label{nm:eq:eta}
\end{align*}
and
\begin{align*}
  D=\int_2^\infty\eta(a)\frac{\dd a}{a}, \qquad L=\int_{\sph}V(\theta)(1+\log_+V(\theta))\dd\sigma(\theta). \numberthis\label{nm:eq:D-L}
\end{align*}
Here $\log_+u=\max\{0,\log u\}$ for $u>0$ and $\log_+0=0$. Write $\Lambda_K=1+D+W+L$.
If $D,L<\infty$, then the Fourier multiplier operator $T$ with symbol $m$ satisfies
\begin{align*}
  \|Tf\|_{1,\infty} \le C_d\bigl(\|m\|_\infty^2+\Lambda_K\bigr)\|f\|_1, \qquad f\in L_1(\cN). \numberthis\label{nm:eq:Hong11}
\end{align*}
The constant is independent of $\cM$.
\end{lemma}

We verify the remaining hypotheses of the lemma for $K_{\Omega,\alpha}^{>0}$. Put
\begin{align*}
  w_\alpha(t)=(1-\psi(t))e^{\mathrm i/t^\alpha}t^{-d}.
\end{align*}
Then $w_\alpha$ vanishes on $0<t\le1$ and satisfies
\begin{align*}
  |w_\alpha(t)|\lesssim_{d,\alpha} t^{-d}, \qquad |w_\alpha'(t)|\lesssim_{\alpha,d} t^{-d-1} \quad(t>0). \numberthis\label{nm:eq:far-derivative}
\end{align*}

By definition,
\begin{align*}
  V(\theta) =\sup_{R>0}\int_R^{2R} |K_{\Omega,\alpha}^{>0}(t\theta)|t^{d-1}\dd t.
\end{align*}
Since $K_{\Omega,\alpha}^{>0}(t\theta)=\Omega(\theta)w_\alpha(t)$, it follows from
\eqref{nm:eq:far-derivative} that
\begin{align*}
  V(\theta) \leq |\Omega(\theta)| \sup_{R>0}\int_R^{2R}t^{-1}\dd t \lesssim_{d,\alpha} |\Omega(\theta)|.
\end{align*}

To estimate $D$, we first show that $\eta(a)\lesssim_{d,\alpha}a_\Omega/a$.
Let $a\ge2$, $v>0$, and $R\ge av$.
For $R\le t\le2R$,
$t-v\geq t\left(1-\frac1a\right) \geq\frac t2.$
Applying \eqref{nm:eq:far-derivative} on $[t-v,t]$ and using the mean value theorem, we obtain
\begin{align*}
  |w_\alpha(t-v)-w_\alpha(t)| \leq v\sup_{s\in[t-v,t]}|w_\alpha'(s)|\lesssim_{\alpha,d}v(t-v)^{-d-1}\lesssim_{\alpha,d} vt^{-d-1}.
\end{align*}
Thus
\begin{align*}
  |K_{\Omega,\alpha}^{>0}((t-v)\theta)-K_{\Omega,\alpha}^{>0}(t\theta)|\lesssim_{\alpha,d}|\Omega(\theta)|vt^{-d-1}.
\end{align*}
It follows that
\begin{align*}
  \eta(a) \lesssim_{\alpha,d}a_\Omega \sup_{\substack{v>0\\R\geq av}} v\int_R^{2R}t^{-2}\dd t\lesssim_{\alpha,d} a_\Omega a^{-1}.
\end{align*}
In summary,
\begin{align*}
  V(\theta)\lesssim_{d,\alpha}|\Omega(\theta)|, \qquad \eta(a) \lesssim_{d,\alpha} a_\Omega a^{-1}. \numberthis
\end{align*}

Consequently, $W+D\lesssim_{\alpha,d} a_\Omega\le1$.
Since $a_\Omega\le1$, we have
$\log_+|\Omega(\theta)|\le\log(2+|\Omega(\theta)|/a_\Omega)$.
This and the definition of $C_\Omega$ yield $L\lesssim_{d,\alpha} C_\Omega=1$.
Thus $\Lambda_{K_{\Omega,\alpha}^{>0}}\lesssim_{d,\alpha}1$. By
\eqref{nm:eq:far-multiplier} and Lemma~\ref{nm:lem:Hong11},
\begin{align*}
  \|(U_\Omega-U_{\Omega,\psi}+E_{\Omega,\alpha})f\|_{1,\infty}\lesssim_{\alpha,d}\|f\|_1. \numberthis\label{nm:eq:far-weak}
\end{align*}
It remains to prove the same weak type estimate for $S_{\Omega,\alpha}$.

\subsection{The small-radius part \texorpdfstring{$j\le0$}{j <= 0} and the growth of radial derivatives}
\label{nm:subsec:small}

The oscillation becomes stronger as $j\to-\infty$.
We first use the second derivative test for oscillatory integrals to show that the
$L_2$ operator norms of the dyadic pieces are summable.

\begin{lemma}[{\cite[Chapter~VIII, Proposition~2]{Stein93}}]\label{nm:lem:vdc}
Let $[a,b]$ be a finite interval, $\Phi\in C^2([a,b],\bR)$, and $A\in C^1([a,b],\bC)$.
Suppose that $|\Phi''(t)|\ge\Lambda>0$ for all $t\in[a,b]$.
Then there exists an absolute constant $C$ such that
\begin{align*}
  \left|\int_a^b e^{\mathrm i\Phi(t)}A(t)\dd t\right| \le C\Lambda^{-1/2} \left(\|A\|_{L_\infty([a,b])}+\int_a^b|A'(t)|\dd t\right).
\end{align*}
\end{lemma}

Passing to polar coordinates $x=t\theta$ and setting $t=2^ju$, we obtain, for any
$\omega\in L_1(\sph)$ and $j\le0$,
\begin{align*}
  \widehat K_{j,\omega}(\xi) =\int_{\sph}\omega(\theta)\int_{1/2}^2 \frac{\chi(u)}u e^{\mathrm i(2^{-\alpha j}u^{-\alpha} -2\pi2^ju\langle\xi,\theta\rangle)} \dd u\dd\sigma(\theta). \numberthis\label{nm:eq:single-fourier-proof}
\end{align*}
Since
\begin{align*}
  \frac{\dd^2}{\dd u^2} \bigl(2^{-\alpha j}u^{-\alpha} -2\pi2^ju\langle\xi,\theta\rangle\bigr) =\alpha(\alpha+1)2^{-\alpha j}u^{-\alpha-2} \ge c_\alpha2^{-\alpha j}, \qquad\frac12\le u\le2,
\end{align*}
Lemma~\ref{nm:lem:vdc} gives
\begin{align*}
  \left|\int_{1/2}^2\frac{\chi(u)}u e^{\mathrm i(2^{-\alpha j}u^{-\alpha} -2\pi2^ju\langle\xi,\theta\rangle)}\dd u\right| \lesssim_\alpha2^{\alpha j/2}.
\end{align*}
Since the right side is independent of $\theta$, we can integrate against the absolute
value of the factor. Plancherel's theorem then gives the two estimates
\begin{align*}
  \|\widehat K_{j,\omega}\|_\infty \lesssim_\alpha2^{\alpha j/2}\|\omega\|_1,\qquad \|K_{j,\omega}*u\|_2 \lesssim_\alpha2^{\alpha j/2}\|\omega\|_1\|u\|_2. \numberthis\label{nm:eq:single-L2}
\end{align*}

To pass to $L_2(\cN)$, recall that $L_2(\cN) =L_2(\bR^d;L_2(\cM)),$ where $L_2(\cM)$
is a Hilbert space for the inner product $\langle a,b\rangle_{L_2(\cM)} =\tau(a^*b)$.

Let $H=L_2(\cM),$ and write $m_j(\xi)=\widehat K_{j,\Omega}(\xi)$, the kernel
$K_{j,\Omega}$ is scalar. Thus for $f\in L_2(\bR^d;H)$ we have
$\widehat{K_{j,\Omega}*f}(\xi) =m_j(\xi)\widehat f(\xi)$. Plancherel's theorem for $H$-valued functions gives
\begin{align*}
  \|K_{j,\Omega}*f\|_{L_2(\cN)}^2 &=\int_{\bR^d} |m_j(\xi)|^2 \|\widehat f(\xi)\|_H^2\dd\xi \leq \|m_j\|_{L_\infty(\bR^d)}^2 \int_{\bR^d} \|\widehat f(\xi)\|_H^2\dd\xi = \|m_j\|_{L_\infty(\bR^d)}^2 \|f\|_{L_2(\cN)}^2.
\end{align*}
In particular,
\begin{align*}
  \|K_{j,\Omega}*\|_{L_2(\cN)\to L_2(\cN)} \leq \|\widehat K_{j,\Omega}\|_{L_\infty(\bR^d)}.
\end{align*}
This proves \eqref{nm:eq:single-L2} on $L_2(\cN)$ without any change in the constant.
Summing in $j\le0$, we obtain
\begin{align*}
  \sum_{j\leq0} \|K_{j,\Omega}*\|_{L_2(\cN)\to L_2(\cN)} \lesssim_{d,\alpha} a_\Omega\sum_{j\leq0}2^{\alpha j/2} <\infty.
\end{align*}
Consequently the series for $S_{\Omega,\alpha}$ converges in operator norm, with
\begin{align*}
  \|S_{\Omega,\alpha}\|_{L_2(\cN)\to L_2(\cN)} \lesssim_{d,\alpha} a_\Omega. \numberthis\label{nm:eq:small-L2}
\end{align*}

For a finite set $I\subset\bZ_{\le0}$ we use the triangle inequality and
\eqref{nm:eq:single-L2} to get
\begin{align*}
  \left\|\sum_{j\in I}K_{j,\Omega}*\right\|_{L_2(\cN)\to L_2(\cN)} \le\sum_{j\in I}\|K_{j,\Omega}*\|_{L_2(\cN)\to L_2(\cN)} \lesssim_{d,\alpha}a_\Omega. \numberthis\label{nm:eq:nc-L2}
\end{align*}

We now turn to the weak-type $(1,1)$ estimate for the small-radius part. By the
convergence just proved and \eqref{nm:eq:weak-fatou}, it suffices to give a uniform
estimate for finite sums. Fix a finite set $I\subset\bZ_{\le0}$ and let
\begin{align*}
  S_Iu=\sum_{j\in I}K_{j,\Omega}*u. \numberthis\label{nm:eq:SI}
\end{align*}
We claim that the following estimate holds uniformly in $I$:
\begin{align*}
  \lambda\,d_\lambda(S_If)\lesssim\|f\|_1. \numberthis\label{nm:eq:SI-weak}
\end{align*}
By \eqref{nm:eq:compression} and the bound for $\varphi(\dsone_{\cN}-\zeta)$ in
Lemma~\ref{nm:lem:CZ}, it suffices to find a decomposition
\begin{align*}
  \zeta(S_If)\zeta=\zeta(U_I+V_I)\zeta,\qquad \|U_I\|_2^2\lesssim\lambda\|f\|_1,\qquad \|V_I\|_1\lesssim\|f\|_1.
\end{align*}
Indeed, applying \eqref{nm:eq:cheby} to $U_I$ and $V_I$ separately then gives
\eqref{nm:eq:SI-weak}.

We include $S_Ig$ in $U_I$. By Lemma~\ref{nm:lem:CZ} and \eqref{nm:eq:nc-L2},
\begin{align*}
  \|S_Ig\|_2^2 \lesssim a_\Omega^2\|g\|_2^2 \le a_\Omega^2\|g\|_\infty\|g\|_1 \lesssim\lambda\|f\|_1. \numberthis\label{nm:eq:good-bound}
\end{align*}
Hence, by \eqref{nm:eq:cheby},
$d_{\lambda/2}(S_Ig)\lesssim\lambda^{-1}\|f\|_1$.

For $b$ and $h$, we first use $\zeta$ to eliminate the terms for which the radius is
small relative to the side length of the cube.
If $y\in Q\in\cQ_k$, $K_{j,\omega}(x-y)\ne0$, and $j+k<8$, then
$|x-y|\le2^{j+1}\le256\ell(Q)$, so $x\in513Q$.
Since $\zeta(x)p_Q=0=p_Q\zeta(x)$, we have
\begin{align*}
  \zeta(K_{j,\omega}*b_{k,r})\zeta=0\quad(r\ge0),\qquad \zeta(K_{j,\omega}*g_{k,r})\zeta=0\quad(r\ge1) \quad\text{if }j+k<8. \numberthis\label{nm:eq:localization}
\end{align*}
Let $n=j+k$; then $2^n=2^j/\ell(Q)$. Using $n$ instead as the summation index, we obtain
\begin{align*}
  \zeta\bigl(S_I(f-g)\bigr)\zeta =\zeta\left[ \sum_{n\ge8}\sum_{j\in I}K_{j,\Omega}*b_{n-j} +\sum_{n\ge8}\sum_{r\ge1}\sum_{j\in I} K_{j,\Omega}*h_{n-j,r}\right]\zeta. \numberthis\label{nm:eq:localized-sum}
\end{align*}
Here $b_{n-j}=b_{n-j,0}$ and $h_{k,r}=g_{k,r}+b_{k,r}$.

We group the off-diagonal terms according to $n+r$. To justify this order of
summation, we fix $j$ and set $k=n-j$. By \eqref{nm:eq:CZ-goff},
\eqref{nm:eq:CZ-boff}, and $p_m=q_{m-1}-q_m$, a telescoping sum yields
\begin{align*}
  \sum_{r=1}^{N-k}h_{k,r}=Y_{k,N}+Y_{k,N}^*,\qquad Y_{k,N}=p_k(f-f_k)q_k-p_k(f-f_N)q_N\quad(k<N).
\end{align*}
We now sum over $8-j\le k<N$. Since $p_k f_k q_k=0$ and the projections $p_k$ are
pairwise orthogonal, the sum of the first terms in $Y_{k,N}$ converges in $L_2$ as
$N\to\infty$. Indeed, $\sum_k\|p_k f q_k\|_2^2\le\|f\|_2^2$. Since
$\sum_kp_k\le\dsone_{\cN}$, the $L_2$ norm of the sum of the second terms is at most
$\|f-f_N\|_2\to0$. Therefore, we may first sum over $n+r\le N+j$ and then let
$N\to\infty$.

In estimating the main terms, we treat $g_{k,r}$ and $b_{k,r}$ separately.
For the error terms in the kernel decomposition, we combine them into $h_{k,r}$ and
use the following estimate.

\begin{lemma}[{\cite[Lemma~2.2]{Hong26}}]\label{nm:lem:cumulative}
Let $g_{k,r}$ and $h_{k,r}$ be as in \eqref{nm:eq:CZ-goff} and \eqref{nm:eq:bzero},
respectively. Then
\begin{align*}
  \sup_{r\ge1}\sum_k\|g_{k,r}\|_1\le C_{d,\alpha}\|f\|_1. \numberthis\label{nm:eq:g-L1}
\end{align*}
For each integer $B\ge8$, put
\begin{align*}
  h_j^B=\sum_{\substack{n\ge8,\ r\ge1\\B\le n+r<2B}}h_{n-j,r}.
\end{align*}
We have
\begin{align*}
  \sum_{j\in\bZ}\|h_j^B\|_1\le12B\|f\|_1. \numberthis\label{nm:eq:band-h}
\end{align*}
\end{lemma}

See also the related estimate in \cite[Lemma~3.2]{CLW26}, where $n+r\le m$ is used in
place of $B\le n+r<2B$.

Considering that the radial derivatives grow as the scales decrease,
we divide the scales $j\le0$ into two classes. Indeed, to apply the
microlocal estimates of Hong et al.~\cite{Hong26} directly on all
scales $j\le0$, one needs to ensure that the normalized radial
derivatives are uniformly bounded with respect to $j$.

Taking the first-order derivative with respect to the radial variable
$t>0$ yields
\begin{align*}
	&\partial_t\bigl[e^{\mathrm i/t^\alpha}t^{-d}\chi(2^{-j}t)\bigr]=e^{\mathrm i/t^\alpha}\bigl[
	-\mathrm i\alpha t^{-d-\alpha-1}\chi(2^{-j}t)
	-dt^{-d-1}\chi(2^{-j}t)
	+2^{-j}t^{-d}\chi'(2^{-j}t)\bigr].
\end{align*}
When $t\approx2^j$, after normalizing by multiplying by $t^{d+1}$,
the first term on the right-hand side still contains the factor
\(
t^{-\alpha}\approx2^{-\alpha j},
\)
which tends to infinity as $j\to-\infty$.

More generally, for any integer $\ell\ge1$, repeated differentiation
yields
\[
\partial_t^\ell e^{\mathrm i/t^\alpha}
=e^{\mathrm i/t^\alpha}
\sum_{q=1}^{\ell}c_{\ell,q,\alpha}t^{-\ell-\alpha q},
\]
and hence
\[
t^\ell\bigl|\partial_t^\ell e^{\mathrm i/t^\alpha}\bigr|
\lesssim_{\alpha,\ell}(1+t^{-\alpha})^\ell.
\]

Then, by Leibniz's formula, we obtain
\begin{align*}
	t^{d+\ell}\bigl|\partial_t^\ell K_{j,\Omega}(t\theta)\bigr|
	\lesssim_{\alpha,\ell}
	|\Omega(\theta)|(1+2^{-\alpha j})^\ell,
	\qquad(t\approx2^j,\ j\le0).
	\numberthis\label{nm:eq:radial-growth}
\end{align*}
Thus, even after truncating $\Omega$ to make it bounded, the bound for the radial
derivatives grows as $j\to-\infty$.
We compare this growth with the decay in the level difference $s=n+r$, taking $r=0$
for the diagonal terms.

Let $N_*$ be the order of differentiation used in the estimate for the microlocal
remainder. We choose
\begin{align*}
  N_*=8(d+1),\qquad \rho_\alpha=\frac1{64N_*(1+\alpha)}. \numberthis\label{nm:eq:N-rho}
\end{align*}

Following Hong et al.~\cite[Section~4.1, (4.1)--(4.2)]{Hong26}, we first group the
values of $s$ and then decompose the kernel in each group according to the size of
$|\Omega|$.
Put
\begin{align*}
  \cB=\{8\cdot2^m:m=0,1,2,\ldots\}.
\end{align*}
For each integer $s\ge8$, let $B(s)$ be the unique element of $\cB$ such that $B(s)\le s<2B(s)$.
To ensure that the decay in Theorem~\ref{thm:SC} offsets the growth of the truncation
level for $|\Omega|$, we take
$\eta_\alpha=\frac{\rho_\alpha\delta_\alpha}{128}.$
Fix $B\in\cB$ and set
\begin{align*}
  D^B=\{\theta\in\sph:|\Omega(\theta)|\le2^{\eta_\alpha B}a_\Omega\}, \qquad \Omega_B=\Omega\dsone_{D^B}. \numberthis\label{nm:eq:B-angular}
\end{align*}
For each $B$, split the small-radius scales into the two classes
\begin{align*}
  J_B^{(1)}=\{j\in\bZ:-2\rho_\alpha B\le j\le0\}, \qquad J_B^{(2)}=\{j\in\bZ:j<-2\rho_\alpha B\}. \numberthis\label{nm:eq:B-scale-split}
\end{align*}
Once $j$ is fixed, all terms in the same group use the same truncation. Hence we may
first sum the off-diagonal terms satisfying $B\le n+r<2B$ and then apply
\eqref{nm:eq:band-h}.

On $J_B^{(1)}$, where we have $2^{-\alpha j}\le2^{2\alpha\rho_\alpha B}$, we smooth
the kernel radially. On $J_B^{(2)}$, we retain the original kernel so as to apply
Theorem~\ref{thm:SC} directly. Take a nonnegative function
$\vartheta_0\in C_c^\infty((0,2^{-10}))$ such that $\int\vartheta_0=1$. For $j\le0$,
define
\begin{align*}
  U_j^B(t\theta)= \begin{cases}
    \displaystyle \int_0^\infty K_{j,\Omega}(u\theta)\, 2^{(2\alpha+2)\rho_\alpha B-j}\vartheta_0\bigl(2^{(2\alpha+2)\rho_\alpha B-j}(t-u)\bigr)\dd u, &j\in J_B^{(1)},\\[2mm]
     K_{j,\Omega}(t\theta),&j\in J_B^{(2)}.
  \end{cases} \numberthis\label{nm:eq:U-B}
\end{align*}
We then split $U_j^B$ into two parts according to whether $\theta$ belongs to $D^B$. Let
\begin{align*}
  H_j^B=\dsone_{D^B}U_j^B,\qquad R_j^B=\dsone_{\sph\setminus D^B}U_j^B,\qquad S_j^B=K_{j,\Omega}-U_j^B. \numberthis\label{nm:eq:HRS}
\end{align*}
Thus, for all $j\le0$, we have
\begin{align*}
  K_{j,\Omega}=H_j^B+R_j^B+S_j^B. \numberthis\label{nm:eq:HRS-identity}
\end{align*}
In particular, when $j\in J_B^{(2)}$, we have
\begin{align*}
  H_j^B=K_{j,\Omega_B},\qquad S_j^B=0. \numberthis\label{nm:eq:strong-HRS}
\end{align*}
We treat $H_j^B$ on the two classes of scales in the next two subsections. We need its
radial derivative bounds on the first class and $L_1$ estimates for $R_j^B$ and
$S_j^B$ on both classes.

Since $\supp\chi\subset(1/2,2)$ and $\supp\vartheta_0\subset(0,2^{-10})$, radial
smoothing increases the outer radius of the support by at most
$2^{j-(2\alpha+2)\rho_\alpha B-10}$ and does not decrease its inner radius. Therefore,
the supports of all three kernels are contained in $\{x:2^{j-2}\le|x|\le2^{j+2}\}$.
When $j\in J_B^{(1)}$, integration by parts in \eqref{nm:eq:U-B} allows the derivative
to be transferred to $K_{j,\Omega}$. Using $t,u\approx2^j$, we obtain
\begin{align*}
  t^{d+a}|\partial_t^aH_j^B(t\theta)| \lesssim_{\alpha,a} |\Omega(\theta)|\dsone_{D^B}(\theta)2^{-\alpha ja} \lesssim_{\alpha,a} a_\Omega2^{(\eta_\alpha+2\alpha a\rho_\alpha)B}.
\end{align*}
Hence, for the first class of scales, the constants in
Lemmas~\ref{nm:lem:micro-corner} through \ref{nm:lem:micro-remainder} satisfy
\begin{align*}
  \mathfrak M_0(B)\lesssim a_\Omega2^{\eta_\alpha B},\qquad \mathfrak M_{N_*}(B)\lesssim_{\alpha,N_*} a_\Omega2^{(\eta_\alpha+2\alpha N_*\rho_\alpha)B}. \numberthis\label{nm:eq:B-MN}
\end{align*}

Next we estimate $R_j^B$ (corresponding to the part where $|\Omega|$ is large) and the
smoothing error $S_j^B$. Put
\begin{align*}
  \gamma(B)=\sup_{j\le0}\|R_j^B\|_1,\qquad e(B)=\sup_{j\le0}\|S_j^B\|_1.
\end{align*}
Since the smoothing function is nonnegative with integral $1$ and $t\approx u$ on the
support of the integrand, Fubini's theorem gives
\begin{align*}
  \gamma(B)\lesssim \int_{\{|\Omega|>2^{\eta_\alpha B}a_\Omega\}}|\Omega(\theta)|\dd\sigma(\theta). \numberthis\label{nm:eq:B-gamma}
\end{align*}
For $j\in J_B^{(2)}$, we have $S_j^B=0$.
For $j\in J_B^{(1)}$, we have
\begin{align*}
  \int_{\sph}\int_0^\infty |\partial_tK_{j,\Omega}(t\theta)|t^{d-1}\dd t\dd\sigma(\theta) \lesssim_\alpha a_\Omega(2^{-j}+2^{-(\alpha+1)j}).
\end{align*}
Applying the mean value formula at the smoothing scale $2^{j-(2\alpha+2)\rho_\alpha B}$, we get
\begin{align*}
  \|S_j^B\|_1 \lesssim_\alpha a_\Omega2^{-(2\alpha+2)\rho_\alpha B}(1+2^{-\alpha j}) \lesssim_\alpha a_\Omega2^{-2\rho_\alpha B}.
\end{align*}
Hence
\begin{align*}
  e(B)\lesssim_\alpha a_\Omega2^{-2\rho_\alpha B}. \numberthis\label{nm:eq:B-error}
\end{align*}
In view of the factor $B$ on the right-hand side of \eqref{nm:eq:band-h}, we need the
following weighted summability estimates.
\begin{align*}
  \sum_{B\in\cB}B\gamma(B)\lesssim_{\eta_\alpha} C_\Omega,\qquad \sum_{B\in\cB}Be(B)\lesssim_{\rho_\alpha} a_\Omega. \numberthis\label{nm:eq:B-weighted-sums}
\end{align*}
Indeed, for fixed $\theta$, the condition $|\Omega(\theta)|>2^{\eta_\alpha B}a_\Omega$ implies
$B<(\eta_\alpha\log2)^{-1}\log_+(|\Omega(\theta)|/a_\Omega)$.
For every $A>0$, we have $\sum_{B\in\cB,\,B\le A}B\le2A$.
The first estimate now follows from \eqref{nm:eq:B-gamma} by Fubini's theorem, and the
second by summing \eqref{nm:eq:B-error}.

\subsection{Scales with controlled growth of the radial derivatives}\label{nm:subsec:regular}

We now estimate the contribution of $H_j^B$ for $j\in J_B^{(1)}$.
We decompose $H_j^B$ into a main term, which we estimate in $L_2$, and a remainder,
which we estimate in $L_1$ using \eqref{nm:eq:cancellation}.
We first recall the decomposition and three lemmas.
Let $\{H_j\}_{j\in\bZ}$ be a family of scalar-valued measurable functions satisfying
\begin{align*}
  \supp H_j\subset\{x:2^{j-2}\le|x|\le2^{j+2}\}. \numberthis\label{nm:eq:H-support}
\end{align*}
For almost every $\theta\in\sph$, assume that $H_j(t\theta)$ is smooth in $t>0$.
For each nonnegative integer $a$, write
\begin{align*}
  \mathfrak M_a=\sup_{0\le\ell\le a}\sup_{j\in\bZ} \mathop{\mathrm{ess\,sup}}_{\theta\in\sph}\sup_{t>0} t^{d+\ell}|\partial_t^\ell H_j(t\theta)|<\infty. \numberthis\label{nm:eq:MN}
\end{align*}
No differentiability in $\theta$ is required.
For each integer $s\ge8$, choose a family of directions $\{e_\nu^s:\nu\in\Theta_s\}$
with pairwise distances at least
$2^{-s-10}d^{-1}$ such that every point of the sphere lies within distance $2^{-s-1}$
of some $e_\nu^s$.
Choose a corresponding measurable partition $\{E_\nu^s\}_{\nu\in\Theta_s}$ of the sphere such that
$e_\nu^s\in E_\nu^s$ and $E_\nu^s\subset\{\theta:|\theta-e_\nu^s|\le2^{-s-1}\}$.
Then $\#\Theta_s\le C_{d,\alpha}2^{s(d-1)}$.
Choose a real-valued function $\psi_0\in C_c^\infty([-4,4])$ such that
$0\le\psi_0\le1$ and $\psi_0=1$ on $[-2,2]$.
Define
\begin{align*}
  \begin{gathered}
    H_{j\nu}^s(x)=H_j(x)\dsone_{E_\nu^s}(x'),\qquad \pi_\nu^s(\xi)=\psi_0\left(2^{s/2}\frac{\langle\xi,e_\nu^s\rangle}{|\xi|}\right), \qquad\widehat{P_\nu^s u}=\pi_\nu^s\widehat u, \\
    \Gamma_j^s=\sum_{\nu\in\Theta_s}P_\nu^sH_{j\nu}^s, \qquad H_j=\Gamma_j^s+(H_j-\Gamma_j^s).
  \end{gathered} \numberthis\label{nm:eq:micro}
\end{align*}
The value of the multiplier at $\xi=0$ does not affect the resulting $L_2$ operator.

The next two lemmas estimate the sums of the convolutions of $\Gamma_j^s$ with the bad
terms $b_{n-j,r}$ and the off-diagonal good terms $g_{n-j,r}$, respectively.
\begin{lemma}[{\cite[Lemma~3.1]{Hong26}}]\label{nm:lem:micro-corner}
Suppose that the kernels satisfy \eqref{nm:eq:H-support}--\eqref{nm:eq:MN} and that
$\Gamma_j^s$ is given by \eqref{nm:eq:micro}.
Let $n,s\ge8$ and $r\ge0$ be integers with $s\le n+r$.
For each $j\in\bZ$, take $F_j\in\{f,f_{n+r-j}\}$ and put $X_j=p_{n-j}F_jp_{n+r-j}$. Then
\begin{align*}
  \left\|\sum_j\Gamma_j^s*X_j\right\|_2 \le C_{d,\alpha} \mathfrak M_0\,2^{-s/4}\sqrt{1+(s-n)_+}\, (\lambda\|f\|_1)^{1/2}. \numberthis\label{nm:eq:Hong31}
\end{align*}
The same estimate holds with $X_j$ replaced by $X_j^*$ for all $j$.
\end{lemma}

\begin{lemma}[{\cite[Lemma~3.2]{Hong26}}]\label{nm:lem:micro-good}
Under the same assumptions on the kernels, for all integers $n\ge8$, $r\ge1$, and $s\ge8$, we have
\begin{align*}
  \left\|\sum_j\Gamma_j^s*g_{n-j,r}\right\|_2 \le C_d\mathfrak M_0\,2^{-s/4}(\lambda\|f\|_1)^{1/2}. \numberthis\label{nm:eq:Hong32}
\end{align*}
\end{lemma}

The following estimate for the convolution of $H_j-\Gamma_j^s$ with $F_Q$ uses the
cancellation of $F_Q$ on $Q$.
\begin{lemma}[{\cite[Lemma~3.3]{Hong26}}]\label{nm:lem:micro-remainder}
Under the same assumptions on the kernels, let $j,m\in\bZ$ and let $s\ge8$ be an
integer with $s\le m+1$.
If $F_Q\in L_1(\cN)$ is supported on a cube $Q$ of side length at most $2^{j-m}$ and
$\int_QF_Q(x)\dd x=0$, then for every integer $a>d$,
\begin{align*}
  \|(H_j-\Gamma_j^s)*F_Q\|_1 \le C_{d,a}\bigl[\mathfrak M_0\,2^{-s/4}+\mathfrak M_a\,2^{(d-a/4)s}\bigr]\|F_Q\|_1. \numberthis\label{nm:eq:Hong33}
\end{align*}

\end{lemma}

We return to \eqref{nm:eq:localized-sum}. Put $s=n+r$ and $B=B(s)$, taking $r=0$ for
the diagonal terms.
Throughout the rest of this subsection, the sums over $j$ are restricted to $I\cap J_B^{(1)}$.
Apply the decomposition \eqref{nm:eq:micro} to the family
$\dsone_{I\cap J_B^{(1)}}(j)H_j^B$, taking $B$ as the parameter $s$ in the preceding
three lemmas.
Denoting the resulting main term by $\Gamma_j^B$, we have
\begin{align*}
  K_{j,\Omega} =\Gamma_j^B+(H_j^B-\Gamma_j^B)+R_j^B+S_j^B. \numberthis\label{nm:eq:B-four-pieces}
\end{align*}
We defer the summation of $R_j^B$ and $S_j^B$ in groups indexed by $B$ to
Subsection~\ref{nm:subsec:finish}.
We first compare the growth in \eqref{nm:eq:B-MN} with the decay in the preceding three lemmas.
Since $N_*=8(d+1)$, $2\alpha N_*\rho_\alpha=\frac{\alpha}{32(1+\alpha)}<\frac1{32}$, and
$\eta_\alpha=\rho_\alpha\delta_\alpha/128$, we have
\begin{align*}
  c_1:=\frac14-\eta_\alpha>0,\qquad c_2:=\frac{N_*}{4}-d-2\alpha N_*\rho_\alpha-\eta_\alpha>0.
\end{align*}
We begin with the main term. By \eqref{nm:eq:CZ-diag} and \eqref{nm:eq:CZ-boff},
for $r\ge1$ the function $b_{n-j,r}$ is a linear combination of
$p_{n-j}fp_{n+r-j}$, $p_{n-j}f_{n+r-j}p_{n+r-j}$, and their adjoints.
For $r=0$, $b_{n-j,0}=b_{n-j}$ is the difference of the two corresponding diagonal terms.
Since $B\le n+r$, we have $(B-n)_+\le r$. Lemma~\ref{nm:lem:micro-corner} and
\eqref{nm:eq:B-MN} therefore give
\begin{align*}
  \left\|\sum_{j\in I\cap J_B^{(1)}}\Gamma_j^B*b_{n-j,r}\right\|_2 \lesssim a_\Omega\sqrt{1+r}\,2^{-c_1B} (\lambda\|f\|_1)^{1/2}\qquad(r\ge0). \numberthis\label{nm:eq:B-regular-b}
\end{align*}
For the off-diagonal good terms, Lemma~\ref{nm:lem:micro-good} gives
\begin{align*}
  \left\|\sum_{j\in I\cap J_B^{(1)}}\Gamma_j^B*g_{n-j,r}\right\|_2 \lesssim a_\Omega2^{-c_1B} (\lambda\|f\|_1)^{1/2}. \numberthis\label{nm:eq:B-regular-g}
\end{align*}
We next estimate the remainder. By \eqref{nm:eq:cancellation}, $b_{n-j,r}$ has mean
zero on each dyadic cube of side length $2^{j-(n+r)}$,
and $g_{n-j,r}$ has mean zero on each dyadic cube of side length $2^{j-(n+r-1)}$.
We restrict each function to the corresponding cubes and apply
Lemma~\ref{nm:lem:micro-remainder} on each cube,
taking $m=n+r$ and $m=n+r-1$, respectively.
In both cases we take $a=N_*$ and have $B\le m+1$.
Summing first over the cubes and then over $j$, and using \eqref{nm:eq:B-MN} and the
$L_1$ bounds in Lemma~\ref{nm:lem:CZ} and \eqref{nm:eq:g-L1}, we obtain
\begin{align*}
  \left\|\sum_{j\in I\cap J_B^{(1)}}(H_j^B-\Gamma_j^B)*b_{n-j,r}\right\|_1 &\lesssim a_\Omega (2^{-c_1B}+2^{-c_2B})\|f\|_1, \numberthis\label{nm:eq:B-regular-b-error} \\
  \left\|\sum_{j\in I\cap J_B^{(1)}}(H_j^B-\Gamma_j^B)*g_{n-j,r}\right\|_1 &\lesssim a_\Omega (2^{-c_1B}+2^{-c_2B})\|f\|_1 \,(r\ge1). \numberthis\label{nm:eq:B-regular-g-error}
\end{align*}
Since $B(n+r)>(n+r)/2$ and $c_1,c_2>0$, these bounds are summable in $n,r$. Indeed,
\begin{align*}
  \sum_{n\ge8}\sum_{r\ge0}\sqrt{1+r}\, 2^{-c_1B(n+r)}<\infty,\qquad \sum_{n\ge8}\sum_{r\ge0}2^{-c_1B(n+r)} +\sum_{n\ge8}\sum_{r\ge0} 2^{-c_2B(n+r)} <\infty.
\end{align*}
Therefore, on the first class of scales, the $L_2$ norm of the sum of the microlocal
main terms is at most $C_{d,\alpha}(\lambda\|f\|_1)^{1/2}$, and the $L_1$ norm of the
sum of the remainder terms is at most $C_{d,\alpha}\|f\|_1$. We include these two sums
in $U_I$ and $V_I$, respectively.

\subsection{Scales with large radial derivatives}\label{nm:subsec:strong}

As before, let $s=n+r$ and $B=B(s)$. When $j\in J_B^{(2)}$, we have
$j<-2\rho_\alpha B<-\rho_\alpha s$. Since $j$ is unbounded below, the derivative
estimates of the previous subsection cannot yield a bound depending only on $B$. On
the other hand, we know from \eqref{nm:eq:strong-HRS} that $H_j^B=K_{j,\Omega_B}$, so
we can directly exploit the oscillation of the original phase.

Expanding the squared $L_2$ norm of the sum of convolutions produces cross terms
involving the correlation kernel introduced in Section~\ref{sec:main-estimates}. As in
the proofs of \cite[Lemma~3.4]{CLW26} and \cite[Lemma~3.1]{Hong26}, we first use the
trace inequality below to separate the projections on the left and right sides, and
then apply the two-center estimate in Theorem~\ref{thm:SC}.

\begin{lemma}\label{nm:lem:trace-cs}
Let $F,G\in\cM_+\cap L_1(\cM)$ be bounded operators, and suppose that
$P,Q,R,S\in\cP(\cM)$. Set $X=PFQ$ and $Y=RGS$. Then
\begin{align*}
  |\tau(X^*Y)| \le\bigl[\tau((PFP)(RGR))\bigr]^{1/2} \bigl[\tau((QFQ)(SGS))\bigr]^{1/2}. \numberthis\label{nm:eq:trace-cs}
\end{align*}
The two factors on the right-hand side are both nonnegative real numbers.
\end{lemma}

\begin{proof}
Set $U=F^{1/2}PRG^{1/2}$ and $V=F^{1/2}QSG^{1/2}$. By traciality and
\mbox{\cite[Theorem~4.2(i)]{FK86}},
\[
  |\tau(X^*Y)|=|\tau(V^*U)|\le \|U\|_2\,\|V\|_2.
\]
Since $\|U\|_2^2=\tau((PFP)(RGR))$ and $\|V\|_2^2=\tau((QFQ)(SGS))$, this proves
\eqref{nm:eq:trace-cs}.
\end{proof}

The following proposition gives the required $L_2$ estimate. We shall apply it with
$F_j=f$ and $F_j=f_{s-j}$ to estimate the bad terms.
\begin{proposition}\label{nm:prop:osc-corner}
Let $f$, $p_k$, and $\lambda$ be as in Lemma~\ref{nm:lem:CZ}.
Let $n\ge8$ and $r\ge0$ be integers and put $s=n+r$.
For each $j$, set
\begin{align*}
  X_j=p_{n-j}F_jp_{s-j},\qquad F_j\in\{f,f_{s-j}\}.
\end{align*}
If $\omega\in L_\infty(\sph)$ and $I\subset\{j\in\bZ:j\le0,\ j<-\rho_\alpha s\}$ is finite, then
\begin{align*}
  \left\|\sum_{j\in I}K_{j,\omega}*X_j\right\|_2^2 \le C_{d,\alpha}\lambda\|\omega\|_\infty^2 2^{-\kappa_\alpha(n+s)/2}\|f\|_1 \le C_{d,\alpha}\lambda\|\omega\|_\infty^2 2^{-\kappa_\alpha s/2}\|f\|_1. \numberthis\label{nm:eq:osc-corner}
\end{align*}
The same estimate holds for $X_j^*$, and the constant is independent of $I$.
\end{proposition}

\begin{proof}
We first estimate the positive operators obtained by compressing $F_j$ by each of the
two projections. For $a\in\{n,s\}$, let
\begin{align*}
  A_{a,j}=p_{a-j}F_jp_{a-j}\ge0.
\end{align*}
Since $a\le s$, whether we take $F_j=f$ or $F_j=f_{s-j}$, we have
$\bE_{a-j} F_j=f_{a-j}$. Therefore, for $Q\in\cQ_{a-j}$, from
\eqref{nm:eq:stopping-bounds} we obtain
\begin{align*}
  \int_Q A_{a,j}(y)\dd y =|Q|p_Qf_Qp_Q\le2^d\lambda|Q|p_Q. \numberthis\label{nm:eq:cube-mass}
\end{align*}
Since conditional expectation preserves trace and the projections are pairwise orthogonal, we have
\begin{align*}
  \sum_{j\in I}\varphi(A_{a,j}) =\sum_{j\in I}\varphi(fp_{a-j})\le\|f\|_1. \numberthis\label{nm:eq:total-mass}
\end{align*}

To sum the cross terms, we need to control the integrals of $A_{a,i}$ over the same
ball at different scales.
Fix $z\in\bR^d$, $L>0$, and $j\in I$.
If $i\le j$ and $Q\in\cQ_{a-i}$ meets $B(z,L)$, then $Q\subset B(z,L+\sqrt d\,2^{j-a})$.
Enlarging $B(z,L)\cap Q$ to $Q$ and applying \eqref{nm:eq:cube-mass} while retaining
$p_Q$ in the sum, we obtain
\begin{align*}
  \sum_{\substack{i\in I\\i\le j}}\int_{B(z,L)}A_{a,i}(y)\dd y &\le2^d\lambda \sum_{\substack{i\in I\\i\le j}} \sum_{\substack{Q\in\cQ_{a-i}\\Q\cap B(z,L)\ne\varnothing}}|Q|p_Q \\
  &\le2^d\lambda \int_{B(z,L+\sqrt d\,2^{j-a})}\sum_{\substack{i\in I\\i\le j}}p_{a-i}(y)\dd y \le C_{d,\alpha}\lambda(L+2^{j-a})^d\dsone_{\cM}. \numberthis\label{nm:eq:ball-packing}
\end{align*}
The last step uses $\sum_i p_{a-i}(y)\le\dsone_{\cM}$ at each $y$.

Near $z$ we use the volume of the ball, and away from $z$ we use the decay in
Theorem~\ref{thm:SC}. To obtain decay in $a$ in both regions, set
\begin{align*}
  R=2^j,\qquad \beta_\alpha=\frac{\rho_\alpha\delta_\alpha}{16}, \qquad R_a=R2^{-\beta_\alpha a}.
\end{align*}
Since $0<\beta_\alpha<1$, we have $2^{j-a}\le R_a$.
On $|y-z|\le R_a$, the size estimate in Theorem~\ref{thm:SC} and \eqref{nm:eq:ball-packing} give
\begin{align*}
  \sum_{\substack{i\in I\\i\le j}} \int_{|y-z|\le R_a}|G_{j,i}^\omega(y,z)|A_{a,i}(y)\dd y \le C_{d,\alpha}\lambda\|\omega\|_\infty^2\,2^{-d\beta_\alpha a}\dsone_{\cM}. \numberthis\label{nm:eq:near-packing}
\end{align*}
On $|y-z|>R_a$, since $i\le j<-\rho_\alpha s$, we have
\begin{align*}
  \left(1+\frac{2^i}{|y-z|}\right)^8 2^{i\delta_\alpha} \le C\,2^{8\beta_\alpha a-\rho_\alpha\delta_\alpha s}.
\end{align*}
Moreover, $G_{j,i}^\omega(y,z)$ is supported on $|y-z|\le4R$. Thus another application
of \eqref{nm:eq:ball-packing} gives
\begin{align*}
  \sum_{\substack{i\in I\\i\le j}} \int_{|y-z|>R_a}|G_{j,i}^\omega(y,z)|A_{a,i}(y)\dd y \le C_{d,\alpha}\lambda\|\omega\|_\infty^2 2^{8\beta_\alpha a-\rho_\alpha\delta_\alpha s}\dsone_{\cM}. \numberthis\label{nm:eq:far-packing}
\end{align*}
Denote the sum of the two decay factors by
\begin{align*}
  D_a(s)=2^{-d\beta_\alpha a}+2^{8\beta_\alpha a-\rho_\alpha\delta_\alpha s}. \numberthis\label{nm:eq:Da}
\end{align*}
Set
\begin{align*}
  \kappa_\alpha=\min\{d\beta_\alpha,\rho_\alpha\delta_\alpha/2\}.
\end{align*}
Since $a\le s$ and $8\beta_\alpha=\rho_\alpha\delta_\alpha/2$, we have
\begin{align*}
  D_a(s)\le2\,2^{-\kappa_\alpha a}. \numberthis\label{nm:eq:Da-decay}
\end{align*}
Since $d\ge2$, we also have $\kappa_\alpha\ge\rho_\alpha\delta_\alpha/8$, and hence
\begin{align*}
  \frac{\kappa_\alpha}{4}-\eta_\alpha \ge\frac{\rho_\alpha\delta_\alpha}{32}-\frac{\rho_\alpha\delta_\alpha}{128} =\frac{3\rho_\alpha\delta_\alpha}{128}>0.
\end{align*}

We now apply these two estimates to the sum of the convolutions. Let
\begin{align*}
  E_a=\sum_{j\in I}\sum_{\substack{i\in I\\i\le j}} \iint |G_{j,i}^\omega(y,z)| \tau\bigl(A_{a,i}(y)A_{a,j}(z)\bigr)\dd y\dd z.
\end{align*}
We add \eqref{nm:eq:near-packing} and \eqref{nm:eq:far-packing}, multiply both sides
by the positive operator $A_{a,j}(z)$ and take the trace, then integrate over $z$ and
sum over $j$ to obtain
\begin{align*}
  E_a\le C_{d,\alpha}\lambda\|\omega\|_\infty^2D_a(s) \sum_{j\in I}\varphi(fp_{a-j}). \numberthis\label{nm:eq:Ea}
\end{align*}

We expand the square of the $L_2$ norm of the sum of the convolutions using the inner
product $\langle U,V\rangle=\varphi(U^*V)$. From \eqref{eq:G} we know that, when
$i\le j$, we have
\begin{align*}
  \langle K_{i,\omega}*X_i,K_{j,\omega}*X_j\rangle =\iint\overline{G_{j,i}^\omega(y,z)} \tau(X_i(y)^*X_j(z))\dd y\dd z. \numberthis\label{nm:eq:TTstar}
\end{align*}
By Lemma~\ref{nm:lem:trace-cs}, we have
\begin{align*}
  |\tau(X_i(y)^*X_j(z))| \le\tau(A_{n,i}(y)A_{n,j}(z))^{1/2} \tau(A_{s,i}(y)A_{s,j}(z))^{1/2}.
\end{align*}
After swapping $i$ and $j$, the inner product becomes its complex conjugate.
Therefore, the double sum does not exceed twice the sum of the absolute values of the
terms in the range $i\le j$. Applying the Cauchy--Schwarz inequality to the integral and the sum
respectively, and combining this with the estimates for $E_a$ in
\eqref{nm:eq:Ea}, the decay estimates for $D_a(s)$ in
\eqref{nm:eq:Da-decay}, and the total mass estimate
\eqref{nm:eq:total-mass}, we obtain
\begin{align*}
	\left\|\sum_{j\in I}K_{j,\omega}*X_j\right\|_2^2 &\le2(E_nE_s)^{1/2} \\
	&\le C_{d,\alpha}\lambda\|\omega\|_\infty^2 [D_n(s)D_s(s)]^{1/2} \times \left[\sum_{j\in I}\varphi(fp_{n-j}) \sum_{j\in I}\varphi(fp_{s-j})\right]^{1/2} \\
	&\le C_{d,\alpha}\lambda\|\omega\|_\infty^2 2^{-\kappa_\alpha(n+s)/2}\|f\|_1. \numberthis\label{nm:eq:corner-finish}
\end{align*}
When $X_j$ is replaced by its adjoint $X_j^*$, this merely interchanges
the positions of the two factors corresponding to $n$ and $s$ in the
trace estimate, so the above conclusion still holds.
\end{proof}

We now apply Proposition~\ref{nm:prop:osc-corner} to
$H_j^B=K_{j,\Omega_B}$. For $j\in J_B^{(2)}$, we have
\[
j<-2\rho_\alpha B<-\rho_\alpha s,\qquad
\|\Omega_B\|_\infty\le a_\Omega2^{\eta_\alpha B}
\le a_\Omega2^{\eta_\alpha s}.
\]
By definition, $b_{n-j,r}$ is a linear combination of 
\(
p_{n-j}fp_{s-j}, p_{n-j}f_{s-j}p_{s-j}
\)
 and their adjoints. When $r=0$, one takes the difference between
the above two diagonal terms. Therefore, by
Proposition~\ref{nm:prop:osc-corner}, we obtain
\begin{align*}
\left\|\sum_{j\in I\cap J_B^{(2)}}H_j^B*b_{n-j,r}\right\|_2
\lesssim a_\Omega2^{-(\kappa_\alpha/4-\eta_\alpha)s}
(\lambda\|f\|_1)^{1/2},\qquad r\ge0.
\numberthis\label{nm:eq:osc-b}
\end{align*}

For the off-diagonal good terms in the Calder\'on--Zygmund
decomposition, we use the sum-of-squares estimate in
part~(4) of Lemma~\ref{nm:lem:CZ}.
By $\|\Omega_B\|_1\le a_\Omega$, \eqref{nm:eq:single-L2}, and the Cauchy--Schwarz inequality,
\begin{align*}
  \left\|\sum_{j\in I\cap J_B^{(2)}}H_j^B*g_{n-j,r}\right\|_2 &\le\sum_{j\in I\cap J_B^{(2)}}\|H_j^B*g_{n-j,r}\|_2 \lesssim_{d,\alpha} a_\Omega\sum_{j<-\rho_\alpha s}2^{\alpha j/2}\|g_{n-j,r}\|_2 \\
  &\le a_\Omega \left(\sum_{j<-\rho_\alpha s}2^{\alpha j}\right)^{1/2} \left(\sum_j\|g_{n-j,r}\|_2^2\right)^{1/2} \\
  &\lesssim_{d,\alpha} a_\Omega2^{-\alpha\rho_\alpha s/2} (\lambda\|f\|_1)^{1/2}, \qquad r\ge1. \numberthis\label{nm:eq:osc-g}
\end{align*}
The bounds are independent of the finite set $I$. Taking $I_M=\{-M,\ldots,0\}$ and
letting $M\to\infty$,
monotone convergence shows that the estimate for the sum of norms in
\eqref{nm:eq:osc-g} holds over all $j\in J_B^{(2)}$.
Since $\kappa_\alpha/4-\eta_\alpha>0$ and $\alpha\rho_\alpha/2>0$, the right-hand
sides of \eqref{nm:eq:osc-b} and \eqref{nm:eq:osc-g} are both summable with respect to
$n,r$. Hence the contribution of $H_j^B$ on the second class of scales has $L_2$ norm
at most $C_{d,\alpha}(\lambda\|f\|_1)^{1/2}$. We include this part in $U_I$ as well.

\subsection{Summation and completion of the proof}\label{nm:subsec:finish}

It remains to estimate the contributions of $R_j^B$ and $S_j^B$ in
\eqref{nm:eq:HRS-identity}. Both are included in $V_I$. For the diagonal terms, there
are exactly $B$ integers $n$ satisfying $B\le n<2B$.
Young's inequality, $\sum_j\|b_{n-j}\|_1\le2\|f\|_1$, and \eqref{nm:eq:B-weighted-sums} yield
\begin{align*}
  \left\|\sum_{n\ge8}\sum_{j\in I}R_j^{B(n)}*b_{n-j}\right\|_1 &\le2\|f\|_1\sum_{n\ge8}\gamma(B(n)) =2\|f\|_1\sum_{B\in\cB}B\gamma(B) \lesssim C_\Omega\|f\|_1, \numberthis\label{nm:eq:B-diagonal-R} \\
  \left\|\sum_{n\ge8}\sum_{j\in I}S_j^{B(n)}*b_{n-j}\right\|_1 &\lesssim a_\Omega\|f\|_1. \numberthis\label{nm:eq:B-diagonal-S}
\end{align*}
For the off-diagonal terms, we first combine $g_{k,r}$ and $b_{k,r}$ into $h_{k,r}$
and then group the terms according to $n+r$ as in \cite[Section~4.3.2]{Hong26}.
Recall from Lemma~\ref{nm:lem:cumulative} that
\begin{align*}
  h_j^B=\sum_{\substack{n\ge8,\ r\ge1\\ B\le n+r<2B}}h_{n-j,r}.
\end{align*}
For fixed $j$, the kernels $R_j^B$ and $S_j^B$ do not depend on $n,r$ within each group. Hence
\begin{align*}
  \sum_{n\ge8}\sum_{r\ge1}\sum_{j\in I} R_j^{B(n+r)}*h_{n-j,r} &=\sum_{B\in\cB}\sum_{j\in I}R_j^B*h_j^B, \\
  \sum_{n\ge8}\sum_{r\ge1}\sum_{j\in I} S_j^{B(n+r)}*h_{n-j,r} &=\sum_{B\in\cB}\sum_{j\in I}S_j^B*h_j^B.
\end{align*}
Using $\sum_j\|h_j^B\|_1\le12B\|f\|_1$ from Lemma~\ref{nm:lem:cumulative} and Young's
inequality, we obtain
\begin{align*}
  \left\|\sum_{B\in\cB}\sum_{j\in I}R_j^B*h_j^B\right\|_1 &\le12\|f\|_1\sum_{B\in\cB}B\gamma(B) \lesssim C_\Omega\|f\|_1, \numberthis\label{nm:eq:B-off-R} \\
  \left\|\sum_{B\in\cB}\sum_{j\in I}S_j^B*h_j^B\right\|_1 &\le12\|f\|_1\sum_{B\in\cB}Be(B) \lesssim a_\Omega\|f\|_1. \numberthis\label{nm:eq:B-off-S}
\end{align*}
The identities above hold first for finitely many complete groups. We then pass to the
limit by \eqref{nm:eq:B-weighted-sums}.
Combining the off-diagonal terms leaves only one factor of $B$ in the $L_1$ bound for
each group, so the single logarithmic factor in $C_\Omega$ suffices.

We now collect the estimates. Substitute \eqref{nm:eq:HRS-identity} into
\eqref{nm:eq:localized-sum} and use
\eqref{nm:eq:B-four-pieces} on the first class of scales and \eqref{nm:eq:strong-HRS}
on the second.
Adding the contribution of the good function, we obtain
\begin{align*}
  \zeta(S_If)\zeta=\zeta\Bigg\{& S_Ig +\sum_{n\ge8}\sum_{r\ge0} \sum_{j\in I\cap J_{B(n+r)}^{(1)}} \Gamma_j^{B(n+r)}*b_{n-j,r} +\sum_{n\ge8}\sum_{r\ge1} \sum_{j\in I\cap J_{B(n+r)}^{(1)}} \Gamma_j^{B(n+r)}*g_{n-j,r} \\
  &+\sum_{n\ge8}\sum_{r\ge0} \sum_{j\in I\cap J_{B(n+r)}^{(2)}} K_{j,\Omega_{B(n+r)}}*b_{n-j,r} +\sum_{n\ge8}\sum_{r\ge1} \sum_{j\in I\cap J_{B(n+r)}^{(2)}} K_{j,\Omega_{B(n+r)}}*g_{n-j,r} \\
  &+\sum_{n\ge8}\sum_{r\ge0} \sum_{j\in I\cap J_{B(n+r)}^{(1)}} (H_j^{B(n+r)}-\Gamma_j^{B(n+r)})*b_{n-j,r} \\
  &+\sum_{n\ge8}\sum_{r\ge1} \sum_{j\in I\cap J_{B(n+r)}^{(1)}} (H_j^{B(n+r)}-\Gamma_j^{B(n+r)})*g_{n-j,r} \\
  &+\sum_{n\ge8}\sum_{j\in I}R_j^{B(n)}*b_{n-j} +\sum_{B\in\cB}\sum_{j\in I}R_j^B*h_j^B \\
  &+\sum_{n\ge8}\sum_{j\in I}S_j^{B(n)}*b_{n-j} +\sum_{B\in\cB}\sum_{j\in I}S_j^B*h_j^B \Bigg\}\zeta. \numberthis\label{nm:eq:full-sum-decomposition}
\end{align*}
Denote the first five terms in braces in \eqref{nm:eq:full-sum-decomposition} by
$U_{I,1},\ldots,U_{I,5}$ in the order in which they occur,
and the next two terms, the microlocal remainders, by $V_{I,1},V_{I,2}$.
Let $V_{I,3}$ be the sum of the two terms involving $R_j^B$ and $V_{I,4}$ the sum of
the two terms involving $S_j^B$. Put
\begin{align*}
  U_I=\sum_{\ell=1}^5 U_{I,\ell},\qquad V_I=\sum_{\ell=1}^4 V_{I,\ell}.
\end{align*}

We first estimate $U_I$. By \eqref{nm:eq:good-bound}, \eqref{nm:eq:B-regular-b},
\eqref{nm:eq:B-regular-g}, \eqref{nm:eq:osc-b}, and \eqref{nm:eq:osc-g},
\begin{align*}
  &\|U_I\|_2\le\sum_{\ell=1}^5\|U_{I,\ell}\|_2 \\
  &\lesssim_{d,\alpha} a_\Omega(\lambda\|f\|_1)^{1/2} \Bigg[ 1+\sum_{n\ge8}\sum_{r\ge0} (1+r)^{1/2}2^{-c_1B(n+r)} \\
  &\qquad\qquad +\sum_{n\ge8}\sum_{r\ge1} 2^{-c_1B(n+r)} +\sum_{n\ge8}\sum_{r\ge0} 2^{-(\kappa_\alpha/4-\eta_\alpha)(n+r)} +\sum_{n\ge8}\sum_{r\ge1} 2^{-\alpha\rho_\alpha(n+r)/2} \Bigg] \\
  &\lesssim_{d,\alpha}(\lambda\|f\|_1)^{1/2}. \numberthis\label{nm:eq:final-L2-sum}
\end{align*}
Here we used $a_\Omega\le1$, $B(s)>s/2$, $c_1>0$, $\kappa_\alpha/4-\eta_\alpha>0$, and
$\alpha\rho_\alpha/2>0$.

We next estimate $V_I$. By \eqref{nm:eq:B-regular-b-error} and \eqref{nm:eq:B-regular-g-error},
together with $B(s)>s/2$ and $c_1,c_2>0$, we have
\begin{align*}
  \|V_{I,1}\|_1+\|V_{I,2}\|_1 \lesssim_{d,\alpha} a_\Omega\|f\|_1 \sum_{n\ge8}\sum_{r\ge0} \left[ 2^{-c_1B(n+r)} +2^{-c_2B(n+r)} \right] \lesssim_{d,\alpha} a_\Omega\|f\|_1. \numberthis\label{nm:eq:final-micro-remainder}
\end{align*}
On the other hand, combining \eqref{nm:eq:B-diagonal-R}, \eqref{nm:eq:B-diagonal-S},
\eqref{nm:eq:B-off-R}, and
\eqref{nm:eq:B-off-S}, we obtain
\begin{align*}
  \|V_{I,3}\|_1+\|V_{I,4}\|_1 \lesssim_{d,\alpha} \|f\|_1\left( \sum_{B\in\cB}B\gamma(B) +\sum_{B\in\cB}Be(B)\right) \lesssim_{d,\alpha} C_\Omega\|f\|_1 \lesssim_{d,\alpha}\|f\|_1. \numberthis\label{nm:eq:final-RS-errors}
\end{align*}
This gives the desired decomposition
\begin{align*}
  \zeta(S_If)\zeta=\zeta(U_I+V_I)\zeta.
\end{align*}
By \eqref{nm:eq:final-L2-sum}--\eqref{nm:eq:final-RS-errors} and the triangle inequality,
\begin{align*}
  \|U_I\|_2\lesssim_{d,\alpha}(\lambda\|f\|_1)^{1/2}, \qquad \|V_I\|_1\lesssim_{d,\alpha}\|f\|_1.
\end{align*}
All constants are independent of $I$. By Lemmas~\ref{nm:lem:distribution} and~\ref{nm:lem:CZ},
\begin{align*}
  \begin{aligned}
    d_\lambda(S_If) &\le2\varphi(\dsone_{\cN}-\zeta)+d_{\lambda/3}(\zeta(U_I+V_I)\zeta) \\
    &\le2\varphi(\dsone_{\cN}-\zeta)+36\lambda^{-2}\|U_I\|_2^2 +6\lambda^{-1}\|V_I\|_1 \lesssim_{d,\alpha}\lambda^{-1}\|f\|_1.
  \end{aligned} \numberthis\label{nm:eq:small-finish}
\end{align*}
This proves \eqref{nm:eq:SI-weak}.

Finally, we remove the truncation and argue by density. Take $I=\{-J,\ldots,0\}$.
By \eqref{nm:eq:single-L2}, $S_If\to S_{\Omega,\alpha} f$ in $L_2(\cN)$ as
$J\to\infty$, and hence in measure.
Since the preceding argument applies to every $\lambda>0$, taking the supremum over
$\lambda$ in \eqref{nm:eq:SI-weak}
and using \eqref{nm:eq:weak-fatou}, we get
\begin{align*}
  \|S_{\Omega,\alpha} f\|_{1,\infty}\lesssim\|f\|_1 \qquad(C_\Omega=1). \numberthis\label{nm:eq:small-final}
\end{align*}
By the $L_2$ boundedness of $S_{\Omega,\alpha}$, \eqref{nm:eq:weak-fatou}, and density,
\eqref{nm:eq:small-final} holds for all positive $f\in L_1(\cN)\cap L_2(\cN)$.
Decomposing an arbitrary $f\in L_1(\cN)\cap L_2(\cN)$ into the positive and negative
parts of its real and imaginary parts
and applying \eqref{nm:eq:dist-sum}, \eqref{nm:eq:main-decomposition}, and
\eqref{nm:eq:far-weak}, we obtain
\begin{align*}
  \|T_{\Omega,\alpha}f\|_{1,\infty}\lesssim\|f\|_1, \qquad f\in L_1(\cN)\cap L_2(\cN).
\end{align*}
Applying this estimate to differences of functions and using the completeness of the
space of measurable operators in the measure topology,
we obtain a unique continuous extension of $T_{\Omega,\alpha}$ to $L_1(\cN)$. By
\eqref{nm:eq:weak-fatou} and homogeneity,
\begin{align*}
  \|T_{\Omega,\alpha}f\|_{1,\infty}\lesssim C_\Omega\|f\|_1, \qquad f\in L_1(\cN).
\end{align*}
This completes the proof of Theorem~\ref{thm:nonmax}.\qed

\section{\texorpdfstring{Proof of Theorem~\ref*{thm:main}}{Proof of Theorem 1.3}}\label{sec:main-proof}

Theorem~\ref{thm:main} requires selecting a single projection that is
simultaneously effective for all truncation radii $\varepsilon>0$.
We first reduce the problem to controlling all dyadic partial sums
of the small-scale part by means of the same projection.
As in Section~\ref{sec:nonmax-proof}, we divide the scales into two
classes according to the growth of the radial derivatives.
For the first class, the number of scales contained in each group
can be controlled by the grouping parameter, so it suffices to
estimate the sum of squares of the corresponding terms.
For the second class, the number of scales contained in each group
does not admit such an upper bound. To handle the bad terms in this
class, we arrange the terms in descending order of their radii and
construct a common projection by using the decay estimates in
Theorem~\ref{thm:SC}.

By homogeneity, we may still assume $C_\Omega=1$. Let
\[
\cD_+=\{f\in\cN_{c,+}:f=f_k\text{ for some }k\in\bZ\}.
\]
By first performing spatial truncation and spectral truncation,
and then taking dyadic averages, we see that $\cD_+$ is dense in
$L_1(\cN)_+$. Assume for the time being that $f\in\cD_+$, and set
$F=\|f\|_1$. At the end of the proof, we extend the resulting
estimates to arbitrary $f\in L_1(\cN)$.

\subsection{Sharp truncations and dyadic partial sums}
\label{subsec:max-dyadic}

Drawing on the method used by Lu and
Wu~\cite[proof of Theorem~4, pp.~55--56]{LuWu03},
we first treat the case $\varepsilon\ge1$, and subsequently compare
the sharp truncation with dyadic partial sums for $0<\varepsilon<1$.

When $\varepsilon\ge1$, write the oscillatory factor as $1+(e^{\mathrm i/|y|^\alpha}-1)$ to obtain
\begin{align*}
  T_{\Omega,\alpha,\varepsilon}f=U_{\Omega,\varepsilon}f+E_{\alpha,\varepsilon}f, \qquad U_{\Omega,\varepsilon}f=\int_{|y|>\varepsilon} \frac{\Omega(y')}{|y|^d}f(\cdot-y)\dd y.
\end{align*}
Fix $t>0$. For the first term, from \cite[Theorem~1.1]{CaoLi26} we obtain a projection
$e_{1,1}$ that is independent of $\varepsilon$ and satisfies
\begin{align*}
  \sup_{\varepsilon>0}\|e_{1,1}(U_{\Omega,\varepsilon}f)e_{1,1}\|_\infty\le t, \qquad \varphi(\dsone_{\cN}-e_{1,1})\lesssim_d F/t.
\end{align*}
For the error term, we use $|e^{\mathrm i/r^\alpha}-1|\le r^{-\alpha}$. Let
\[
A_\alpha f
=\bigl[\dsone_{\{|y|>1\}}|\Omega(y')||y|^{-d-\alpha}\bigr]*f\ge0.
\]
Since $f\ge0$, for any $\varepsilon\ge1$, we have
\begin{align*}
	-A_\alpha f
	&\le\operatorname{Re}(E_{\alpha,\varepsilon}f)
	\le A_\alpha f,	\quad -A_\alpha f\le\operatorname{Im}(E_{\alpha,\varepsilon}f)
	\le A_\alpha f.
\end{align*}
By polar coordinates and translation invariance, we obtain
\[
\|A_\alpha f\|_1
=a_\Omega F\int_1^\infty r^{-1-\alpha}\dd r
=\frac{a_\Omega F}{\alpha}.
\]

Take the spectral projection
$e_{1,2}=\dsone_{[0,t]}(A_\alpha f)$.
Then the operator norm of $A_\alpha f$ compressed by this projection
does not exceed $t$. Therefore, applying the two-sided compression
by $e_{1,2}$ to the above two operator-order inequalities respectively,
we see that the operator norms of the real and imaginary parts of
$E_{\alpha,\varepsilon}f$ after compression do not exceed $t$. Thus
\begin{align*}
	\varphi(\dsone_{\cN}-e_{1,2})
	\le\frac{a_\Omega F}{\alpha t},\qquad
	\sup_{\varepsilon\ge1}
	\|e_{1,2}(E_{\alpha,\varepsilon}f)e_{1,2}\|_\infty\le2t.
\end{align*}

Taking $e_1=e_{1,1}\wedge e_{1,2}$, and using the triangle inequality
together with the subadditivity of the trace with respect to the
supremum of projections, we obtain
\begin{align*}
	\sup_{\varepsilon\ge1}
	\|e_1(T_{\Omega,\alpha,\varepsilon}f)e_1\|_\infty\le3t,
	\qquad
	\varphi(\dsone_{\cN}-e_1)\lesssim_{d,\alpha}\frac{F}{t}.
	\numberthis\label{eq:large-truncation}
\end{align*}

When $0<\varepsilon<1$, set
\[
I_{\alpha,\varepsilon}f
=\int_{\varepsilon<|y|<1}e^{\mathrm i/|y|^\alpha}
\frac{\Omega(y')}{|y|^d}f(\cdot-y)\dd y.
\]
Then
\[
T_{\Omega,\alpha,\varepsilon}f
=I_{\alpha,\varepsilon}f+T_{\Omega,\alpha,1}f.
\]

The second term is already controlled by the large-scale truncation
estimate \eqref{eq:large-truncation}. To estimate the first term,
we adopt the decomposition in Section~\ref{sec:main-estimates} and set
\begin{align*}
	S_Nf=\sum_{N\le j\le0}K_{j,\Omega}*f,\qquad N\le0.
	\numberthis\label{eq:tails}
\end{align*}

Choose $N\in\bZ$ such that
\(
2^N\le\varepsilon<2^{N+1}.
\)
Since $\supp\chi\subset(1/2,2)$
and the dilates of $\chi$ form a partition of unity, the two cutoffs can differ only
near the endpoints of the interval of integration. In fact,
\begin{align*}
  \left|\dsone_{\{\varepsilon<r<1\}}-\sum_{j=N}^0\chi(2^{-j}r)\right| \le \dsone_{[2^{N-1},2^{N+1}]}(r)+\dsone_{[1,2]}(r).
\end{align*}
The first of the two characteristic functions is majorized by
$\sum_{j=N-1}^{N+1}\chi(2^{-j}r)$ and the second by $\chi(r)+\chi(r/2)$. We therefore
need an estimate for the integrals over dyadic annuli, with one projection for all the
annuli.

\begin{citedlemma}[{\cite[Lemma~A.6 and Section~3.5]{CaoLi26}}]\label{lem:annular}
Assume the hypotheses of Theorem~\ref{thm:nonmax} and $C_\Omega=1$ for $\Omega$. With $\chi$ as in
Section~\ref{sec:main-estimates} write
\begin{align*}
  M_{\Omega,j}f=\big[|\Omega(y')||y|^{-d}\chi(2^{-j}|y|)\big]*f, \qquad j\in\bZ.
\end{align*}
Let $f\in L_1(\cN)_+$ and $F=\|f\|_1$. For every $t>0$, there exists a projection
$e_2\in\cP(\cN)$ such that
\begin{align*}
  \sup_{j\in\bZ}\|e_2(M_{\Omega,j}f)e_2\|_\infty\le t, \qquad \varphi(\dsone_{\cN}-e_2)\lesssim_d F/t. \numberthis\label{eq:annular-max}
\end{align*}
\end{citedlemma}

Write $A_N=\sum_{j=N-1}^{N+1}M_{\Omega,j}f+M_{\Omega,0}f+M_{\Omega,1}f$.
Since $f\ge0$, the estimate for the difference of the cutoffs shows that both the real
and imaginary parts of $I_{\alpha,\varepsilon}f-S_Nf$ lie between $-A_N$ and $A_N$.
By Lemma~\ref{lem:annular}, $\|e_2A_Ne_2\|_\infty\le5t$, whence
\begin{align*}
  \|e_2(I_{\alpha,\varepsilon}f-S_Nf)e_2\|_\infty \le 10t\qquad(2^N\le\varepsilon<2^{N+1},\ 0<\varepsilon<1).
\end{align*}
It remains only to prove that for each $\lambda>0$ there exists a projection $e_3$
independent of $N$ and satisfying
\begin{align*}
  \sup_{N\le0}\|e_3(S_Nf)e_3\|_\infty\lesssim_{d,\alpha}\lambda, \qquad \varphi(\dsone_{\cN}-e_3)\lesssim_{d,\alpha}F/\lambda. \numberthis\label{eq:dyadic-goal}
\end{align*}
In fact, taking $t=\lambda$ in the previous estimate and then taking the infimum of
$e_1,e_2,e_3$ yields a common projection valid for all
$T_{\Omega,\alpha,\varepsilon}f$. Details will be given at the end of this section.

\subsection{The good function and the contribution of large values of \texorpdfstring{$|\Omega|$}{|Omega|}}
Apply Lemma~\ref{nm:lem:CZ} to decompose $f$ at height $\lambda$, obtaining $f=g+b+h$.
We continue to use the notation in \eqref{nm:eq:cuculescu} through
\eqref{nm:eq:cancellation} and adopt the conventions $b_{k,0}=b_k$, $g_{k,0}=0$. From
\eqref{nm:eq:p-projections}, \eqref{nm:eq:stopping-bounds}, and the trace-preserving
property of conditional expectations, we obtain
\begin{align*}
  \lambda\sum_k\varphi(p_k) \le\sum_k\varphi(p_kf_kp_k) =\sum_k\varphi(p_kfp_k) \le\varphi(f)=F. \numberthis\label{eq:stop}
\end{align*}

As long as the $L_1$ norms or the $L_2$ norms of the terms are summable, the following
lemma provides a common projection valid for all partial sums. Part~\textup{(i)} was
proved by Cao and Li~\cite[Lemma~2.3]{CaoLi26}. For the reader's convenience, we give
proofs of both parts here.
\begin{lemma}\label{lem:abs-sums}
Let $(x_i)$ be a finite or countable family in $L_0(\cN)$ and let $t>0$.
\begin{enumerate}[label=(\roman*),leftmargin=2.3em]
\item If $S_1=\sum_i\|x_i\|_1<\infty$, there exists a projection $e$ such that
\begin{align*}
  \varphi(\dsone_{\cN}-e)\le2S_1/t,\qquad \left\|e\left(\sum_i c_ix_i\right)e\right\|_\infty\le t \quad\text{for all }|c_i|\le1.
\end{align*}
\item If $S_2=\sum_i\|x_i\|_2<\infty$, there exists a projection $e$ such that
\begin{align*}
  \varphi(\dsone_{\cN}-e)\le S_2^2/t^2,\qquad \left\|\left(\sum_i c_ix_i\right)e\right\|_\infty\le t \quad\text{for all }|c_i|\le1.
\end{align*}
\end{enumerate}
In either case the projection is independent of the coefficients and hence works for
all partial sums and tails.
\end{lemma}
\begin{proof}
We first prove \textup{(i)}. Let
\[
A=\sum_i|x_i|,\qquad B=\sum_i|x_i^*|,\qquad
e=\dsone_{[0,t]}(A)\wedge\dsone_{[0,t]}(B).
\]
Since $\varphi(A)=\varphi(B)=S_1$, by Chebyshev's inequality and
the subadditivity of the trace with respect to the supremum of
projections, we obtain
\(
\varphi(\dsone_{\cN}-e)\le\frac{2S_1}{t}.
\)
When $|c_i|\le1$, the first inequality below follows from the polar
decomposition of $x_i$. For any finite index set $I$, summing the
first inequality over $i\in I$, then increasing the two diagonal
entries of the resulting matrix in the operator order to $B$ and $A$,
respectively, and finally taking the two-sided compression by
$\operatorname{diag}(e,e)$, we obtain the second inequality
\[
\begin{pmatrix}
	|x_i^*|&c_ix_i\\
	\overline{c_i}x_i^*&|x_i|
\end{pmatrix}\ge0,\qquad
\begin{pmatrix}
	eBe&eY_Ie\\
	eY_I^*e&eAe
\end{pmatrix}\ge0,\qquad
Y_I=\sum_{i\in I}c_ix_i.
\]
Therefore, from the positivity of the above block operator matrix,
we deduce
\[
\|eY_Ie\|_\infty^2
\le\|eAe\|_\infty\|eBe\|_\infty\le t^2.
\]

Next, we prove \textup{(ii)}. If $S_2=0$, it suffices to take
$e=\dsone_{\cN}$. In what follows, we assume $S_2>0$, omit all
zero terms, and set
\(
w_i=\frac{\|x_i\|_2}{S_2}.
\)
For any finite index set $I$, by the weighted Cauchy--Schwarz
inequality, we obtain
\begin{align*}
	\left|\sum_{i\in I}c_ix_i\right|^2
	&\le\left(\sum_{i\in I}w_i|c_i|^2\right)
	\sum_{i\in I}w_i^{-1}|x_i|^2\le Q:=\sum_iw_i^{-1}|x_i|^2,
	\text{where} \quad
	\varphi(Q)=S_2^2.
\end{align*}

Taking the spectral projection $e=\dsone_{[0,t^2]}(Q)$, we obtain
\[
\varphi(\dsone_{\cN}-e)\le\frac{S_2^2}{t^2},\qquad
\left\|\left(\sum_{i\in I}c_ix_i\right)e\right\|_\infty\le t.
\]
In both cases above, the choice of the projection $e$ is independent
of the finite index set $I$ and the coefficients $c_i$. Hence a
single projection can simultaneously control all finite sums
satisfying the conditions.

For a countable family, the series defining $A,B$ in \textup{(i)} and $Q$ in
\textup{(ii)} converge in $L_1$.
The series $\sum_i c_ix_i$ converges in $L_1$ and $L_2$, respectively, and hence in
measure in either case.
The same projection works for every finite sum. Since the closed ball of radius $t$ in
$\cN$ is closed in the measure topology, the estimates pass to the limit.
\end{proof}

We first estimate the good function $g$. By \eqref{nm:eq:single-L2} and part~2 of
Lemma~\ref{nm:lem:CZ},
\begin{align*}
  \sum_{j\le0}\|K_{j,\Omega}*g\|_2 &\lesssim_\alpha a_\Omega\|g\|_2\sum_{j\le0}2^{\alpha j/2} \lesssim_{d,\alpha} a_\Omega\sqrt{\lambda F} \lesssim_{d,\alpha}\sqrt{\lambda F}.
\end{align*}
Apply Lemma~\ref{lem:abs-sums}\textup{(ii)} with $x_j=K_{j,\Omega}*g$ and $t=\lambda$.
Taking $c_j=\dsone_{\{N\le j\le0\}}$ for each $N\le0$, we obtain a projection $e_{3,1}$ satisfying
\begin{align*}
  \sup_{N\le0}\|e_{3,1}(S_Ng)e_{3,1}\|_\infty\le\lambda,\qquad \varphi(\dsone_{\cN}-e_{3,1})\lesssim_{d,\alpha}F/\lambda.
\end{align*}

Consider next $S_N(b+h)$. To accommodate the grids used below we carry out the
localization of Section~\ref{sec:nonmax-proof} with $D=2^{18}$ and put
\begin{align*}
  \zeta_0=\dsone_{\cN}-\bigvee_{Q\in\cQ}p_Q\dsone_{DQ}.
\end{align*}
As $D>513$,
\begin{align*}
  \zeta_0\le\dsone_{\cN}-\bigvee_{Q\in\cQ}p_Q\dsone_{513Q},
\end{align*}
the projection on the right being that of Lemma~\ref{nm:lem:CZ}. Hence by
subadditivity of the trace on joins and \eqref{eq:stop},
\begin{align*}
  \varphi(\dsone_{\cN}-\zeta_0)\le D^d\sum_k\varphi(p_k) \lesssim_d\frac F\lambda.
\end{align*}
Thus, for any projection $e\le\zeta_0$, taking $I=\{N,\ldots,0\}$ in
\eqref{nm:eq:localized-sum} and compressing both sides by $e$ gives
\begin{align*}
  e\bigl(S_N(f-g)\bigr)e=e\Bigg[\sum_{n\ge8}\sum_{N\le j\le0}K_{j,\Omega}*b_{n-j,0} +\sum_{n\ge8,r\ge1}\sum_{N\le j\le0} K_{j,\Omega}*(b_{n-j,r}+g_{n-j,r})\Bigg]e. \numberthis\label{eq:localized-tails}
\end{align*}
Write $s=n+r$ and $B=B(s)$, where $\cB$ and $B(s)$ are defined as in
Section~\ref{nm:subsec:small}. We continue to use the notation $\Omega_B$ as defined
in \eqref{nm:eq:B-angular} and write $\eta=\eta_\alpha$. When $j\le0$, we decompose
the original kernel according to the size of $|\Omega|$ without smoothing the radial
variable. Let
\begin{align*}
  H_{j,B}=K_{j,\Omega_B},\qquad R_{j,B}=K_{j,\Omega-\Omega_B},\qquad K_{j,\Omega}=H_{j,B}+R_{j,B}. \numberthis\label{eq:angular-split}
\end{align*}
We first handle the contribution from large values of $|\Omega|$. By definition,
\begin{align*}
  R_{j,B}(y)=e^{\mathrm i/|y|^\alpha} \frac{\Omega(y')\dsone_{\{|\Omega(y')|>a_\Omega2^{\eta B}\}}}{|y|^d} \chi(2^{-j}|y|).
\end{align*}
We write $c_\chi=\int_0^\infty\chi(u)\dd u/u$. For each $j\le0$, we use polar
coordinates and make the change of variables $u=2^{-j}r$, obtaining
\begin{align*}
  \begin{aligned}
    \|R_{j,B}\|_1 &=\left(\int_0^\infty\chi(2^{-j}r)\frac{\dd r}{r}\right) \int_{|\Omega|>a_\Omega2^{\eta B}}|\Omega(\theta)|\dd\sigma(\theta) \\
    &=c_\chi\int_{|\Omega|>a_\Omega2^{\eta B}}|\Omega(\theta)|\dd\sigma(\theta) =:\gamma_{B}.
  \end{aligned} \numberthis\label{eq:gamma}
\end{align*}
The right-hand side is independent of $j$, and hence $\gamma_B=\sup_{j\le0}\|R_{j,B}\|_1$.

For each $\theta$, first sum over those $B\in\cB$ for which
$a_\Omega2^{\eta B}<|\Omega(\theta)|$, and then integrate in $\theta$.
As in the proof of the first estimate in \eqref{nm:eq:B-weighted-sums}, it follows
from \eqref{eq:gamma} that
\begin{align*}
  \sum_{B\in\cB}B\gamma_{B} \lesssim_{d,\alpha}C_\Omega=1. \numberthis\label{eq:error-sums}
\end{align*}

Consider the off-diagonal terms first. For fixed $j$ and $B$, the kernel $R_{j,B}$
does not depend on $n$ or $r$.
Thus we may add the good and bad terms in each group before convolving, obtaining
\begin{align*}
  R_{j,B}*\sum_{\substack{n\ge8,\ r\ge1\\B\le n+r<2B}} (g_{n-j,r}+b_{n-j,r})=R_{j,B}*h_j^B.
\end{align*}
Here $h_j^B$ is defined as in Lemma~\ref{nm:lem:cumulative}. By Young's inequality and
\eqref{nm:eq:band-h}, we obtain
\begin{align*}
  \sum_{j\le0}\|R_{j,B}*h_j^B\|_1 \le\gamma_{B}\sum_{j\le0}\|h_j^B\|_1 \le12BF\gamma_{B}.
\end{align*}
Denote the corresponding partial sum by
\begin{align*}
  R_N^{\mathrm{off}} :=\sum_{B\in\cB}\sum_{N\le j\le0}R_{j,B}*h_j^B.
\end{align*}
Summing over $B$ and using \eqref{eq:error-sums}, we obtain
\begin{align*}
  \sum_{B\in\cB}\sum_{j\le0}\|R_{j,B}*h_j^B\|_1 \le12F\sum_{B\in\cB}B\gamma_{B} \lesssim_{d,\alpha}F.
\end{align*}

For the diagonal terms, put
\begin{align*}
  R_N^{\mathrm d} :=\sum_{n\ge8}\sum_{N\le j\le0}R_{j,B(n)}*b_{n-j,0}.
\end{align*}
For fixed $n$, each diagonal term occurs at most once as the scale varies. By Young's
inequality and Lemma~\ref{nm:lem:CZ},
\begin{align*}
  \sum_{j\le0}\|R_{j,B(n)}*b_{n-j,0}\|_1 \le\gamma_{B(n)}\sum_{j\le0}\|b_{n-j,0}\|_1 \le\gamma_{B(n)}\sum_k\|b_{k,0}\|_1 \lesssim F\gamma_{B(n)}.
\end{align*}
Since $B(n)=B$ if and only if $B\le n<2B$, there are exactly $B$ such integers $n$.
Another application of \eqref{eq:error-sums} yields
\begin{align*}
  \sum_{n\ge8}\sum_{j\le0}\|R_{j,B(n)}*b_{n-j,0}\|_1 \lesssim F\sum_{n\ge8}\gamma_{B(n)} =F\sum_{B\in\cB}B\gamma_{B} \lesssim_{d,\alpha}F.
\end{align*}
Combining the two estimates, we obtain
\begin{align*}
  \sum_{n\ge8,j\le0}\|R_{j,B(n)}*b_{n-j,0}\|_1 +\sum_{B\in\cB,j\le0}\|R_{j,B}*h_j^B\|_1 \lesssim_{d,\alpha}F. \numberthis\label{eq:absolute-errors}
\end{align*}
We apply Lemma~\ref{lem:abs-sums}\textup{(i)} to the union of the two families in
\eqref{eq:absolute-errors}. Given $t>0$, the projection $e_{3,2}$ works for every
admissible choice of coefficients, hence in particular for
$c_j^{(N)}=\dsone_{\{N\le j\le0\}}$ in both sums. Thus
\begin{align*}
  \sup_{N\le0}\|e_{3,2}(R_N^{\mathrm d}+R_N^{\mathrm{off}})e_{3,2}\|_\infty\le t, \qquad \varphi(\dsone_{\cN}-e_{3,2})\lesssim_{d,\alpha}\frac Ft.
\end{align*}
We take $t=\lambda$ for the contribution of $R_{j,B}$. Summing the off-diagonal terms
within each group before taking norms accounts for the single factor $B$ in the sum
estimated in \eqref{eq:error-sums}.

For $H_{j,B}$, we again divide the scales into two classes according to
\eqref{nm:eq:N-rho}–\eqref{nm:eq:B-scale-split}. Write $\rho=\rho_\alpha$. When
$-2\rho B\le j\le0$, the growth of the radial derivatives can be controlled by $B$, so
we can apply the microlocal estimate in \cite{Hong26,Seeger96}. When $j<-2\rho B$, we
use the oscillatory decay estimate in Theorem~\ref{thm:SC}.

\subsection{Estimates on \texorpdfstring{$J_B^{(1)}$}{J B (1)}}
The set $J_B^{(1)}$ consists of $\lfloor2\rho B\rfloor+1$ indices. For the main terms
of the microlocal decomposition this count allows us to pass from a bound on the sum
of the squared $L_2$ norms to a bound on the sum of the norms by Cauchy--Schwarz. For
the remainders we sum the $L_1$ norms directly. These are the two bounds required in
Lemma~\ref{lem:abs-sums}.

To check the kernel hypotheses, fix $B\in\cB$ and set
$\widetilde H_{j,B}=\dsone_{J_B^{(1)}}(j)K_{j,\Omega_B}$. Since
$\supp\chi\subset(1/2,2)$, we have
\begin{align*}
  \supp\widetilde H_{j,B} \subset\{x:2^{j-1}\le|x|\le2^{j+1}\} \subset\{x:2^{j-2}\le|x|\le2^{j+2}\}.
\end{align*}
For each nonnegative integer $m$, write
\begin{align*}
  \mathfrak M_{m,B} =\sup_{0\le\ell\le m}\sup_{j\in\bZ} \esssup_{\theta\in\sph}\sup_{t>0} t^{d+\ell}\bigl|\partial_t^\ell\widetilde H_{j,B}(t\theta)\bigr|.
\end{align*}
For $t\approx2^j$ and every integer $q\ge0$, we have
\begin{align*}
  t^q\bigl|\partial_t^q e^{\mathrm i/t^\alpha}\bigr| \lesssim_{\alpha,q}(1+t^{-\alpha})^q,\qquad t^{d+q}\bigl|\partial_t^q[t^{-d}\chi(2^{-j}t)]\bigr|\lesssim_{d,q}1.
\end{align*}
For $j\in J_B^{(1)}$, the product rule, together with
$|\Omega_B|\le a_\Omega2^{\eta B}$ and $-2\rho B\le j\le0$, gives
\begin{align*}
  t^{d+\ell}\bigl|\partial_t^\ell\widetilde H_{j,B}(t\theta)\bigr| \lesssim_{d,\alpha,\ell}|\Omega_B(\theta)|(1+2^{-\alpha j})^\ell \lesssim_{d,\alpha,\ell}a_\Omega2^{(\eta+2\alpha\ell\rho)B}.
\end{align*}
Consequently,
\begin{align*}
  \mathfrak M_{0,B}\lesssim_d a_\Omega2^{\eta B},\qquad \mathfrak M_{N_*,B}\lesssim_{d,\alpha} a_\Omega2^{(\eta+2\alpha N_*\rho)B}. \numberthis\label{eq:MN-growth}
\end{align*}
Decompose $\widetilde H_{j,B}$ as in \eqref{nm:eq:micro} with parameter $B$, and
denote the main term by $\Gamma_{j,B}$.
Since $\Gamma_{j,B}=0$ holds for all $j\notin J_B^{(1)}$, it follows from
\eqref{eq:angular-split} that, for all $j\le0$, we have
\begin{align*}
  K_{j,\Omega} =R_{j,B}+\Gamma_{j,B} +\dsone_{J_B^{(1)}}(j)(H_{j,B}-\Gamma_{j,B}) +\dsone_{J_B^{(2)}}(j)K_{j,\Omega_B}. \numberthis\label{eq:full-kernel-split}
\end{align*}
The first term is already controlled by \eqref{eq:absolute-errors}, and the last term
will be treated in the next subsection. Here we estimate the middle two terms.

Fix integers $n\ge8$ and $r\ge0$, and set $s=n+r$, $B=B(s)$. The constants $c_1,c_2$
are chosen as in Section~\ref{nm:subsec:regular}. To estimate the sum of squares of
the norms of the main terms, set
\begin{align*}
  X_j=\Gamma_{j,B}*(b_{n-j,r}+g_{n-j,r}), \qquad j\in J_B^{(1)}.
\end{align*}

To estimate the square sum we will average the following $L_2$ bound over the signs.
\begin{lemma}\label{lem:regular-signed}
For any choice of signs $\epsilon_j\in\{\pm1\}$, we have
\begin{align*}
  \left\|\sum_{j\in J_B^{(1)}}\epsilon_jX_j\right\|_2^2 \lesssim_{d,\alpha}a_\Omega^2(1+r)2^{-2c_1B}\lambda F. \numberthis\label{eq:regular-signed}
\end{align*}
The implicit constant is independent of $n$, $r$, and the choice of signs.
\end{lemma}
\begin{proof}
When $\widetilde H_{j,B}$ is replaced by $\epsilon_j\widetilde H_{j,B}$, the bounds on
the support and on the radial derivatives both remain unchanged, while the main term
in the microlocal decomposition becomes $\epsilon_j\Gamma_{j,B}$. In view of
$8\le B\le n+r$, we can take $B$ as the microlocal parameter in
Lemma~\ref{nm:lem:micro-corner} and Lemma~\ref{nm:lem:micro-good}.

Let $k=n-j$. When $r\ge1$, we have
\begin{align*}
  b_{k,r}=p_kfp_{k+r}-p_kf_{k+r}p_{k+r} +(p_kfp_{k+r})^*-(p_kf_{k+r}p_{k+r})^*.
\end{align*}
For the first two terms, substitute $F_j=f$ and $F_j=f_{n+r-j}$, respectively, into
\eqref{nm:eq:Hong31}. For the last two terms, use the conclusion in
Lemma~\ref{nm:lem:micro-corner} concerning $X_j^*$. The triangle inequality now gives
the first estimate below. The second is \eqref{nm:eq:Hong32} applied to $g_{n-j,r}$.
\begin{align*}
  \left\|\sum_{j\in J_B^{(1)}}\epsilon_j\Gamma_{j,B}*b_{n-j,r}\right\|_2 &\lesssim_{d,\alpha} \mathfrak M_{0,B}2^{-B/4} \sqrt{1+(B-n)_+}\sqrt{\lambda F}, \\
  \left\|\sum_{j\in J_B^{(1)}}\epsilon_j\Gamma_{j,B}*g_{n-j,r}\right\|_2 &\lesssim_d \mathfrak M_{0,B}2^{-B/4}\sqrt{\lambda F}.
\end{align*}
When $r=0$, we have $b_{k,0}=p_kfp_k-p_kf_kp_k$ and $g_{k,0}=0$, so the same estimates
follow from \eqref{nm:eq:Hong31}.
By \eqref{eq:MN-growth} and $(B-n)_+\le r$,
\begin{align*}
  \left\|\sum_{j\in J_B^{(1)}}\epsilon_jX_j\right\|_2 \lesssim_{d,\alpha} a_\Omega 2^{-c_1B}\sqrt{(1+r)\lambda F}.
\end{align*}
Squaring both sides gives \eqref{eq:regular-signed}.
\end{proof}

Let the $\epsilon_j$ be independent random signs, each taking the values $\pm1$ with
equal probability.
Since $\bE_\epsilon(\epsilon_i\epsilon_j)=0$ for $i\ne j$, the cross terms vanish upon
averaging the squared norm.
Lemma~\ref{lem:regular-signed} therefore gives
\begin{align*}
  \sum_{j\in J_B^{(1)}}\|X_j\|_2^2 =\bE_\epsilon\left\|\sum_{j\in J_B^{(1)}}\epsilon_jX_j\right\|_2^2 \lesssim_{d,\alpha}a_\Omega^2(1+r)2^{-2c_1B}\lambda F. \numberthis\label{eq:regular-square}
\end{align*}

Recall that $m_B=\#J_B^{(1)}=\lfloor2\rho B\rfloor+1$. By Cauchy--Schwarz, replacing
the square root of the sum of squares by the sum of the norms will introduce a factor
of at most $\sqrt{m_B}$.

\begin{lemma}\label{lem:regular-local}
Given $t>0$ there is a projection $e_{n,r}^{(1)}\in\cP(\cN)$ independent of $N$ for which
\begin{align*}
  \sup_{N\le0}\left\|e_{n,r}^{(1)} \left(\sum_{\substack{j\in J_B^{(1)}\\j\ge N}}X_j\right) e_{n,r}^{(1)}\right\|_\infty\le t, \numberthis\label{eq:regular-local-height} \\
  \varphi(\dsone_{\cN}-e_{n,r}^{(1)})\le\frac{m_B}{t^2}\sum_{j\in J_B^{(1)}}\|X_j\|_2^2 \lesssim_{d,\alpha} \frac{\lambda a_\Omega^2F}{t^2}(1+B)(1+r)2^{-2c_1B}. \numberthis\label{eq:regular-local-trace}
\end{align*}
\end{lemma}
\begin{proof}
By the Cauchy–Schwarz inequality and \eqref{eq:regular-square}, we obtain
\begin{align*}
  \left(\sum_{j\in J_B^{(1)}}\|X_j\|_2\right)^2 \le m_B\sum_{j\in J_B^{(1)}}\|X_j\|_2^2 \lesssim_{d,\alpha}a_\Omega^2(1+B)(1+r)2^{-2c_1B}\lambda F.
\end{align*}
Apply Lemma~\ref{lem:abs-sums}\textup{(ii)} with $x_j=X_j$ and choose
$c_j=\dsone_{\{j\ge N\}}$ for each $N$.
The resulting projection $e=e_{n,r}^{(1)}$ is independent of $N$. The conclusion
follows from $\|eXe\|_\infty\le\|Xe\|_\infty$.
\end{proof}

We now turn to the remainder. Write
\begin{align*}
  \Delta_{j,B}=H_{j,B}-\Gamma_{j,B},\qquad j\in J_B^{(1)}.
\end{align*}

By Lemma~\ref{lem:abs-sums}\textup{(i)}, it suffices to obtain an $L_1$ bound that is
summable in $n$ and $r$.
\begin{lemma}\label{lem:regular-remainder}
When $n\ge8$, $r\ge0$, and $B=B(n+r)$ hold, we have
\begin{align*}
  \sum_{j\in J_B^{(1)}} \bigl(\|\Delta_{j,B}*b_{n-j,r}\|_1+\|\Delta_{j,B}*g_{n-j,r}\|_1\bigr) \lesssim_{d,\alpha}a_\Omega F\bigl(2^{-c_1B}+2^{-c_2B}\bigr).
\end{align*}
\end{lemma}
\begin{proof}
From \eqref{nm:eq:cancellation}, we obtain
\begin{align*}
  \bE_{s-j} b_{n-j,r}=0\quad(r\ge0),\qquad \bE_{s-j-1} g_{n-j,r}=0\quad(r\ge1).
\end{align*}
Thus, the bad term has mean zero on every dyadic cube of side length $2^{j-s}$, and
the off-diagonal good term has mean zero on every dyadic cube of side length
$2^{j-s+1}$. In Lemma~\ref{nm:lem:micro-remainder}, take the microlocal decomposition
parameter to be $B$ and the order of differentiation to be $N_*$. By
\eqref{eq:MN-growth}, the factor on the right-hand side satisfies
\begin{align*}
  \mathfrak a_B :=\mathfrak M_{0,B}2^{-B/4} +\mathfrak M_{N_*,B}2^{(d-N_*/4)B} \lesssim_{d,\alpha}a_\Omega\bigl(2^{-c_1B}+2^{-c_2B}\bigr).
\end{align*}
Fix $j\in J_B^{(1)}$. For $Q\in\cQ_{s-j}$, set $F_Q=\dsone_Qb_{n-j,r}$. Since
$\int_QF_Q=0$, $\ell(Q)=2^{j-s}$, and $B\le s$ hold, choosing $m=s$ immediately yields
\begin{align*}
  \|\Delta_{j,B}*b_{n-j,r}\|_1 \le\sum_{Q\in\cQ_{s-j}}\|\Delta_{j,B}*F_Q\|_1 \lesssim_d\mathfrak a_B\sum_{Q\in\cQ_{s-j}}\|F_Q\|_1 =\mathfrak a_B\|b_{n-j,r}\|_1.
\end{align*}
For $r\ge1$ and $P\in\cQ_{s-j-1}$, set $G_P=\dsone_Pg_{n-j,r}$.
Here $\int_PG_P=0$ and $\ell(P)=2^{j-(s-1)}$. Taking $m=s-1$ and using $B\le s=m+1$,
we obtain in the same way
\begin{align*}
  \|\Delta_{j,B}*g_{n-j,r}\|_1\lesssim_d\mathfrak a_B\|g_{n-j,r}\|_1.
\end{align*}
When $r=0$, we have $g_{n-j,0}=0$. Summing over $j$ and applying Lemma~\ref{nm:lem:CZ}
and \eqref{nm:eq:g-L1}, we get
\begin{align*}
  \sum_{j\in J_B^{(1)}} \bigl(\|\Delta_{j,B}*b_{n-j,r}\|_1+\|\Delta_{j,B}*g_{n-j,r}\|_1\bigr) \lesssim_d\mathfrak a_B \sum_k\bigl(\|b_{k,r}\|_1+\|g_{k,r}\|_1\bigr) \lesssim_{d,\alpha}\mathfrak a_B F.
\end{align*}
The bound for $\mathfrak a_B$ now gives the assertion.
\end{proof}

Next, we sum over $n$ and $r$, first treating the main terms.
We choose appropriate thresholds $u_s$ so that both the thresholds
and the traces of the corresponding complementary projections
are summable.

For each $s\ge8$, there are exactly $s-7$ pairs of integers $(n,r)$
satisfying $n\ge8$, $r\ge0$, and $n+r=s$, and
\(
s/2<B(s)\le s.
\)

In Lemma~\ref{lem:regular-local}, we take
\(
t=u_s:=\lambda(1+s)^{-4}2^{-c_1s/4}.
\)
Since
\(
u_s^{-2}2^{-2c_1B(s)}
\le\lambda^{-2}(1+s)^8\,2^{-c_1s/2},
\)
combining this with the trace estimate for the complementary
projections in \eqref{eq:regular-local-trace} and $a_\Omega\le1$,
we obtain
\begin{align*}
	\sum_{n\ge8,r\ge0}\varphi(\dsone_{\cN}-e_{n,r}^{(1)})
	&\lesssim_{d,\alpha}\frac{a_\Omega^2 F}{\lambda}
	\sum_{s\ge8}s(1+s)^{10}2^{-c_1s/2}\lesssim_{d,\alpha}\frac F\lambda,\\
	\sum_{n\ge8,r\ge0}u_{n+r}
	&=\lambda\sum_{s\ge8}(s-7)(1+s)^{-4}2^{-c_1s/4}\lesssim_{d,\alpha}\lambda.
\end{align*}
Let $e_{3,3}=\bigwedge_{n\ge8,r\ge0}e_{n,r}^{(1)}$. By
\eqref{eq:regular-local-height}, for every pair of indices $(n,r)$, the norm of the
corresponding partial sum is at most $u_{n+r}$, where the norm is taken after
compression by the projection $e_{3,3}$. Therefore, the series converges uniformly in
the operator norm with respect to $N$. Using the subadditivity of the trace with
respect to suprema of projections, we obtain
\begin{align*}
  \begin{gathered}
    \varphi(\dsone_{\cN}-e_{3,3})\lesssim_{d,\alpha}F/\lambda, \\
    \sup_{N\le0}\left\|e_{3,3}\left(\sum_{n\ge8,r\ge0} \sum_{\substack{j\in J_{B(n+r)}^{(1)}\\j\ge N}} \Gamma_{j,B(n+r)}*(b_{n-j,r}+g_{n-j,r})\right)e_{3,3}\right\|_\infty \lesssim_{d,\alpha}\lambda.
  \end{gathered} \numberthis\label{eq:regular-maximal}
\end{align*}

For the remainders, summing the estimate of Lemma~\ref{lem:regular-remainder} over $s=n+r$ gives
\begin{align*}
  &\sum_{n\ge8,r\ge0}\sum_{j\in J_{B(n+r)}^{(1)}} \|\Delta_{j,B(n+r)}*(b_{n-j,r}+g_{n-j,r})\|_1 \\
  &\qquad\lesssim_{d,\alpha}a_\Omega F \sum_{s\ge8}(s-7)\bigl(2^{-c_1s/2}+2^{-c_2s/2}\bigr) \lesssim_{d,\alpha}a_\Omega F.
\end{align*}
Take $c_{n,r,j}^{(N)}=\dsone_{\{j\ge N\}}$ in Lemma~\ref{lem:abs-sums}\textup{(i)}.
For every $t>0$ there is a projection $e_{3,4}\in\cP(\cN)$, independent of $N$, such that
\begin{align*}
  \begin{gathered}
    \sup_{N\le0}\left\|e_{3,4} \left(\sum_{n\ge8,r\ge0} \sum_{\substack{j\in J_{B(n+r)}^{(1)}\\j\ge N}} \Delta_{j,B(n+r)}*(b_{n-j,r}+g_{n-j,r})\right) e_{3,4}\right\|_\infty\le t, \\
    \varphi(\dsone_{\cN}-e_{3,4})\lesssim_{d,\alpha}\frac{a_\Omega F}{t}.
  \end{gathered}
\end{align*}
Taking $t=\lambda$, we see that $e_{3,3}$ and $e_{3,4}$ control the main terms and the
remainders, respectively, on the first class of scales.

\subsection{Estimates on \texorpdfstring{$J_B^{(2)}$}{J B (2)}}
As before, set $s=n+r$ and $B=B(s)$. If $j\in J_B^{(2)}$, then $j<-2\rho B<-\rho s$.
Since $j$ is unbounded below, we can no longer estimate the sum of the norms by
counting scales as in the preceding subsection.
For the off-diagonal good terms, the proof of \eqref{nm:eq:osc-g} already gives a
bound for the sum of the $L_2$ norms.
We first treat the bad terms $b_{n-j,r}$.

We shall choose a common projection $\zeta\le\zeta_0$ for all $n,r$ such that
$\varphi(\dsone_{\cN}-\zeta)\lesssim_{d,\alpha}F/\lambda$.
For each $n,r$ and $t>0$, we then seek a projection $e_{n,r}\le\zeta$ such that
\begin{align*}
  \sup_{N\le0}\left\|e_{n,r}\left( \sum_{\substack{j\in J_B^{(2)}\\j\ge N}} K_{j,\Omega_B}*b_{n-j,r}\right)e_{n,r}\right\|_\infty\le t,
\end{align*}
with a bound for $\varphi(\zeta-e_{n,r})$ that decays in $s$.
Thus, when we take the meet of the projections $e_{n,r}$, the term
$\varphi(\dsone_{\cN}-\zeta)$ occurs only once.

To control all partial sums simultaneously, we multiply each convolution term on the
left by a scale-dependent unitary operator. We first extend the preceding $L_2$
estimate (see Section~\ref{nm:subsec:strong}) to positive operator matrices.

Let $\omega\in L_\infty(\sph)$, and let $\cI\subset\bZ_{\le0}$ be a finite set. For
each $j\in\cI$, let $X_j\in\cN\cap L_1(\cN)$. As in \eqref{nm:eq:TTstar}, expanding
the square and pairing conjugate terms gives
\begin{align*}
  \left\|\sum_{j\in\cI}K_{j,\omega}*X_j\right\|_2^2 \le2\sum_{j\in\cI}\sum_{\substack{i\in\cI\\i\le j}} \iint_{\bR^d\times\bR^d}|G_{j,i}^\omega(y,z)| |\tau(X_i(y)^*X_j(z))|\dd y\dd z. \numberthis\label{eq:ttstar-sum}
\end{align*}
We next estimate the trace on the right-hand side using local averages of two diagonal entries.
For the parameters in Section~\ref{nm:subsec:strong}, we write
\begin{align*}
  \delta=\delta_\alpha,\qquad \beta=\beta_\alpha,\qquad \kappa=\kappa_\alpha.
\end{align*}

\begin{proposition}\label{prop:positive-block}
Fix $n\ge8$ and $r\ge0$, and set $s=n+r$.
Let $\cI$ be a finite subset of $\{j\le0:j<-\rho s\}$.
For $j\in\cI$, let $A_j,D_j\in\cN\cap L_1(\cN)_+$ and $X_j\in\cN\cap L_1(\cN)$ satisfy
\begin{align*}
  \begin{pmatrix}A_j&X_j\\X_j^*&D_j\end{pmatrix}\ge0.
\end{align*}
Suppose that there exist $P_j\in\cP(\cN_{n-j})$ and $Q_j\in\cP(\cN_{s-j})$ such that
\begin{align*}
  \begin{gathered}
    \sum_jP_j\le\dsone_{\cN},\quad\sum_jQ_j\le\dsone_{\cN},\quad \bE_{n-j} A_j\le C_{d,\alpha}\lambda P_j,\quad \bE_{s-j} D_j\le C_{d,\alpha}\lambda Q_j, \\
    \sum_j\|A_j\|_1\le F,\qquad\sum_j\|D_j\|_1\le F.
  \end{gathered}
\end{align*}
Then, for every $\omega\in L_\infty(\sph)$,
\begin{align*}
  \left\|\sum_{j\in\cI}K_{j,\omega}*X_j\right\|_2^2 \lesssim_{d,\alpha}\lambda\|\omega\|_\infty^2 2^{-\kappa(n+s)/2}F. \numberthis\label{eq:block-osc}
\end{align*}
The same estimate holds if $n-j$ and $s-j$ are interchanged in the hypotheses.
\end{proposition}
\begin{proof}
We first estimate the two diagonal entries separately. Put
\begin{align*}
  A_j^{(1)}=A_j,\quad A_j^{(2)}=D_j,\qquad P_j^{(1)}=P_j,\quad P_j^{(2)}=Q_j,\qquad \ell_1=n,\qquad\ell_2=s.
\end{align*}
All sums below are taken over indices in $\cI$. Fix $\nu\in\{1,2\}$, $j$, $z$ and $L>0$, and put
\begin{align*}
  V_i=\bigcup_{\substack{Q\in\cQ_{\ell_\nu-i}\\Q\cap B(z,L)\ne\varnothing}}Q, \qquad V=B(z,L+\sqrt d\,2^{j-\ell_\nu}).
\end{align*}
For $i\le j$, we have $V_i\subset V$.
Since $V_i$ is a union of cubes in $\cQ_{\ell_\nu-i}$, the integral of $A_i^{(\nu)}$ over $V_i$
is unchanged if we replace $A_i^{(\nu)}$ by its conditional expectation at level $\ell_\nu-i$.
The assumed bounds on these averages and the inequality $\sum_iP_i^{(\nu)}\le\dsone_{\cN}$ give
\begin{align*}
  \begin{aligned}
    \sum_{i\le j}\int_{B(z,L)}A_i^{(\nu)}(y)\dd y &\le\sum_{i\le j}\int_{V_i}\bigl(\bE_{\ell_\nu-i} A_i^{(\nu)}\bigr)(y)\dd y \le C_{d,\alpha}\lambda\int_V\sum_{i\le j}P_i^{(\nu)}(y)\dd y \\
    &\le C_{d,\alpha}\lambda|V|\dsone_{\cM} \lesssim_{d,\alpha}\lambda(L+2^{j-\ell_\nu})^d\dsone_{\cM}.
  \end{aligned} \numberthis\label{eq:block-ball}
\end{align*}
Set $R=2^j$ and $R_\nu=R2^{-\beta\ell_\nu}$.
On $|y-z|\le R_\nu$, the size estimate in Theorem~\ref{thm:SC} and \eqref{eq:block-ball}
give a factor of $2^{-d\beta\ell_\nu}$. On $|y-z|>R_\nu$, since $i\le j<-\rho s$, we have
\begin{align*}
  \left(1+\frac{2^i}{|y-z|}\right)^8 2^{i\delta} \lesssim 2^{8\beta\ell_\nu-\rho\delta s}.
\end{align*}
Since the correlation kernel is supported in $|y-z|\le4R$, we can take $L=4R$ in
\eqref{eq:block-ball}.
Combining the two estimates and arguing as in
\eqref{nm:eq:near-packing}--\eqref{nm:eq:Da-decay} with $a=\ell_\nu\le s$, we obtain
\begin{align*}
  \sum_{i\le j}\int|G_{j,i}^\omega(y,z)|A_i^{(\nu)}(y)\dd y \lesssim_{d,\alpha}\lambda\|\omega\|_\infty^22^{-\kappa\ell_\nu}\dsone_{\cM}. \numberthis\label{eq:block-weighted}
\end{align*}

We now estimate the trace in \eqref{eq:ttstar-sum}. Equip $M_2(\cM)$ with the trace
$\operatorname{Tr}_2\otimes\tau$. Apply Lemma~\ref{nm:lem:trace-cs} to the two
positive matrices with indices $i$ and $j$, evaluated at $y$ and $z$, respectively.
Taking $P=R=\operatorname{diag}(1,0)$ and $Q=S=\operatorname{diag}(0,1)$ gives
\begin{align*}
  |\tau(X_i(y)^*X_j(z))| \le\bigl[\tau(A_i(y)A_j(z))\tau(D_i(y)D_j(z))\bigr]^{1/2}.
\end{align*}
Set
\begin{align*}
  E_\nu=\sum_j\sum_{i\le j}\iint|G_{j,i}^\omega(y,z)| \tau(A_i^{(\nu)}(y)A_j^{(\nu)}(z))\dd y\dd z.
\end{align*}
Multiply both sides of \eqref{eq:block-weighted} by $A_j^{(\nu)}(z)$, take the trace,
integrate over $z$, and sum over $j$ to obtain
\begin{align*}
  E_\nu\lesssim_{d,\alpha}\lambda\|\omega\|_\infty^22^{-\kappa\ell_\nu} \sum_j\|A_j^{(\nu)}\|_1 \le C_{d,\alpha}\lambda\|\omega\|_\infty^22^{-\kappa\ell_\nu}F \qquad(\nu=1,2).
\end{align*}
Substituting the trace estimate of Lemma~\ref{nm:lem:trace-cs} into
\eqref{eq:ttstar-sum} and then using the Cauchy–Schwarz inequality and
$\ell_1+\ell_2=n+s$, we obtain
\begin{align*}
  \left\|\sum_jK_{j,\omega}*X_j\right\|_2^2 \le2(E_1E_2)^{1/2} \lesssim_{d,\alpha}\lambda\|\omega\|_\infty^22^{-\kappa(n+s)/2}F.
\end{align*}
The restrictions $\ell_1+\ell_2=n+s$ and $\ell_1,\ell_2\le s$ are symmetric in the two
indices, so we may also interchange their roles.
\end{proof}

Replacing $X_j$ by $\pm X_j$ amounts to conjugating the block matrix by a diagonal
unitary. This proves \eqref{eq:block-osc} for arbitrary signs. For partial sums the
order matters. We shall use the following lemma, which encodes the order in a product
of unitaries and requires an $L_2$ bound for the resulting sums.
\begin{citedlemma}[{\cite[Lemma~3.1]{CaoLi26}}]\label{lem:ordered}
Let $h_1,\dots,h_m\in\cP(\cN)$ satisfy $\sum_i\varphi(h_i)<\infty$, and let
$x_i\in L_1(\cN)\cap L_2(\cN)$ satisfy $h_ix_i=x_i$. For $z\in\bT$, define
\begin{align*}
  U_0(z)=\dsone_{\cN},\qquad U_i(z)=\prod_{v=1}^i(h_v^\perp+zh_v),\qquad \cF(z)=\sum_{i=1}^mU_{i-1}(z)x_i,
\end{align*}
where the factors in the product are ordered from left to right in increasing order of
their indices. For $t>0$ and $L\ge2$, there exists a projection $e$ such that
\begin{align*}
  \sup_{0\le v\le m}\left\|e\sum_{i\le v}x_i e\right\|_\infty\le t, \numberthis\label{eq:ordered-height} \\
  \varphi(\dsone_{\cN}-e)\lesssim L^{-1}\sum_i\varphi(h_i) +\frac1{t\sqrt L}\sum_i\|x_i\|_1 +\frac{(1+\log L)^2}{t^2}\sup_{z\in\bT}\|\cF(z)\|_2^2. \numberthis\label{eq:ordered-trace}
\end{align*}
The implicit constant is independent of $m$ and of the chosen von Neumann algebra.
\end{citedlemma}

Let $k=-j$; then $j\ge N$ is equivalent to $k\le-N$. With the indices $k$ in
increasing order, these sums take the form required in Lemma~\ref{lem:ordered}. To
apply this lemma, we need to estimate the following three terms:
\begin{align*}
  \sum_i\varphi(h_i),\qquad \sum_i\|x_i\|_1,\qquad \sup_{z\in\bT}\|\cF(z)\|_2^2.
\end{align*}
To estimate the third term using Proposition~\ref{prop:positive-block}, we need to
move $U_{i-1}(z)$ into the convolution. This can be done as long as the
operator-valued function is constant on the region involved in the convolution.
Indeed, if $I$ is a cube of side length $\ell$ and $J\in L_1(\bR^d)$, $v\in L_1(\cN)$
and $A,B\in\cN$ satisfy
\begin{align*}
  \vsupp v\subset I,\qquad \supp J\subset B(0,2\ell),\qquad A|_{9I}\equiv A_I,\qquad B|_{9I}\equiv B_I \quad(A_I,B_I\in\cM),
\end{align*}
the support conditions give
\begin{align*}
  \vsupp(J*v)\subset9I,\qquad A(J*v)B=A_I(J*v)B_I=J*(AvB).
\end{align*}
The next lemma provides several nested grids, each partitioning the space into cubes
of the form $9I$ at each scale.
This allows us to use the preceding identity at every scale. The lemma also provides a
common projection $\zeta$ for all scales.

\begin{citedlemma}[{\cite[Lemma~3.2 and Section~5]{CaoLi26}}]\label{lem:grid}
There exist $9^d$ grids, indexed by $\gamma$, with the following properties.
For each $\gamma$, the corresponding subalgebras $\cG_k^\gamma\subset\cN_k$ form an
increasing filtration.
The spatial atoms of $\cG_k^\gamma$ are cubes $9I$ of side length $9\cdot2^{-k}$,
where $I\in\cQ_k$.
On each $9I$, let $\chi_k^\gamma$ be the indicator of the concentric cube $I$.
Then $\chi_k^\gamma\in\cN_k$ and $\sum_\gamma\chi_k^\gamma=\dsone_{\cN}$.
Let $v\in L_1(\cN)$ and let $J_{-k}\in L_1(\bR^d)$ be a scalar kernel supported in
$|x|\leq2^{-k+1}$.
If $A,B\in\cG_k^\gamma$, then
\begin{align*}
  A[J_{-k}*(\chi_k^\gamma v)]B =J_{-k}*(\chi_k^\gamma AvB). \numberthis\label{eq:local-commute}
\end{align*}
Moreover, there exist decreasing sequences of projections $r_k^\gamma\in\cG_k^\gamma$ such that
\begin{align*}
  r_k^\gamma p_m=0\quad(m\le k-4),\qquad \zeta:=\bigwedge_{\gamma,k}r_k^\gamma\le\zeta_0, \qquad\varphi(\dsone_{\cN}-\zeta)\lesssim_{d,\alpha} F/\lambda. \numberthis\label{eq:grid-zeta}
\end{align*}
\end{citedlemma}
To relate $\zeta$ to the projection $\zeta_0$ chosen earlier, we recall the
construction of $r_k^\gamma$
in \cite[Section~3, just before (3.8)]{CaoLi26}.
For $Q\in\cQ_m$, let $\widetilde Q^\gamma$ be the union of all spatial atoms of $\cG_{m+4}^\gamma$
that meet $DQ$, where $D=2^{18}$. Put
\begin{align*}
  \Pi_m^\gamma=\bigvee_{Q\in\cQ_m}p_Q\dsone_{\widetilde Q^\gamma}, \qquad r_k^\gamma=\bigwedge_{m\leq k-4}(\Pi_m^\gamma)^\perp.
\end{align*}
For $m\le k-4$, we have $\Pi_m^\gamma\in\cG_{m+4}^\gamma\subset\cG_k^\gamma$,
so $r_k^\gamma\in\cG_k^\gamma$. Since $p_m\le\Pi_m^\gamma$, we also have $r_k^\gamma p_m=0$.
The inclusion $DQ\subset\widetilde Q^\gamma$ gives $\zeta\le\zeta_0$.
The cubes forming $\widetilde Q^\gamma$ have side length $9\cdot2^{-m-4}$, and $D$ is fixed.
Hence $|\widetilde Q^\gamma|\lesssim_d|Q|$. By \eqref{eq:stop},
\begin{align*}
  \varphi(\dsone_{\cN}-\zeta) \leq\sum_{\gamma,m}\sum_{Q\in\cQ_m}|\widetilde Q^\gamma|\tau(p_Q) \lesssim_d\sum_m\varphi(p_m)\leq F/\lambda.
\end{align*}

We now construct the summands and the corresponding projections in Lemma~\ref{lem:ordered}.
Fix integers $n\ge8$ and $r\ge0$, and set $s=n+r$.
Consider a family of scalar kernels $\{J_j\}_{j\in\bZ}$, only finitely many of which
are nonzero, satisfying
\begin{align*}
  \supp J_j\subset\{|x|\leq2^{j+1}\},\qquad \sup_j\|J_j\|_1\leq C_{d,\alpha}a_\Omega.
\end{align*}
Fix a grid and suppress the superscript $\gamma$. Put $v_k=\chi_kr_k$. By \eqref{eq:local-commute},
\begin{align*}
  z_k:=r_k[J_{-k}*(\chi_k b_{k+n,r})]r_k =J_{-k}*(v_kb_{k+n,r}v_k).
\end{align*}
Although $r_kz_k=z_k$, \eqref{eq:grid-zeta} only controls the trace of the
complementary projection $\dsone_{\cN}-r_k$.
Lemma~\ref{lem:ordered} requires controlling the sum of the traces of the projections
supporting the individual summands. To this end, choose a smaller projection
$h_k\le r_k$. To move the ordered product into the convolution, we also require
$h_k\in\cG_k$. Let $\bE_k^{\cG}$ be the trace-preserving conditional expectation onto
$\cG_k$, and set
\begin{align*}
  h_k=\suppop\bE_k^{\cG}\bigl[v_k(p_{k+n}+p_{k+s})v_k\bigr].
\end{align*}

We next verify that, within each of the two families of projections in
Proposition~\ref{prop:positive-block}, the projections are pairwise orthogonal. The
support projections of the compressed stopping projections need not be orthogonal, but
when the indices are sufficiently far apart, \eqref{eq:grid-zeta} gives the required
orthogonality.
Indeed, if $k<k'$, then $r_{k'}\le r_k$, so $v_kv_{k'}=\chi_k\chi_{k'}r_{k'}$.
If $p_mr_{k'}=0$, then for every $m'$,
\begin{align*}
  (v_kp_mv_k)(v_{k'}p_{m'}v_{k'}) =v_k\chi_k\chi_{k'}p_mr_{k'}p_{m'}v_{k'}=0.
\end{align*}
The only stopping projections occurring in $b_{k+n,r}$ are $p_{k+n}$ and $p_{k+s}$,
which coincide when $r=0$.
By \eqref{eq:grid-zeta}, a sufficient condition for $r_{k'}$ to annihilate both projections is
\begin{align*}
  k+n\leq k+s\leq k'-4\quad\Longleftrightarrow\quad k'-k\geq s+4.
\end{align*}
We therefore set $S=s+4$ and group the indices $k$ into residue classes modulo $S$.
Distinct indices in the same class differ by at least $S$.

We combine this construction with the argument of Cao and
Li~\cite[Lemmas~3.3, 3.4 and~6.1]{CaoLi26}.
Part~\textup{(i)} of the next lemma estimates the traces of the projections and the
$L_1$ norms of the summands.
Part~\textup{(ii)} allows us to apply Proposition~\ref{prop:positive-block} after
multiplication by the unitaries.
\begin{lemma}\label{lem:transformed}
With the notation above, the following assertions hold.
\begin{enumerate}[label=(\roman*),leftmargin=2.3em]
\item We have
\begin{align*}
  h_k\le r_k,\quad h_kz_k=z_kh_k=z_k,\quad h_k\in\cG_k, \numberthis\label{eq:support-z} \\
  \sum_k\varphi(h_k)\lesssim_{d,\alpha}2^{ds}F/\lambda, \qquad\sum_k\|z_k\|_1\lesssim_{d,\alpha}a_\Omega F, \numberthis\label{eq:z-cost} \\
  \zeta[J_{-k}*b_{k+n,r}]\zeta =\sum_\gamma\zeta z_k^\gamma\zeta. \numberthis\label{eq:z-identity}
\end{align*}
\item
Take any finite sequence $k_1<\cdots<k_m$ whose terms all belong to the same residue
class modulo $S$. To form $U_i(z)$, take the factors associated with the first $i$
projections $h_{k_1},\ldots,h_{k_i}$ in this order from left to right, as in
Lemma~\ref{lem:ordered}. Then for every $z\in\bT$ we have
\begin{align*}
  \sum_iU_{i-1}(z)z_{k_i} =\sum_iJ_{-k_i}*d_i(z),\qquad d_i(z)=U_{i-1}(z)v_{k_i} b_{k_i+n,r}v_{k_i}. \numberthis\label{eq:transformed-sum}
\end{align*}
By definition, expanding $b_{k_i+n,r}$ lets us write $d_i(z)$ as a sum of at most four
terms. For each $i$, choose the term in the same position in the expansion and set
$j=-k_i$. For this family of terms, there exist positive operators $A_i,D_i$ and
projections $P_i\in\cP(\cN_{\mu_i})$ and $Q_i\in\cP(\cN_{\nu_i})$ satisfying all the
hypotheses on matrices and projections in Proposition~\ref{prop:positive-block}. Here
$(\mu_i,\nu_i)=(k_i+n,k_i+s)$ holds for all $i$, or the two indices are interchanged
uniformly for all $i$.
\end{enumerate}
All constants are independent of the number of indices and of $z\in\bT$.
\end{lemma}
\begin{proof}
We first prove \textup{(i)}. In \cite[Lemma~3.3]{CaoLi26}, the parameters $\ell,r$ and
the stopping height $\alpha$ correspond respectively to $r,s$ and $\lambda$ in the
present paper. That paper takes $n_0=100$, whereas the counting argument here requires
only $0\le n\le s$.

Since $v_k=\chi_kr_k$, the definition of conditional expectation gives $h_k\in\cG_k$
and $h_k\le r_k$. For $a\in\{n,s\}$, by the definition of $h_k$, we obtain
\begin{align*}
  \bE_k^{\cG}\bigl[h_k^\perp v_kp_{k+a}v_kh_k^\perp\bigr]=0.
\end{align*}
By faithfulness of the conditional expectation, $h_kv_kp_{k+a}=v_kp_{k+a}$.
Thus multiplication by $h_k$ on either side leaves $v_kb_{k+n,r}v_k$ unchanged.
By \eqref{eq:local-commute}, we obtain $h_kz_k=z_kh_k=z_k$.

On each atom $9I$, the projection $r_k$ is constant and $\chi_k=\dsone_I$.
For $a\in\{n,s\}$, the cube $I$ is the disjoint union of $2^{da}$ cubes in $\cQ_{k+a}$.
Thus the value of $h_k$ on $9I$ is the join of the support projections of $r_kp_Qr_k$
over all $Q\subset I$ with $Q\in\cQ_{k+n}$ or $Q\in\cQ_{k+s}$.
The polar decomposition of $r_kp_Q$ gives $\tau(\suppop(r_kp_Qr_k))\le\tau(p_Q)$.
Summing over all $9I$ and using $|9I|=9^d2^{da}|Q|$, we get
\begin{align*}
  \varphi(h_k)\le9^d\bigl(2^{dn}\varphi(p_{k+n})+2^{ds}\varphi(p_{k+s})\bigr).
\end{align*}
Summing in $k$ and using $n\le s$ and \eqref{eq:stop} gives the first bound in \eqref{eq:z-cost}.
By Young's inequality and Lemma~\ref{nm:lem:CZ},
\begin{align*}
  \sum_k\|z_k\|_1 \le\sup_j\|J_j\|_1\sum_k\|b_{k+n,r}\|_1 \lesssim_{d,\alpha}a_\Omega F.
\end{align*}
Finally, \eqref{eq:z-identity} follows from $\zeta\le r_k^\gamma$ and
$\sum_\gamma\chi_k^\gamma=\dsone_{\cN}$.

To prove \textup{(ii)}, form $U_i(z)$ using the chosen indices, retaining the
corresponding factor even when $z_{k_i}=0$.
Since $\cG_{k_1}\subset\cdots\subset\cG_{k_m}$, we have $U_{i-1}(z)\in\cG_{k_i}$.
Therefore \eqref{eq:transformed-sum} follows from \eqref{eq:local-commute}.

In the expansion of $b_{k_i+n,r}$, there are four terms if $r\ge1$ and two terms if
$r=0$. Fix one of these terms, and let $\mu_i,\nu_i$ denote the indices of the left
and right projections, respectively. Let
\begin{align*}
  L_i=U_{i-1}(z)v_{k_i}p_{\mu_i},\qquad R_i=v_{k_i}p_{\nu_i}.
\end{align*}
Then the corresponding term in $d_i(z)$ is $\pm L_iW_iR_i^*$, where $W_i=f$ or $f_{k_i+s}$. Let
\begin{align*}
  A_i=L_iW_iL_i^*,\quad D_i=R_iW_iR_i^*,\qquad P_i=\suppop(L_iL_i^*),\quad Q_i=\suppop(R_iR_i^*).
\end{align*}
Since $W_i\ge0$, we have
\begin{align*}
  \begin{pmatrix}A_i&\pm L_iW_iR_i^*\\ \pm R_iW_iL_i^*&D_i\end{pmatrix} =\begin{pmatrix}L_i\\ \pm R_i\end{pmatrix} W_i\begin{pmatrix}L_i^*&\pm R_i^*\end{pmatrix}\ge0.
\end{align*}
Also, since $L_i\in\cN_{\mu_i}$ and $R_i\in\cN_{\nu_i}$, it follows that $P_i$ and
$Q_i$ belong to the corresponding subalgebras, respectively.

By the choice of the residue class, the support projections of
$v_{k_i}p_{\mu_i}v_{k_i}$ are pairwise orthogonal. The conclusion still holds after
replacing $\mu_i$ by $\nu_i$, so $Q_i$ are pairwise orthogonal. To prove the
orthogonality of $P_i$, note that $\mu_i\le k_i+s\le k_j-4$ holds when $i<j$.
By the proof of \textup{(i)} and \eqref{eq:grid-zeta},
\begin{align*}
  h_{k_i}v_{k_i}p_{\mu_i}=v_{k_i}p_{\mu_i},\qquad h_{k_j}v_{k_i}p_{\mu_i}=\chi_{k_i}h_{k_j}r_{k_j}p_{\mu_i}=0\qquad(j>i).
\end{align*}
Applying the factors of $U_m(z)$ successively from right to left, we obtain
\begin{align*}
  U_m(z)v_{k_i}p_{\mu_i} =U_{i-1}(z)(h_{k_i}^\perp+zh_{k_i})v_{k_i}p_{\mu_i} =zU_{i-1}(z)v_{k_i}p_{\mu_i}. \numberthis\label{eq:product-support}
\end{align*}
It follows that $P_i=U_m(z)\suppop(v_{k_i}p_{\mu_i}v_{k_i})U_m(z)^*$.
Conjugation by the same unitary preserves pairwise orthogonality, so the $P_i$ are
pairwise orthogonal as well.
See \cite[Lemma~3.4]{CaoLi26}.

It remains to verify the bounds on the averages and the traces.
Since $\mu_i,\nu_i\le k_i+s$, it follows from \eqref{nm:eq:stopping-bounds} and
$L_i=L_ip_{\mu_i}$ that
\begin{align*}
  \bE_{\mu_i}A_i=L_if_{\mu_i}L_i^* \le2^d\lambda L_iL_i^*\le2^d\lambda P_i.
\end{align*}
Similarly, $\bE_{\nu_i}D_i\le2^d\lambda Q_i$.
Since $L_i^*L_i\le p_{\mu_i}$ and the $\mu_i$ are distinct,
\begin{align*}
  \sum_i\|A_i\|_1\le\sum_i\varphi(W_i p_{\mu_i}) =\sum_i\varphi(f p_{\mu_i})\le F.
\end{align*}
Likewise, $\sum_i\|D_i\|_1\le F$.
This verifies the hypotheses on the matrices and projections in
Proposition~\ref{prop:positive-block}.
See also \cite[proof of Lemma~6.1]{CaoLi26}.
\end{proof}

From now on, take $B=B(s)$. With $\omega=\Omega_B$, the factor $\|\omega\|_\infty^2$
in Proposition~\ref{prop:positive-block} is at most $a_\Omega^2 2^{2\eta s}$.
Set $c_*=\kappa/2-2\eta$. Since $d\ge2$, we have $\kappa\ge\rho\delta/8$.
Together with $\eta=\rho\delta/128$, this gives $c_*\ge3\rho\delta/64>0$.
We can now obtain a common projection for the bad terms.
\begin{proposition}\label{prop:max-osc-bad}
Let $n\ge8$, $r\ge0$, $s=n+r$ and $B=B(s)$.
For every $t>0$, there exists a projection $e_{n,r}\le\zeta$ such that
\begin{align*}
  \sup_N\left\|e_{n,r} \left(\sum_{\substack{j\in J_B^{(2)}\\j\ge N}}K_{j,\Omega_B}*b_{n-j,r}\right)e_{n,r}\right\|_\infty \le t, \numberthis\label{eq:bad-max-height}
\end{align*}
and
\begin{align*}
  \varphi(\zeta-e_{n,r})\lesssim_{d,\alpha}{} (1+s)2^{-(d+4)s}\frac F\lambda +(1+s)^22^{-(d+2)s}\frac{a_\Omega F}{t} +(1+s)^52^{-c_*s}\frac{\lambda a_\Omega^2F}{t^2}. \numberthis\label{eq:bad-max-cost}
\end{align*}
The same conclusion holds uniformly when the sum is restricted to any finite subset of $J_B^{(2)}$.
\end{proposition}
\begin{proof}
Fix a finite subset $\cJ\subset J_B^{(2)}$ and put
\begin{align*}
  J_j=\dsone_{\cJ}(j)K_{j,\Omega_B}.
\end{align*}
Then
\begin{align*}
  \supp J_j\subset\{|x|\le2^{j+1}\},\qquad \sup_j\|J_j\|_1\lesssim_{d,\alpha}a_\Omega,\qquad J_j\ne0\quad\Longrightarrow\quad j<-2\rho B<-\rho s.
\end{align*}
For each grid, group the indices into $S$ residue classes modulo $S$.
Denote the total number of groups by $D_s$. Thus
\begin{align*}
  \begin{gathered}
    S=s+4,\qquad D_s=9^dS\lesssim_d1+s, \\
    \cK_a=\{k=-j:j\in\cJ,\ k\equiv a\pmod S\}, \qquad 0\le a<S.
  \end{gathered}
\end{align*}
For each grid $\gamma$, define $z_k^\gamma$ and $h_k^\gamma$ as in Lemma~\ref{lem:transformed}.
From \eqref{eq:support-z} and \eqref{eq:z-cost}, we obtain
$h_k^\gamma z_k^\gamma=z_k^\gamma$ and $z_k^\gamma\in L_1(\cN)$. Since $f$ is bounded,
we have
\begin{align*}
  \|z_k^\gamma\|_\infty \leq\|J_{-k}\|_1\|b_{k+n,r}\|_\infty<\infty.
\end{align*}
Hence $z_k^\gamma\in L_2(\cN)$. For each $(\gamma,a)$, arrange the elements of $\cK_a$
in increasing order as $k_1<\cdots<k_m$. To form $U_i^{\gamma,a}(z)$, take the factors
associated with the first $i$ projections $h_{k_1}^\gamma,\ldots,h_{k_i}^\gamma$ in
this order from left to right, as in Lemma~\ref{lem:ordered}. Let
\begin{align*}
  \cF_{\gamma,a}(z) =\sum_{i=1}^mU_{i-1}^{\gamma,a}(z)z_{k_i}^\gamma.
\end{align*}
Since $-k_i\in\cJ$, we have $-k_i<-\rho s$. By Lemma~\ref{lem:transformed},
\textup{(ii)}, after expanding each $d_i(z)$ and collecting like terms, we obtain at
most four convolution sums. Applying Proposition~\ref{prop:positive-block} to each sum
and then using the triangle inequality and
$\|\Omega_B\|_\infty\le a_\Omega2^{\eta B}\le a_\Omega2^{\eta s}$, we obtain
\begin{align*}
  \sup_{z\in\bT}\|\cF_{\gamma,a}(z)\|_2^2 \lesssim_{d,\alpha}\lambda\|\Omega_B\|_\infty^2 2^{-\kappa(n+s)/2}F \le\lambda a_\Omega^22^{-(\kappa/2-2\eta)s}F =\lambda a_\Omega^22^{-c_*s}F. \numberthis\label{eq:transformed-energy}
\end{align*}

To compensate for the factor $2^{ds}$ (see \eqref{eq:z-cost}), we take $L$
sufficiently large in \eqref{eq:ordered-trace}.
Take $L=2^{(2d+4)s}$, so that $2^{ds}/L=2^{-(d+4)s}$ and $L^{-1/2}=2^{-(d+2)s}$.
Since $k_1<\cdots<k_m$, for each $N$ the sum $\sum_{k\in\cK_a,\,k\le-N}z_k^\gamma$
is an initial partial sum of $\sum_{i=1}^m z_{k_i}^\gamma$.
We divide the height $t$ equally among the $D_s$ groups and apply
Lemma~\ref{lem:ordered} to each group at height $t/D_s$.
By \eqref{eq:z-cost} and \eqref{eq:transformed-energy}, we obtain a projection $e_{\gamma,a}$
(taken to be $\dsone_{\cN}$ for an empty group) such that
\begin{align*}
  \sup_N\left\|e_{\gamma,a} \left(\sum_{\substack{k\in\cK_a\\k\le-N}}z_k^\gamma\right) e_{\gamma,a}\right\|_\infty\le\frac{t}{D_s},
\end{align*}
and
\begin{align*}
  \varphi(\dsone_{\cN}-e_{\gamma,a})\lesssim_{d,\alpha}{} \frac{2^{ds}}{L}\frac F\lambda +\frac{D_s}{\sqrt L}\frac{a_\Omega F}{t} +D_s^2(1+\log L)^22^{-c_*s} \frac{\lambda a_\Omega^2F}{t^2}.
\end{align*}
Put
\begin{align*}
  e_{n,r}=\zeta\wedge\bigwedge_{\gamma,\,0\le a<S}e_{\gamma,a}.
\end{align*}
By \eqref{eq:z-identity} and the equivalence $j\ge N\Longleftrightarrow k=-j\le-N$,
\begin{align*}
  e_{n,r}\left(\sum_{\substack{j\in\cJ\\j\ge N}} K_{j,\Omega_B}*b_{n-j,r}\right)e_{n,r} =\sum_{\gamma,\,0\le a<S}e_{n,r} \left(\sum_{\substack{k\in\cK_a\\k\le-N}}z_k^\gamma\right)e_{n,r},
\end{align*}
whence
\begin{align*}
  \sup_N\left\|e_{n,r}\left(\sum_{\substack{j\in\cJ\\j\ge N}} K_{j,\Omega_B}*b_{n-j,r}\right)e_{n,r}\right\|_\infty \le\sum_{\gamma,\,0\le a<S}\frac{t}{D_s}=t.
\end{align*}
By subadditivity of the trace on joins of projections and the bounds
$D_s\lesssim_d1+s$ and $1+\log L\lesssim_d1+s$, we also have
\begin{align*}
  \varphi(\zeta-e_{n,r}) &\le\sum_{\gamma,\,0\le a<S}\varphi(\dsone_{\cN}-e_{\gamma,a}) \\
  &\lesssim_{d,\alpha} D_s2^{ds}L^{-1}\frac F\lambda +D_s^2L^{-1/2}\frac{a_\Omega F}{t} +D_s^3(1+\log L)^22^{-c_*s} \frac{\lambda a_\Omega^2F}{t^2} \\
  &\lesssim_{d,\alpha} (1+s)2^{-(d+4)s}\frac F\lambda +(1+s)^22^{-(d+2)s}\frac{a_\Omega F}{t} +(1+s)^52^{-c_*s}\frac{\lambda a_\Omega^2F}{t^2}.
\end{align*}
It remains to explain why finite sets $\cJ$ suffice.
Since $f\in\cD_+$, we have $f=f_{k_0}$ for some $k_0\in\bZ$. For $k>k_0$, $f_k=f_{k-1}=f$.
By \eqref{nm:eq:cuculescu}--\eqref{nm:eq:stopping-bounds},
\begin{align*}
  p_k=0\qquad(k\le m_\lambda(f)\ \text{or}\ k>k_0).
\end{align*}
Since every term of $b_{n-j,r}$ contains $p_{n-j}$, it follows that
\begin{align*}
  \#\{j\in J_B^{(2)}:b_{n-j,r}\ne0\}<\infty.
\end{align*}
Taking this set as $\cJ$ gives \eqref{eq:bad-max-height} and \eqref{eq:bad-max-cost}.
\end{proof}

We now sum over $n,r$. As for the first class of scales, we choose the heights so that
both the heights and the corresponding traces are summable. Set
\begin{align*}
  t_s=\lambda(1+s)^{-4}2^{-c_*s/4},\qquad s\ge8,
\end{align*}
and take $t=t_{n+r}$ in Proposition~\ref{prop:max-osc-bad}. Since
\begin{align*}
  \#\{(n,r)\in\bZ^2:n\ge8,\ r\ge0,\ n+r=s\}=s-7\le s,
\end{align*}
we have
\begin{align*}
  \sum_{n\ge8,\,r\ge0}t_{n+r} =\lambda\sum_{s\ge8}(s-7)(1+s)^{-4}2^{-c_*s/4} \lesssim_{d,\alpha}\lambda.
\end{align*}
By \eqref{eq:bad-max-cost}, $0<c_*<1$ and $a_\Omega\le1$,
\begin{align*}
  \sum_{n\ge8,\,r\ge0}\varphi(\zeta-e_{n,r}) &\lesssim_{d,\alpha}\frac F\lambda \biggl[\sum_{s\ge8}s(1+s)2^{-(d+4)s} \\
  &\qquad+a_\Omega\sum_{s\ge8}s(1+s)^6 2^{-(d+2-c_*/4)s} +a_\Omega^2\sum_{s\ge8}s(1+s)^{13} 2^{-c_*s/2}\biggr] \\
  &\lesssim_{d,\alpha}\frac F\lambda.
\end{align*}
Put
\begin{align*}
  e_{3,5}=\bigwedge_{n\ge8,\,r\ge0}e_{n,r}\le\zeta.
\end{align*}
All the projections $e_{n,r}$ are dominated by the same projection $\zeta$.
Subadditivity of the trace on joins of projections, \eqref{eq:grid-zeta} and
\eqref{eq:bad-max-height} give
\begin{align*}
  \begin{gathered}
    \varphi(\dsone_{\cN}-e_{3,5}) \le\varphi(\dsone_{\cN}-\zeta)+\sum_{n\ge8,\,r\ge0}\varphi(\zeta-e_{n,r}) \lesssim_{d,\alpha}\frac F\lambda, \\
    \sup_{N\le0}\left\|e_{3,5}\left(\sum_{n\ge8,\,r\ge0} \sum_{\substack{j\in J_{B(n+r)}^{(2)}\\j\ge N}} K_{j,\Omega_{B(n+r)}}*b_{n-j,r}\right)e_{3,5}\right\|_\infty \le\sum_{n\ge8,\,r\ge0}t_{n+r} \lesssim_{d,\alpha}\lambda.
  \end{gathered} \numberthis\label{eq:bad-summed}
\end{align*}
This completes the estimate for the bad terms on the second class of scales.

Finally, we consider the off-diagonal good terms. Fix $n\ge8$ and $r\ge1$, and put
$s=n+r$ and $B=B(s)$.
By \eqref{nm:eq:strong-HRS} and \eqref{eq:angular-split}, the kernels used in
Section~\ref{sec:nonmax-proof} and in this section agree on these scales. Indeed,
\begin{align*}
  H_j^B=H_{j,B}=K_{j,\Omega_B} \qquad(j\in J_B^{(2)}).
\end{align*}
For each $s$, there are at most $s$ pairs of integers $n\ge8$, $r\ge1$ with $n+r=s$.
Thus, using the estimate for the sum of the $L_2$ norms (see the proof of
\eqref{nm:eq:osc-g}), we obtain
\begin{align*}
  \sum_{n\ge8,r\ge1}\sum_{j\in J_{B(n+r)}^{(2)}} \|K_{j,\Omega_{B(n+r)}}*g_{n-j,r}\|_2 \lesssim_{d,\alpha}a_\Omega\sqrt{\lambda F} \sum_{s\ge9}s\,2^{-\alpha\rho s/2} \lesssim_{d,\alpha}\sqrt{\lambda F}.
\end{align*}
Applying Lemma~\ref{lem:abs-sums}, \textup{(ii)}, we take $t=\lambda$ and let
$\dsone_{\{j\ge N\}}$ be the corresponding coefficient for each $(n,r,j)$. The
resulting projection $e_{3,6}$ simultaneously controls all partial sums corresponding
to $N\le0$ and satisfies $\varphi(\dsone_{\cN}-e_{3,6})\lesssim_{d,\alpha}F/\lambda$.

\subsection{Combining the estimates and completing the proof}
Write $T_\varepsilon=T_{\Omega,\alpha,\varepsilon}$. We decompose $\zeta(S_Nf)\zeta$
into six terms. The first two terms come respectively from the good function and from
the part of the kernel where $|\Omega|$ takes large values. The next two terms
correspond to the main term and the remainder on $J_B^{(1)}$, while the last two
correspond to the bad terms and the off-diagonal good terms on $J_B^{(2)}$. In the
sums below, $n\ge8$, $r\ge0$, and $B=B(n+r)$, and we adopt the convention $g_{k,0}=0$.
Let
\begin{align*}
  Y_N^{(1)}&=S_Ng,\qquad Y_N^{(2)}=R_N^{\mathrm d}+R_N^{\mathrm{off}}, \\
  Y_N^{(3)}&=\sum_{n,r}\sum_{\substack{j\in J_B^{(1)}\\j\ge N}} \Gamma_{j,B}*(b_{n-j,r}+g_{n-j,r}), \\
  Y_N^{(4)}&=\sum_{n,r}\sum_{\substack{j\in J_B^{(1)}\\j\ge N}} \Delta_{j,B}*(b_{n-j,r}+g_{n-j,r}), \\
  Y_N^{(5)}&=\sum_{n,r}\sum_{\substack{j\in J_B^{(2)}\\j\ge N}} K_{j,\Omega_B}*b_{n-j,r},\qquad Y_N^{(6)}=\sum_{n,r}\sum_{\substack{j\in J_B^{(2)}\\j\ge N}} K_{j,\Omega_B}*g_{n-j,r}.
\end{align*}
Since $\zeta\le\zeta_0$, we may take $e=\zeta$ in \eqref{eq:localized-tails}.
Substituting \eqref{eq:full-kernel-split}, we obtain
\begin{align*}
  \zeta(S_Nf)\zeta=\sum_{\nu=1}^6\zeta Y_N^{(\nu)}\zeta.
\end{align*}
Lemma~\ref{lem:abs-sums} and \eqref{eq:absolute-errors} control the first two terms.
We use \eqref{eq:regular-maximal} for the third term and
Lemmas~\ref{lem:regular-remainder} and~\ref{lem:abs-sums}\textup{(i)} for the fourth.
For the two remaining terms we have \eqref{eq:bad-summed} and the estimate which
follows it. In all, we have six projections $e_{3,\nu}$ with
\begin{align*}
  \sup_{N\le0}\|e_{3,\nu} Y_N^{(\nu)}e_{3,\nu}\|_\infty \lesssim_{d,\alpha}\lambda,\qquad \varphi(\dsone_{\cN}-e_{3,\nu})\lesssim_{d,\alpha}F/\lambda \quad(1\le\nu\le6).
\end{align*}
Put $e_3=\zeta\wedge\bigwedge_{\nu=1}^6e_{3,\nu}$.
Since $e_3\le e_{3,\nu}$, further compression by $e_3$ does not increase the norm. Hence
\begin{align*}
  \begin{gathered}
    \sup_{N\le0}\|e_3(S_Nf)e_3\|_\infty \le\sum_{\nu=1}^6\sup_{N\le0} \|e_{3,\nu} Y_N^{(\nu)}e_{3,\nu}\|_\infty \lesssim_{d,\alpha}\lambda, \\
    \varphi(\dsone_{\cN}-e_3) \le\varphi(\dsone_{\cN}-\zeta)+\sum_{\nu=1}^6\varphi(\dsone_{\cN}-e_{3,\nu}) \lesssim_{d,\alpha}F/\lambda.
  \end{gathered} \numberthis\label{eq:dyadic-final}
\end{align*}
This proves \eqref{eq:dyadic-goal}.
Taking $t=\lambda$ in \eqref{eq:large-truncation} and \eqref{eq:annular-max}, we put
\begin{align*}
  e=e_1\wedge e_2\wedge e_3.
\end{align*}
For $0<\varepsilon<1$, choose $N$ such that $2^N\le\varepsilon<2^{N+1}$.
By the decomposition in Section~\ref{subsec:max-dyadic},
\begin{align*}
  \|e(T_\varepsilon f)e\|_\infty \le\|e_3(S_Nf)e_3\|_\infty +\|e_2(I_{\alpha,\varepsilon}f-S_Nf)e_2\|_\infty +\|e_1(T_1f)e_1\|_\infty \le C_{d,\alpha}\lambda+10\lambda+3\lambda.
\end{align*}
Combining this with the estimate for $\varepsilon\ge1$, we obtain a constant
$C_0=C_0(d,\alpha)$ such that
\begin{align*}
  \sup_{\varepsilon>0}\|e(T_\varepsilon f)e\|_\infty\le C_0\lambda, \qquad \varphi(\dsone_{\cN}-e)\lesssim_{d,\alpha}F/\lambda.
\end{align*}

We first extend each $T_\varepsilon$ and then construct a common projection for an
arbitrary $f\in L_1(\cN)$.
Let $\cD=\operatorname{span}_{\bC}\cD_+$.
For $f\in\cD$, the equality $f=\bE_k f$ holds for all sufficiently large $k$. Hence
the positive and negative parts of both $\operatorname{Re}f$ and $\operatorname{Im}f$
belong to $\cD_+$. Given $t>0$, apply the above estimate separately to these four
parts at height $t/(4C_0)$. Let $p$ be the meet of the resulting projections. By the
triangle inequality and the estimate
$\|\operatorname{Re}f\|_1,\|\operatorname{Im}f\|_1\le\|f\|_1$, we have
\begin{align*}
  \sup_{\varepsilon>0}\|p(T_\varepsilon f)p\|_\infty\le t,\qquad \varphi(\dsone_{\cN}-p)\lesssim_{d,\alpha}\frac{\|f\|_1}{t}.
\end{align*}
Replacing $t$ by $t/3$ gives $d_{t/3}(p(T_\varepsilon f)p)=0$. By
\eqref{nm:eq:compression}, we have
$t\,d_t(T_\varepsilon f)\le2t\varphi(\dsone_{\cN}-p)\lesssim_{d,\alpha}\|f\|_1$.
Following the argument at the end of Section~\ref{nm:subsec:finish}, we see that each
$T_\varepsilon$ admits a unique continuous extension to $L_1(\cN)$, and
\begin{align*}
  \sup_{\varepsilon>0}\|T_\varepsilon f\|_{1,\infty} \lesssim_{d,\alpha}\|f\|_1,\qquad f\in L_1(\cN).
\end{align*}
For bounded $f\in L_1(\cN)$ with compact spatial support, set $f_m=\bE_m f$, where
$m\ge0$. Then $f_m\in\cD$ and $\|f_m-f\|_1\to0$; moreover, the spatial supports of all
$f_m$ are contained in one and the same bounded set. For fixed $\varepsilon>0$, the
local integrability of the truncated kernels and Young's inequality imply that the
corresponding convolutions all converge in the $L_1$ norm on every bounded set.
Therefore, this extension agrees with \eqref{eq:trunc}.

We next explain how to keep the same projection for all $\varepsilon>0$ in the
approximation process. Given $f\in L_1(\cN)$, choose $v_m\in\cD$ so that
$\|v_m-f\|_1\le2^{-4(m+1)}\|f\|_1$. Let $u_0=v_0$, and let $u_m=v_m-v_{m-1}$, where
$m\ge1$. Then
\begin{align*}
  f=\sum_{m\ge0}u_m\quad\text{in }L_1(\cN),\qquad \|u_m\|_1\lesssim 2^{-4m}\|f\|_1.
\end{align*}
For each $m$, apply the above estimate to $u_m$ at height $t_m=2^{-m-1}\lambda$ to
obtain a projection $e_m$ satisfying
\begin{align*}
  \sup_{\varepsilon>0}\|e_m(T_\varepsilon u_m)e_m\|_\infty\le t_m,\qquad \varphi(\dsone_{\cN}-e_m)\lesssim_{d,\alpha}\frac{\|u_m\|_1}{t_m}.
\end{align*}
Taking $e=\bigwedge_{m\ge0}e_m$ gives
\begin{align*}
  \varphi(\dsone_{\cN}-e) &\le\sum_{m\ge0}\varphi(\dsone_{\cN}-e_m) \lesssim_{d,\alpha}\frac{\|f\|_1}{\lambda}\sum_{m\ge0}2^{-3m} \lesssim_{d,\alpha}\frac{\|f\|_1}{\lambda}, \\
  \sum_{m\ge0}\sup_{\varepsilon>0}\|e(T_\varepsilon u_m)e\|_\infty &\le\sum_{m\ge0}t_m=\lambda.
\end{align*}
Therefore, the compressed operator series converges uniformly in the operator norm
with respect to $\varepsilon>0$. For each fixed $\varepsilon$, by the continuity of
$T_\varepsilon$, the partial sums $e(T_\varepsilon v_m)e$ also converge in measure to
$e(T_\varepsilon f)e$. By uniqueness of the limit in measure,
\begin{align*}
  e(T_\varepsilon f)e=\sum_{m\ge0}e(T_\varepsilon u_m)e,\qquad \sup_{\varepsilon>0}\|e(T_\varepsilon f)e\|_\infty\le\lambda.
\end{align*}
This proves \eqref{eq:main} for $C_\Omega=1$.
For $C_\Omega>0$, apply this estimate to $\Omega/C_\Omega$ at height $\lambda/C_\Omega$.
If $C_\Omega=0$, take $e=\dsone_{\cN}$.
This proves Theorem~\ref{thm:main}.\qed

\bigskip
\noindent\textbf{Acknowledgements.}
This research was partially supported by the National Natural Science
Foundation of China (Grant Nos.~12525105 and~12371092) and the
Liaoning Revitalization Talents Program (Grant No.~XLYC2502044).

\bigskip
\noindent\textbf{Statement on the use of AI.}
The authors developed the main ideas, wrote the proofs, and
determined the overall direction of this work. We used GPT-6 Astra to help check the computation of  $J_B^{(2)}$ estimates for Theorem~\ref{thm:main}. The proofs for Theorem~\ref{thm:nonmax}  in this paper were completed by the authors.  We also used  GPT-6 Astra to polish
the English and improve the \LaTeX{} typesetting.
We take full responsibility for the mathematical content of this paper.

\end{document}